\documentclass[a4paper, 11pt]{extarticle}
\usepackage[left=20mm, right=20mm, top=20mm, bottom=20mm]{geometry}
\usepackage{graphicx} 
\RequirePackage{ifpdf}
\RequirePackage[utf8]{inputenc}
\RequirePackage[english]{babel}
\DeclareMathAlphabet{\mathcal}{OMS}{cmsy}{m}{n}
\RequirePackage{amssymb, amsmath, amsthm, amsfonts, mathdots}
\RequirePackage{mathtools}
\RequirePackage{newtx}
\RequirePackage{algorithm} 
\RequirePackage[noend]{algorithmic} 

\RequirePackage{multirow}
\RequirePackage{graphicx}
\RequirePackage{enumerate}
\RequirePackage{enumitem}
\RequirePackage{babelbib}
\RequirePackage{color}
\RequirePackage{xcolor}
\RequirePackage{etoolbox}
\RequirePackage{datatool}
\RequirePackage{xparse}
\RequirePackage{accsupp}
\RequirePackage{cite}
\usepackage{url}

\newtheoremstyle{style}{}{}{}{0pt}{\bfseries}{.}{10pt}{}
\theoremstyle{style}
\newtheorem{thm}{Theorem}[section]
\newtheorem{prop}[thm]{Proposition}

\newtheorem{rem}[thm]{Remark}
\newtheorem{example}[thm]{Example} 
\newtheorem*{thm*}{Theorem}
\newtheorem*{prop*}{Proposition}
\newtheorem*{cor*}{Corollary}
\newtheorem*{lem*}{Lemma}
\newtheorem*{dfn*}{Definition}
\newtheorem*{rem*}{Remark}

\newcommand{\tol}{\texttt{tol}}
\newcommand{\x}{\mathbf{x}}
\newcommand{\y}{\mathbf{y}}
\newcommand{\s}{\mathbf{s}}
\newcommand{\q}{\mathbf{q}}
\newcommand{\z}{\mathbf{z}}
\newcommand{\R}{\mathbb{R}}

\newcommand{\KO}{\mathcal{K}}
\newcommand{\FS}{\mathcal{H}}
\newcommand{\StSp}{\mathcal{S}}

\newcommand{\w}{\mathbf{w}}
\newcommand{\Phix}{X}
\newcommand{\Phiy}{Y}
\newcommand{\bfPhi}{\boldsymbol  \Phi}
\newcommand{\KOM}{\mathsf K}

\newcommand{\zab}{\ensuremath{\xi}}
\newcommand{\Zab}{\ensuremath{\Xi}}
\newcommand{\Gyq}{\ensuremath{G}}
\newcommand{\Gyqom}{\ensuremath{G_{\zab}}}

\newcommand{\norm}[1]{\left\lVert#1\right\rVert}

\usepackage{float}
\usepackage{xcolor}
\usepackage{multicol}
\usepackage{tikz}

\usepackage{fancyhdr}

\fancypagestyle{plain}{
  \fancyhf{}
  \fancyhead[R]{\small\textit{Preprint}}
  \fancyfoot[C]{\thepage}
}

\usepackage{newtxmath}

\usepackage{subcaption}

\author{ 
    Ela Đimoti\thanks{
	Department of Mathematics, 
    Faculty of Science, 
    University of Zagreb.
	\texttt{ela.dimoti@math.hr}} \and
Zlatko Drmač \thanks{
	Department of Mathematics,
    Faculty of Science,
    University of Zagreb.
	\texttt{drmac@math.hr}}
}

\title{Online DMD in the TQ Form: Updating and Downdating Rank-Revealing Truncation Without the Loss of Structure}
\date{ }

\begin{document}

\maketitle

\begin{abstract}
Dynamic Mode Decomposition (DMD) is a widely used data-driven method for approximating the Koopman operator associated with nonlinear dynamical system   and for extracting spectral information that reveals the structure of the underlying dynamics. In its standard batch form, computation of the DMD matrix involves the SVD of the full data matrix, which is impractical when snapshots arrive continuously and the underlying dynamics drift over time. Online (streaming) DMD avoids recomputation by updating a low-rank factorization of the data matrix as each snapshot arrives, and windowing or forgetting factors let it track time--varying systems. These recursive updates and downdates, however, are numerically delicate. 
This paper proposes a new numerically robust framework for online DMD algorithms, based on the truncated (rank--revealing) UTV (RR-UTV) and the LQ/QR decompositions.
New snapshots are incorporated and old ones removed or downplayed by a forgetting factor using orthogonal transformations based low--rank factorizations. These transformations combine Givens rotations, Gram-Schmidt algorithm with selective reorthogonalizations and rank decisions based on careful numerical analysis. Together they keep the factors in low rank factorization orthonormal to working precision. Numerical experiments on selected case study problems demonstrate improved accuracy of the computed eigenvalues and modes, and more reliable forecasting.
\end{abstract}

\section{Introduction}\label{S:Preliminaries}
\noindent Many modern problems in science and engineering are driven by data rather than by first--principles models. High-resolution simulations, experimental measurements and sensor networks produce long sequences of snapshots of systems whose governing equations are unknown, only partially known, or too complex to be used directly.
Data--driven applications range from monitoring, system identification and predictive control based on measurements (sensor data), possibly combined with information learned in the offline phase, to the discovery of latent structure in high--fidelity numerical simulations of well--understood equations in  theoretical studies. 

Dynamic Mode Decomposition (DMD) \cite{Schmid-Sesterhenn-DMD-2008}, \cite{SCHMID_2010} has become one of the
most widely used tools for extracting dynamical information from such data. Given a sequence of snapshots, DMD computes a best-fit linear operator that advances the state in time, and represents the data in terms of spectral quantities: eigenvalues, which encode growth, decay and oscillation frequencies, and modes, which describe the associated
spatial coherent structures. Its theoretical foundation is the Koopman operator, a linear but infinite-dimensional
operator that describes the evolution of observables of a nonlinear system, and DMD can be interpreted as a finite-dimensional, data-driven approximation of this operator. This combination of a simple linear-algebraic formulation with a solid operator-theoretic interpretation has made DMD a standard tool for model reduction, forecasting, control and diagnostics in areas ranging from computational fluid dynamics (\cite{ROWLEY_MEZIC_BAGHERI_SCHLATTER_HENNINGSON_2009}, \cite{schmid-2011-dmd-exp-fluids}, \cite{SCHMID2021243}, \cite{mezic_annual_reviews-2013}, \cite{GIANNAKIS2020132211}) and structural mechanics to neuroscience, robotics (\cite{koopman_robots}, \cite{soft_robotics_koopman}, 
power systems \cite{susuki2016applied-power-systems}), model-based control of fracture propagation and proppant transport in hydraulic fracturing operation \cite{NARASINGAM202025}, to name a few.

Advances in sensor technology and high--performance computing have increased both volume of data and the rate at which it is generated, posing new challenges for the development of numerical algorithms. 
Depending on the application and the available computing
resources, it may be necessary to use algorithms that reduce the memory
footprint and computational cost by updating the decomposition as new
data arrives, instead of recomputing it from scratch. Moreover, the
dynamics may switch between operating regimes or depend on changing
parameters, so that the oldest data eventually become less rrelevant and
should be discarded or its influence gradually reduced; the new dynamics must then be identified and
learned in order to retain forecasting skill.
In these scenarios, DMD must be computed repeatedly over a sequence of sliding windows of varying widths. 
This calls for a fast and robust DMD algorithm that can both discard/downweight outdated information and incorporate new data as it arrives. We refer to algorithms that discard (or downweight) old data while incorporating new data as online algorithms\footnote{This distinguishes them from streaming algorithms, which only incorporate new data.}.

 The pioneering work on the streaming/online implementation of the DMD was done by \cite{hemati_williams_rowley_2014} who applied it to high resolution CFD simulations and exploited the fact that, although high dimensional, the data assemble can be approximated well using low--rank factorizations that are updated after receiving new data snapshots. However, even the low rank representation becomes computationally intense with the ever increasing number of snapshots, and \cite{zhang_DMD} resolved that by cleverly deploying the Sherman--Morrison--Woodbury formula for the matrix inverse after low--rank corrections that correspond to simultaneously discarding oldest and including new data. The problems of squared condition number and sensitivity of the Sherman--Morrison--Woodbury are alleviated in the URV decomposition based TQ--sDMD implementation of the streaming DMD in \cite{Drmac-Djimoti-StrDMD-2026}, which resulted in numerically superior algorithm.
Another approach that avoids updating the SVD (as in \cite{Nedzhibov_2023-ONLINE_DMD}) is using the Arnoldi algorithm for solving the partial eigenvalue problem for the implicitly defined DMD matrix. \cite{ANANTHARAMU2019355} successfully adapted the Arnoldi scheme to the data driven setting and developed an efficient streaming version of the DMD to add snapshots, with optional control of the numerical rank.

\paragraph{Main contributions.} We propose new effective and efficient algorithms for online application of the DMD. First, we enhance the streaming TQ-sDMD method and  the framework proposed  in \cite{Drmac-Djimoti-StrDMD-2026}, by introducing weighting by a forgetting factor, with additional truncation and recompression of the data. Further, instead of the more costly SVD updates, we use truncated and updated UTV decomposition based low--rank representation of high--dimensional data snapshots and the Rayleigh quotient of the DMD matrix. This technique is further used for removing oldest snapshots in the TQ--sDMD framework. Our implementations include computable (data driven) residuals for the computed approximate DMD eigenpairs, and extend to the Koopman--Schur (E)DMD.  Both theoretical consideration and numerical experiments confirm numerical robustness of the proposed methods.

\paragraph*{Outline.} The material is organized as follows. 
In \S \ref{S=Preliminaries}, we briefly review Dynamic Mode Decomposition (DMD), its extension, Extended DMD (EDMD), and their theoretical foundation, the Koopman composition operator.  
\noindent Section \S \ref{S=TQsDMD} reviews our recently proposed TQ--sDMD algorithm and highlights the difference from the methods of 
\cite{zhang_DMD}, in particular an advantage of a smaller condition number of orthogonal decomposition based (implicit) updates, as compared to using the Sherman--Morrison formula for the inverse of a certain Gram matrix. The TQ--sDMD is extended to online applications in \S \ref{SS=Weighted_TQsDMD} by using the well--known technique of scaling the data snapshots with a forgetting factor, and combined with novel technique of truncation and compression of the low--rank representation of the data.
Instead of truncating of the oldest snapshots, the method computes new lower--rank representation. 
The framework defined in  \S \ref{SS=Weighted_TQsDMD} can be used for online implementation of the Koopman--Schur DMD \cite{Drmac-Mezic-Koopman-Schur-2026}. 
In section \S \ref{S:UTV} we first briefly recall the algorithm that was used for (implicit) updates of RR-UTV decomposition in TQ-sDMD 
and lay out the algorithm for downdating RR-UTV decomposition, along with some numerical analysis of the updating/downdating procedure and the complete algorithm.
Further on, we will consider the scenario where the number of data exceeds the dimension of state space, and show that RR-UTV-oDMD  can be employed in wide data matrix scenario (\S \ref{ss:RR-UTV-wide}). 
Finally, Section \ref{S:COmpressedDMD} revisits the problem of downdating by removing the oldest snapshots in the framework of the TQ--sDMD, by applying the ideas of UTV based downdating to the compressed representation of the data. Critical numerical issues are identified and partially solved using the corercted seminormal equations.
\section{Koopman linearization and streaming Dynamic Mode Decomposition}\label{S=Preliminaries}
\noindent Consider a discrete dynamical system 
\begin{equation}\label{eq:discr-dyn-sys}
    \s_{k+1}=F(\s_k), \quad k=1,2, \ldots
\end{equation}
where $F$ is defined on a forward invariant set $\StSp\subseteq\R^m$ of system states. In many applications, of interest is 
evolution of observables---functions of the states of the system---along trajectories $\{\s_k : k\in\mathbb{N}\}$. For a function $f$ from suitable Hilbert (or Banach) function space $\FS$, its evolution along a trajectory of (\ref{eq:discr-dyn-sys}) can be written as 
\begin{equation}\label{eq:discr-dyn-sys-K}
f(\s_2)=f(F(\s_1)), \; f(\s_3)=f(F(\s_2)),\;\;\ldots, \;    f(\s_{k+1})= f(F(\s_k)) = (f \circ F)(\s_k) = (\KO f)(\s_k), \ldots
\end{equation}
where $\KO f=f\circ F$ is the Koopman (composition) operator. The space $\FS$ must be carefully selected to contain observables  suitable for applications and to have $\KO : \FS\longrightarrow \FS$ well defined.
It is immediately clear that $\KO$ is linear, and that it can be considered an infinite dimensional linearization of \eqref{eq:discr-dyn-sys} in the following sense: For any $f\in\FS$ and any initial condition
$\s_1$, the evolution of $f$ along the trajectory initiated at $\s_1$ is computed by applying powers of the linear operator $\KO$ to the observable $f$, and evaluating thus obtained Krylov sequnce $f,\KO f, \KO^2 f, \ldots$ at the initial state $\s_1$:
\begin{equation*}
    f(\s_{k+1}) = f(F(\s_{k})) = (\KO f)(\s_{k}) = \KO (\KO f(\s_{k-1})) =  \cdots =  (\KO^{k} f)(\s_1).
\end{equation*}
Further, if  we have access to the eigenpairs  $(\lambda_i, \psi_i)$ of $\KO$ ($\KO \psi_i = \lambda_i \psi_i$) and an observable $f$ represented in the eigenbasis as $f = \sum_{i}\alpha_i\psi_i$, then the evolution of $f$ along the trajectory has a spatio-temporal decomposition
\begin{equation}\label{eq:00-spatio-temp}
    f(\s_{k+1}) = (\KO^k f)(\s_1) = \KO^k (\sum_i \alpha_i \psi_i)(\s_1) = \sum_i \alpha_i \lambda_i^k \psi_i(\s_1),
\end{equation}
where the discrete time index ($k$) of $\s_k$ is encoded in the powers of the eigenvalues; the coefficients $(\alpha_i)_i$ are fixed for the entire trajectory. Such a decomposition allows for forecasting: advancing $f$ along the trajectory means applying $\KO$ to the decomposition (\ref{eq:00-spatio-temp}), which amounts to raising the powers of the eigenvalues in that decomposition. If an approximate decomposition of $f$ is possible with a small number of eigenpairs, then it can reveal the latent structure of the dynamics (e.g. coherent states), which can be used for model reduction as well as a guide for advancing theoretical understanding of the underlying dynamics.
(For more details of such a spectral representation of observables, see \cite{Mezic-Koop-Spectrum-2020}.) 

To make these conceptual ideas applicable in data driven scenarios, it is necessary to develop numerical methods that can approximate $\KO$ and its eigenpairs and represent observables using selected modes. To that end, the operator domain and the underlying Hilbert space structure must be carefully chosen both  from the point of view of interpretability in a concrete application and from the point of numerical analysis. The two most interesting choices are $L^2(\StSp,\mu)$ with a suitable measure $\mu$ and the reproducing kernel Hilbert space (RKHS) with judiciously selected  kernel. In this work, we consider the former, $\FS = L^2(\StSp, \mu)$.

Since practical numerical methods are finite dimensional, the starting point is suitably selected  dictionary of linearly independent functions $\mathcal{B} = \{ \phi_1,...,\phi_M\} \subset \FS$, its span $\mathcal{F}_M = \mathrm{span}(\mathcal{B}) \subset \mathcal{F}$, and the operator $\mathcal{P}_{\mathcal{F}_M}\KO_{|\mathcal{F}_M} : \mathcal{F}_M\longrightarrow \mathcal{F}_M$. 
Let, for  $i=1,...,M$, $\KO\phi_i = \sum_{j=1}^M \KOM_{ji}\phi_j + \rho_i$ be the decomposition of $\KO\phi_i$ into a component from $\mathcal{F}_M$ and from the orthogonal complement $\mathcal{F}_M^\perp$, respectively. In general, it is not expected that $\mathcal{F}_M$ is $\KO$-invariant and the orthogonal projection $\mathcal{P}_{\mathcal{F}_M}$ will minimize $\rho_i$. Proper orthogonal projection $\mathcal{P}_{\mathcal{F}_M}$ is not feasible in data-driven scenarios: 
following (\ref{eq:discr-dyn-sys-K}), the only feasible function evaluations are tabulated values at $\s_1, \s_2, \ldots$ that are related by $(\KO\phi_i)(\s_k)=\phi_i(\s_{k+1})$. Hence, this operation is approximated by minimizing the residuals $\rho_i$ over the available data, thus defining an approximation $\KO_{(M)}\approx \mathcal{P}_{\mathcal{F}_M}\KO_{|\mathcal{F}_M}$.  
Assuming an $L^2$ Hilbert space structure, the norm defined by the integral is mimicked using a weighted sum, so that the $i$-th column of the matrix representation $\KOM$ of $\KO_{(M)}$ is defined by minimizing 
$\sum_{k=1}^{n-1} w_k |\rho_i(\s_k)|^2=\sum_{k=1}^{n-1} w_k \left| \sum_{j=1}^M \mathsf \KOM_{ji} \phi_j (\s_k) - \phi_i(\s_{k+1})\right|^2$, where $w_k \geq 0 $ is an appropriate weight for each sample point. 
This can be done simultaneously for all columns of $\KOM$, which yields the weighted least squares problem expressed using the Frobenius matrix norm and the weight matrix $W = \mathrm{diag}(w_1, ..., w_{n-1})$ as:
\begin{equation}\label{eq:full_K_min_problem}
\KOM \in     \underset{\mathsf \KOM_{ji}} {\mathrm{argmin}} \norm{ W^{1/2}\left[ 
    \begin{pmatrix}
        \phi_1(\s_1) & \cdots & \phi_M(\s_1) \\
        \vdots & & \vdots \\
         \phi_1(\s_{n-1}) & \cdots & \phi_M(\s_{n-1}) 
    \end{pmatrix} \begin{pmatrix}
        \mathsf \KOM_{11} & \cdots & \mathsf \KOM_{1M} \\ 
        \vdots  &   & \vdots\\ \mathsf \KOM_{M1} & \cdots  & \mathsf \KOM_{MM}
    \end{pmatrix}  - \begin{pmatrix}
        \phi_1(\s_2) & \cdots & \phi_M(\s_2) \\
        \vdots & & \vdots \\
         \phi_1(\s_{n}) & \cdots & \phi_M(\s_{n}) 
    \end{pmatrix}
    \right]} _F^2.
\end{equation}
The weights can be chosen e.g. according to a cubature formula, and the number $n$ of sample points is much larger than $M$. For convergence analysis (when $n\rightarrow\infty$ and then $M\rightarrow\infty$), see \cite{Korda_Mezic-convergence_EDMD}.

For a more compact notation, define $\bfPhi:\R^m \rightarrow \R^M$ as
$   \bfPhi(s) = \begin{pmatrix}
        \phi_1(s) & \phi_2(s) & \cdots & \phi_M(s) 
    \end{pmatrix}^T$ (a feature map), 
and  $\KO\bfPhi=(\KO\phi_1,\ldots,\KO\phi_M)^T$. Further, set
$\x_k = \bfPhi(\s_k)$ and define new $M\times (n-1)$ data matrices $\Phix $ and $\Phiy$ as
\begin{equation}\label{eq:Phi(X)_def}
    \Phix = \begin{pmatrix}
        \x_1 & \x_2 & \cdots & \x_{n-1}
    \end{pmatrix}, \quad \Phiy = \begin{pmatrix}
        \y_1 & \y_2 & \cdots & \y_{n-1}
    \end{pmatrix}=\begin{pmatrix}
         \x_2 & \x_3 & \cdots & \x_{n} 
    \end{pmatrix},
\end{equation}
where $\y_k=\x_{k+1}= \bfPhi(\s_{k+1})=\bfPhi(F(\s_k))=(\KO\bfPhi)(\s_k)$.
In this notation, the minimization problem \eqref{eq:full_K_min_problem}  reads
\begin{equation}\label{eq:min_K(sf)}
    \KOM \in \mathrm{argmin}_{\mathsf K \in \R^{M\times M}} \|{W^{1/2} [\Phix^T \mathsf K - \Phiy^T]}\|_F^2.
\end{equation}
The  thus defined operator $\KO_{(M)}$ is: $\KO_{(M)}(z^T\bfPhi) = (\KOM z)^T\bfPhi$, i.e. 
$\KO_{(M)} \sum_{i=1}^M z_i\phi_i = \sum_{i=1}^M (\KOM z)_i\phi_i$ for $z\in\R^M\cong \mathcal{F}_M$.
If $\KOM \z=\lambda \z$, $\|\z\|_2=1$, then $\KO (\z^T\bfPhi) = (\KOM \z)^T\bfPhi + \z^T\rho = \lambda \z^T\bfPhi + \z^T\rho$, i.e. $\widetilde\psi = \z^T\bfPhi$ is an approximate eigenfunction with the corresponding eigenvalue $\lambda$. The residual $\z^T\rho=\sum_{i=1}^M z_i\rho_i$ is hopefully small over the available data in the sense that 
the definition of $\KOM$ as in (\ref{eq:min_K(sf)}) requires minimizing $\sum_{i=1}^M\sum_{k=1}^{n-1} w_k |\rho_i(\s_k)|^2$.

Another point of view is to consider $\bfPhi$ a feature map and to note that the mapping $\bfPhi\mapsto \KO\bfPhi$ is linear operator such that 
$
\bfPhi(\s_k) = \x_k \mapsto (\KO\bfPhi)(\s_k)= \y_k=\x_{k+1}= \bfPhi(\s_{k+1}).
$
To identify that mapping, one is looking for a matrix $A$ such that $A\x_k\approx \y_k$ for all available snapshot pairs $(\x_k,\y_k)$. In other words, $A$ is such that $AX\approx Y$, where the approximation is defined in the least squares sense, i.e. 
\begin{equation}\label{eq:min_A}
  A \in \mathrm{arg \: min}_{A \in \R^{M \times M}} \|{[\Phiy -  A \:\Phix]W^{1/2} }\|_F^2 ,
\end{equation}
where $W = \mathrm{diag}(w_1,...,w_n)$, $w_i \geq 0$, is the matrix of weights. The matrix $A$ is the (E)DMD matrix.  
Comparing (\ref{eq:min_A}) and (\ref{eq:min_K(sf)}) yields $A=K^T$. 
Classical DMD can be seen as EDMD with  $M=m$ basis functions, $\phi_i (\s_k) = e_i^T \s_k = \s_k(i)$, $i=1,...,m$. 
In the rest of the paper, we work with the data $\x_k = \boldsymbol \phi (s_k)$, which includes both the DMD and the EDMD, and the method will be called DMD. Note that the ratio $M/n$ may change the nature of the solution of the least squares problem and the impact of the scaling matrix $W$.
For simplicity of this review, we take $W=I$. For discussion on weighting in DMD and corresponding algorithms see \cite[\S 5.5]{dmd_enhancements-qrdmd}. {In \S \ref{SS=Weighted_TQsDMD} weighting is used as a device in an online DMD to implement forgetting factor to favour most recent snapshots and adapt to changes in the dynamics.}
 
In (\ref{eq:full_K_min_problem}, \ref{eq:min_K(sf)}, \ref{eq:min_A}), the notation is used carefully to indicate that the matrices $\KOM$, $A$ may not be uniquely determined by the data.  And in many important applications, such as high resolution CFD simulations, $X$ and $Y$ are tall and skinny matrices ($M\gg n$) and $X$ cannot be of full row rank, which ensures unique solution $A$. 
 In general, any point in the solution manifold of (\ref{eq:min_A}) is of the form 
$A = \Phiy\Phix^\dagger + E$, {where $E$ is such that $E\Phix = \mathbf 0$}. The often used $A=\Phiy\Phix^\dagger$ is one particular choice of minimal Frobenius norm, which is a consequence of the definition of the Moore-Penrose generalized inverse. In any case, $AX=YP_{\mathcal{R}(X^T)}$.
(The conclusion for $\KOM$ is analogous. For more details see \cite{Drmac-DMD-TOMS-2024}.)

Suppose we have an orthogonal rank--revealing factorization $X=Q_x T\widetilde Q^T$, where $Q_x, \widetilde Q$ are orthonormal and $T$ is square nonsingular. Then $AQ_x T\widetilde Q^T = Y\widetilde Q\widetilde Q^T$, and $\widetilde A=Q_x^T A Q_x=Q_x^T Y\widetilde Q T^{-1}$ is the Rayleigh quotient. If $\widetilde A \widehat \w=\lambda\widehat \w$, $\|\widehat \w\|_2=1$, then $(\lambda, \z) = (\lambda, Q_x\widehat \w)$ is an approximate eigenpair of $A$, with the residual $r=A \z - \lambda \z=Y\widetilde Q T^{-1}\widehat \w-\lambda \z$. The eigenpair can be considered acceptable if $\|r\|_2=\sqrt{r^T r}$ is below prescribed tolerance. For more details on the DMD residuals see \cite{dmd_enhancements-qrdmd}. Suppose $\ell$ computed eigenpairs $(\lambda_{i_j},\z_{i_j})$, $j=1,\ldots,\ell$ are accepted and that $\bfPhi(\s_n)\approx \sum_{j=1}^{\ell} \alpha_j \z_{i_j}$  is an approximate modal decomposition of the last data snapshot $\x_n=\bfPhi(\s_n)$. 
Then, the future value $\bfPhi(\s_{n+1})$ can be predicted as
\begin{equation}\label{eq:approximations}
    \bfPhi(\s_{n+1})=(\KO\bfPhi)(\s_n)=\y_{n}\approx A \x_n \approx A \sum_{j=1}^{\ell} \alpha_j \z_{i_j} \approx 
\sum_{j=1}^{\ell} \alpha_j \z_{i_j}\lambda_{i_j};\;\;\bfPhi(\s_{n+k})\approx \sum_{j=1}^{\ell} \alpha_j \z_{i_j}\lambda_{i_j}^k .
\end{equation}
Another task is to reveal the latent structure of the dynamics: select the eigenpairs and the coefficients $\alpha_j$ so that
$$
\sum_{i=1}^n \zab_i^2 \| \x_i - \sum_{j=1}^\ell \z_{i_j} \alpha_j \lambda_{i_j}^{i-1}\|_2^2 \longrightarrow \min_{\alpha_j} ,
$$
where the eigenpairs selection can be based on imposed sparsity constraints as in the sparsity promoting DMD in \cite{jovschnicPOF14}, or by using the residuals \cite{Drmac-Mezic-Mohr-LS-Khatri-Rao-2020}, \cite{Colbrook-Drmac-Horning-2025}. The $\zab_i$'s are the weights that can be used to favour e.g. the most recent snapshots for the purposes of forecasting.

The key in online applications of the DMD is fast updating of $\widetilde A$  and 
online computation of the eigenpairs of $A$ with the corresponding residuals. That is the central theme of this paper. 

\subsection{Streaming DMD and TQ--sDMD}\label{S=TQsDMD}
\noindent The streaming/online DMD, introduced by  \cite{hemati_williams_rowley_2014}, \cite{zhang_DMD}, keeps the snapshots in low--rank factored forms $X=Q_x\widetilde X$, $Y=Q_y\widetilde Y$, where $Q_x$, $Q_y$ are orthogonal matrices, and $\widetilde X, \widetilde Y$ are of full row rank. This representation is  updated by the Gram--Schmidt algorithm applied to the incoming snapshots.
In the case of one long trajectory, it suffices to have one low--rank representation $S = Q\widetilde S$ of the
data snapshot matrix $S = \begin{pmatrix} \x_1 & \x_2 & \cdots & \x_{n}
\end{pmatrix} \in \R^{M \times n}$, which is updated each time new data arrive. Here $Q \in \R^{M\times r}$ is an orthonormal basis of the range of $S$  ($\mathcal{R}(Q) = \mathcal{R}(S)$), 
and $\widetilde S$ is the corresponding representation of the snapshots (in the basis $Q$), $\mathrm{rank}(\widetilde S)=\mathrm{rank}(S)=r$. 
This is advantageous in the case $r\ll \min(M,n)$, see \cite{hemati_williams_rowley_2014}, \cite{zhang_DMD}.

Since this representation is built by the Gram--Schmidt algorithm that expands the orthonormal basis only if the new snapshot is linearly independent from the previous ones, the matrix $\widetilde S$ has upper staircase structure \cite[\S 4]{Drmac-Djimoti-StrDMD-2026}. As a result of that structure, the low--rank representations  
of $X 
=S(:,2:n)=Q_y\widetilde Y$
hold with $Q_x=Q(:,1:r_x)$, where $r_x=\mathrm{rank}(X)=\mathrm{rank}(\widetilde X)$, $Q_y=Q$ and 
\begin{equation*}
    \widetilde X = Q_{x}^TX = \widetilde S(1:r_x, 1:n-1), \quad \widetilde Y = Q^TY = \widetilde S(1:r, 2:n) .
\end{equation*}
Here $r_x=r$ if the last processed snapshot ($\x_n$) did not expand the orthonormal basis, and $r_x=r-1$ if it did -- this is easily seen in the staircase structure of $\widetilde S$.
Hence, the Rayleigh quotient $\widetilde A = Q_x^TYX^\dagger Q_x$ is equal to 
\begin{equation}\label{eq:tildeA-1}
    \widetilde A = Q_x^TYX^\dagger Q_x = Q_x^T Q\widetilde Y \widetilde X^\dagger Q_x^T Q_x=\widetilde Y (1:r_x,:)\widetilde X^\dagger = (\widetilde Y (1:r_x,:) \widetilde X^T) (\widetilde X\widetilde X^T)^{-1}.
\end{equation}
The key idea introduced in  \cite{hemati_williams_rowley_2014}, \cite{zhang_DMD} is to keep updating the cross product matrices 
$\widetilde Y (1:r_x,:) \widetilde X^T$ and $(\widetilde X\widetilde X^T)^{-1}$. In this way, the potentially large dimension $n$ (large, ever increasing number of high dimensional data on low dimensional manifold) is avoided when computing/updating the Rayleigh quotient, and the matrices $\widetilde X$ ($r_x\times (n-1)$), $\widetilde Y$ ($r\times (n-1)$) need not be stored in computer memory. 

While \cite{hemati_williams_rowley_2014}, \cite{zhang_DMD} used the Sherman--Morrison formula for updating $(\widetilde X\widetilde X^T)^{-1}$, \cite{Drmac-Djimoti-StrDMD-2026} avoided squaring the condition number of $\widetilde X$ and potential numerical instability of the Sherman--Morrison formula by using the TQ (RQ or LQ) factorization of $\widetilde X$ as follows. 
 
Let $\widetilde X = T\widetilde Q^T$ be a TQ decomposition of $\widetilde X$ ($T$ is $r_x\times r_x$ lower or upper triangular, and {$\widetilde Q$ is $(n-1)\times r_x$ orthonormal}). Since $\widetilde X^\dagger = \widetilde Q T^T (TT^T)^{-1} = \widetilde Q T^{-1}$, the formula (\ref{eq:tildeA-1}) for the Rayleigh quotient can be written as 
\begin{equation}\label{eq:rayleigh-ritz-gyq}
    \widetilde A = {\widetilde Y(1:r_x,:)\widetilde Q} T^{-1}=(\widetilde Y \widetilde Q)(1:r_x,1:r_x) T^{-1} .
\end{equation}
Hence, upon receiving new snapshot, updating $\widetilde A$ reduces to updating the $r\times r_x$ matrix  $\Gyq = \widetilde Y \widetilde Q$ and the $r_x\times r_x$ triangular $T$. The low--rank representations $\widetilde X$, $\widetilde Y$ and the $(n-1)\times r_x$ matrix 
$\widetilde Q$ do not need to be explicitly computed/stored, and the main task is to update the TQ decomposition, where $T$ is updated explicitly and the update of $\widetilde Q$ is applied as the update of $G$. For concreteness, we consider the upper triangular case (RQ); the lower triangular case follows analogously. 

The update has two stages. First, the new incoming snapshot $\x_{n+1}$ must be included in the low--rank representation of the trajectory, $S_{new} = \left(S \ \ \x_{n+1} \right) = Q_{new} \widetilde S_{new}$, then the TQ factorization of $\widetilde X_{new} = \begin{pmatrix}
    \widetilde X & \widetilde x_{n} 
\end{pmatrix}$ and the matrix $G_{yq}$ must be updated. There are several cases (encoded in the staircase structure of $S$, $S_{new}$) that are worked out in detail in \cite{Drmac-Djimoti-StrDMD-2026}; here we illustrate two.

Assume that  $\x_{n+1}$ is linearly dependent\footnote{In software implementation, the dependency is determined numerically, with user specified threshold that may depend, e.g., on the estimated level of noise in the data. Details on implementation can be found in \cite{Drmac-Djimoti-StrDMD-2026}.} on previous snapshots, $\x_{n+1}=QQ^T \x_{n+1}$.  Orhogonalization of $\x_{n+1}$ against $Q$ by the  Gram--Schmidt algorithm yields $Q_{new} = Q$, and the low--rank representation of $\x_{n+1}$ in the basis $Q_{new}$ is {$\widetilde x_{n+1} = Q_{new}^T\x_{n+1}$}  ($\widetilde S_{new} = ( \widetilde S \ \ \widetilde x_{n+1} )$). Now, assuming that the snapshot $\x_n$ also did not expand $Q$ ($\widetilde x_n = Q_x^T \x_n = Q^T \x_n$),
\begin{equation}\label{eq:Xnew-compressed}
    \widetilde X_{new} = \begin{pmatrix}
    \widetilde X & \widetilde x_{n} 
\end{pmatrix} = \begin{pmatrix}
    T & \widetilde x_{n}
\end{pmatrix}\begin{pmatrix}
    \widetilde Q^T & \mathbf{0} \\ \mathbf{0} & 1
\end{pmatrix}, \; \; \Gyq_{new} = \begin{pmatrix}
    \widetilde Y & \widetilde x_{n+1}
\end{pmatrix}\begin{pmatrix}
   \widetilde Q & \mathbf{0} \\ \mathbf{0} & 1
\end{pmatrix} = \begin{pmatrix}
     \Gyq & \widetilde x_{n+1}
\end{pmatrix}.
\end{equation}
The expression for $\widetilde X_{new}$ in (\ref{eq:Xnew-compressed}) can be returned to proper RQ factorization using Givens rotations designed to restore the triangular structure in $\begin{pmatrix}
    T & \widetilde x_{n}
\end{pmatrix}$. %
They are applied to columns $(i, r_x+1)$ of $T$, for $i=r_x, r_x-1,...,1$, nullifying the entries in the last column bottom--up.
\begin{equation}\label{eq:Tnew-scheme-upper}
 \begin{pmatrix} T & \widetilde x_{n}\end{pmatrix}\Gamma_{r_x}^T\cdots \Gamma_2^T \Gamma_1^T  = 
\left( \begin{smallmatrix} 
* & * & * & * & + \cr
0 & * & * & * & +\cr
0 & 0 & * & * & + \cr
0 & 0 & 0 & * & +\cr
\end{smallmatrix}\right) \Gamma_{r_x}^T\cdots \Gamma_2^T \Gamma_1^T = \left( \begin{smallmatrix} 
* & * & * & * &0 \cr
0 & * & * & * &0\cr
0 & 0 & * & * &0\cr
0 & 0 & 0 & * &0\cr
\end{smallmatrix}\right)=\begin{pmatrix} T_{new} & \mathbf{0} \end{pmatrix}.
\end{equation} 
With $H = \Gamma_1 \cdots \Gamma_{r_x}$,
 updates to $\Gyq$, $T$ and $\widetilde A$ are then obtained as
\begin{equation}\label{eq:streaming_updates_end}
    T_{new} = \begin{pmatrix}
        T & \widetilde x_{n}
    \end{pmatrix}H^T (:, 1:r_x), \; \;
     \Gyq_{new} = 
      \begin{pmatrix}
         \Gyq & \widetilde x_{n+1}
     \end{pmatrix} H^T(:, 1:r_x) , \; \; \widetilde A_{new} = \Gyq_{new}(1:r_x,:)T_{new}^{-1}.
\end{equation}
If, on the other hand, $\x_{n}$ expanded the previous basis, then $\widetilde x_n = Q_x^T \x_n$, $\gamma_n = \|{\x_n - Q_x\widetilde x_n}\|_2$ and  
$Q_{x,new} = Q = (Q_x \ \ \q_n)$ with $\q_n = (\x_n - Q_x\widetilde x_n)/\gamma_n$ (note that in the previous case (\ref{eq:Xnew-compressed}) $\gamma_n=0$). Then $\widetilde A_{new} = \Gyq_{new}(1:r_x,:)T_{new}^{-1}$, where
\begin{equation*}
    \widetilde X_{new} = \begin{pmatrix}
        \widetilde X & \widetilde x_n \\
        \mathbf 0 & \gamma_n
    \end{pmatrix} = \underbrace{\begin{pmatrix}
        T & \widetilde x_n \\
        \mathbf 0 & \gamma_n
    \end{pmatrix}}_{T_{new}}
    \begin{pmatrix}
        \widetilde Q^T & \mathbf 0 \\
        \mathbf 0 & 1
    \end{pmatrix}, \; \; \Gyq_{new} = \begin{pmatrix}
    \widetilde Y & \widetilde x_{n+1}
\end{pmatrix}\begin{pmatrix}
   \widetilde Q & \mathbf{0} \\ \mathbf{0} & 1
\end{pmatrix} = \begin{pmatrix}
     \Gyq & \widetilde x_{n+1}
\end{pmatrix} .
\end{equation*}
Here, since $T$ is upper triangular, further  modification (using Givens rotations as in (\ref{eq:Tnew-scheme-upper})) is not needed. 
These expansions of orthogonal basis $Q_x$ are based on Gram-Schmidt (re)orthogonalization procedure. Algorithm for GS procedure is given in the appendix (\S \ref{ss:appendix-gs}).

Notice that access to $\widetilde Y$ and $\widetilde Q$ is not needed; instead, their product $\Gyq$ is updated directly, thus avoiding the dimension $n$. 
Details on updating $\widetilde A$ in another scenario where $T$ is lower triangular, or when the newest snapshot expands the orthogonal basis,
with a discussion of numerical properties and illustrative examples are provided in \cite[\S 3, \S 4]{Drmac-Djimoti-StrDMD-2026}.  
\begin{algorithm}[H]
    \caption{\label{ALG:DMD_TQ} $[W, \Lambda, [Z], r]$ = \texttt{DMD\_TQ}($Q, \Gyq, T$ )}
\begin{algorithmic}[1]
\REQUIRE Low-rank orthonormal basis $Q$ of $S$; matrices $\Gyq$ and $T$ as in \eqref{eq:rayleigh-ritz-gyq}
\ENSURE Eigenvectors $W$ in basis $Q_x$; eigenvalues $\Lambda$; eigenvectors in original dimension $Z$; vector of norms of residuals $r = (r_1,...,r_{r_x})$
\STATE $r_x = \texttt{size}(T,1)$
\STATE $\widetilde A = \Gyq(1:r_x,:)T^{-1}$
\STATE $[W, \Lambda] = \texttt{eig}(\widetilde A)$ 
\STATE $Z = Q(:, 1:r_x)W$
\IF{$r_x = \texttt{size}(Q, 2)$}
\STATE $r_i = \|{\Gyq T^{-1}\w_i - \lambda_i \w_i}\|_2, \ i=1,...,r_x$ \COMMENT{all residuals will be zero here, see Remark \ref{rem:zero_res}.}
\ELSE
\STATE $r_i = \|{\Gyq T^{-1}\w_i - \lambda_i \left( \begin{smallmatrix}
    \w_i \\ 0
\end{smallmatrix}\right)}\|_2, \ i=1,..., r_x$
\ENDIF
\end{algorithmic}
\end{algorithm}

\begin{rem}\label{rem:zero_res}
    If $Q = Q_x$, then $Q_x$ spans an invariant subspace for $A$ and all residuals will be zero. Since $AQ_x = Q_x\widetilde Y \widetilde Q T^{-1}$, 
    \begin{equation*}
        A\z_i - \lambda_i\z_i = Q_x \Gyq T^{-1}\w_i - \lambda_i Q_x \w_i = Q_x(\Gyq T^{-1}\w_i - \lambda_i \w_i) = Q_x (\widetilde A \w_i - \lambda_i \w_i) =  \mathbf{0}.
    \end{equation*}
 (See \cite[\S 4.2]{Drmac-Djimoti-StrDMD-2026}.)   In this case, we cannot use residuals to distinguish eigenpairs; they are all true eigenpairs of the current DMD matrix. In (approximate) equations \eqref{eq:approximations} it then holds $A\sum_{j=1}^\ell \alpha_j \z_{i_j} = \sum_{j=1}^\ell \alpha_j \z_{i_j}\lambda_{i_j}$ (equality instead of approximation in the last step). Although  these are proper eigenvectors of the current DMD matrix, this does not mean that they are all relevant for the original dynamics. As a result of finite dimensional approximation of the Koopman operator, spurious eigenpairs can (and often do) occur. This topic is outside the scope of this work; the interested reader is referred to \cite{Colbrook_Ayton_Szőke_2023-resDMD}, \cite{Colbrook-Townsend-Rigor-2024}, \cite{Colbrook-AnotherLook-2024}.
\end{rem}

\section{TQ--sDMD with forgetting factors}\label{SS=Weighted_TQsDMD}
Our  main interest is recomputing DMD in a scenario where the dynamics changes over time, so that only adding snapshots and updating the DMD is not good enough -- it must be enhanced to allow for adapting to the most recent data by supressing and if necessary discarding the oldest one. The simplest way is to use a forgetting factor (as it was used by \cite{zhang_DMD}).  

In this section, we present TQ--sDMD$[\zab]$ -- a novel (implicit) version of the TQ--sDMD scheme, which builds upon the TQ--sDMD that avoids the squared condition number ($\kappa_2(\widetilde X\widetilde X^T)=\kappa_2(\widetilde X)^2$) and the Sherman--Morrison formula. The first and simplest step in \S \ref{SS:TDsDMD-zab} is  upgrading the TQ--sDMD algorithm to allow for dynamic scaling of the snapshots that dampen oldest snapshots in regular or regular pattern, with fixed or varying forgetting factors. The advantage of this approach in terms of numerical robustness, and general difficulties related to scaling by forgetting factors are discussed \S \ref{SS:TDsSDMDzab-NumAsp}. In \S \ref{SS=TQsDMDzab-Reset} we propose a novel technique that can be used to curb the ill--conditioning by truncating the low rank representation of the data. The global structure of the proposed method, shown in \ref{TQsDMDzab-Strucure}, can be used for streaming weighted Koopman--Schur DMD from \cite{Drmac-Mezic-Koopman-Schur-2026}. Finally,  \S \ref{SS:TQsDMDzabSVD} shows a variation of the method based on the SVD decomposition.

\subsection{TQ--sDMD$[\zab]$ algorithm}\label{SS:TDsDMD-zab}
\noindent Suppose that in (\ref{eq:Xnew-compressed}) the new incoming $\widetilde x_{n+1}$ comes with a signal to suppress the information in $\widetilde X$, 
$\widetilde Y$ in favor of the new data. To that end, choose $\zab\in (0,1)$ and set 
(under the same assumption as in (\ref{eq:Xnew-compressed}))
\begin{equation}\label{eq:tildeXnew_zab}
\widetilde X_{new}=\begin{pmatrix} \zab \widetilde X & \widetilde x_n\end{pmatrix} = \begin{pmatrix}
   \zab  T & \widetilde x_{n}
\end{pmatrix}\begin{pmatrix}
    \widetilde Q^T & \mathbf{0} \\ \mathbf{0} & 1
\end{pmatrix},\;\;\;\widetilde Y_{new}=\begin{pmatrix} \zab \widetilde Y & \widetilde x_{n+1}\end{pmatrix} .
\end{equation}
This multiplies the pair $(\widetilde X, \widetilde Y)$ by $\zab$ and adds the new pair 
$(\widetilde x_n,\widetilde y_n=\widetilde x_{n+1})$. Since $X=Q_x\widetilde X$, $Y=Q\widetilde Y$ this corresponds to scaling the raw snapshots by $\zab$. The TQ decomposion and the Rayleigh quotient matrix $\widetilde A$ can be updated as outlined in \S \ref{S=TQsDMD}.
This procedure of dampening old information can in general be triggered in a regular or irregular pattern. 

When this forgetting device is switched on, the matrices will be indexed with $\zab$, so, we will use $X_{\zab}$, $\widetilde X_{\zab}$, $\widetilde X_{\zab,new}$, $T_{\zab}$, $T_{\zab,new}$ etc. For example, if we want to suppress previous snapshots at timestamps $n_1+1, n_2+1$ and again at $n_3+1$, we  have
\begin{equation}\label{eq:tildeXxi-gen1}
\widetilde X_{\zab}=\begin{pmatrix} \zab^3 \widetilde X(:,1:n_1) & \zab^2\widetilde X(:,n_1+1:n_2) & \zab \widetilde X(:,n_2+1:n_3) & \widetilde X (n_3+1:n-1)\end{pmatrix} = \widetilde X\Zab,
\end{equation}
where $\Zab=\zab^3I_{n_1}\oplus \zab^2 I_{n_2-n_1} \oplus \zab I_{n_3-n_2}\oplus I_{n-1-n_3}$, and $\widetilde Y_{\zab}=\widetilde Y\Zab$; $X_{\zab}=X\Zab = Q_x\widetilde X_{\zab}$, $Y_{\zab}=Y\Zab = Q\widetilde Y_{\zab}$. 

The scaling factor can be dynamically adjusted to the most recent state of the dynamics, so that in the example above $\zab_1$ is applied at some appropriate index $n_1+1$, $\zab_2$ at $n_2+1$, and $\zab_3$ at $n_3+1$, which yields 
\begin{equation}\label{eq:tildeXxi-gen2}
\widetilde X_{[\zab]}=\begin{pmatrix} \zab_1\zab_2\zab_3 \widetilde X(:,1:n_1) & \zab_2\zab_3\widetilde X(:,n_1+1:n_2) & \zab_3 \widetilde X(:,n_2+1:n_3) & \widetilde X (n_3+1:n-1)\end{pmatrix}, 
\end{equation}
where $[\zab]=[\zab_1,\zab_2,\zab_3]$. For example, we might start with a slow fading out oldest snapshots with $\zab_1=0.9$. If at some point we observe loss of accuracy in prediction, we can take $\zab_2 = 0.1$ (or even smaller) to diminish the old snapshots (and their influence) further, returning back to $\zab=0.9$ after a few iterations. 
These modifications allow for more flexibility, as compared with the common practice of systematic scaling by $\zab$ at each step, starting with
$(\x_1,\y_1)$, in which case 
\begin{align}
    X_{\zab} = X\Zab&= \begin{pmatrix}
    \zab^{n-2}\x_1 & \zab^{n-3}\x_2 & \cdots & \zab \x_{n-2} & \x_{n-1} 
\end{pmatrix} , \;\;\; \Zab = \mathrm{diag}(\zab^{n-2}, \zab^{n-3}, \dots, \zab, 1), \label{eq:X_zab}\\ 
Y_{\zab}= Y\Zab  &= 
\begin{pmatrix}
    \zab^{n-2}\x_2 & \zab^{n-3}\x_3 & \cdots & \zab \x_{n-1} & \x_{n}
\end{pmatrix}
=\begin{pmatrix}
    \zab^{n-2}\y_1 & \zab^{n-3}\y_2 & \cdots & \zab \y_{n-2} & \y_{n-1}
\end{pmatrix} , \label{eq:Y_zab}
\end{align}  
and $\zab$ is given in advance so that, as e.g. in \cite{zhang_DMD}, snapshots have a \emph{``half--life''} of some number $\ell$ of snapshots ($\zab^2=2^{-1/\ell}$).

For simpler notation, in the sequel we use a single fixed scaling factor $\zab$; changing to the general $[\zab]$ follows mutatis mutandis and it is omitted here for the sake of brevity.
When the new snapshot $\x_{n+1}=\y_n$ becomes available, the new data to be processed is 
$(X_{\zab, new},Y_{\zab, new})$, where\footnote{This includes (\ref{eq:tildeXxi-gen1}) and (\ref{eq:tildeXxi-gen2}). A more general notation is then e.g. $X_{[\zab],new}=(\zab_{new} X_{[\zab]} \ \x_n)$.}
\begin{equation}\label{eq:XY_new}
    X_{\zab, new} = 
    \begin{pmatrix}
        \zab X_\zab & \x_n
    \end{pmatrix}, \quad Y_{\zab,new} = (\zab Y_\zab \ \ \y_n) .
\end{equation}
As explained in \S \ref{S=TQsDMD}, this update depends on the history of adding new data and the changes of the rank of $S$.
The key is whether  $\x_n$ expands the basis $Q_x$ ($\gamma_n \neq 0$) or not ($\gamma_n = 0$). In the first case 
\begin{equation*}
    \widetilde X_{\zab, new} = 
     \begin{pmatrix}
         Q_x^T  \\ \q_n^T
     \end{pmatrix} X_{\zab, new} = 
    \begin{pmatrix}
        \zab \widetilde X_\zab & \widetilde x_n \\
        \mathbf 0 & \gamma_n
    \end{pmatrix} = \begin{pmatrix}
        \zab T_\zab & \widetilde x_n \\
        \mathbf{0} & \gamma_n
    \end{pmatrix}\begin{pmatrix}
        \widetilde Q^T & \mathbf{0} \\
        \mathbf{0} & 1
    \end{pmatrix}.
\end{equation*}
The case  $\gamma_n = 0$ is similar (no $\q_n$ and no new bottom row $\begin{pmatrix} \mathbf{0} & \gamma_n\end{pmatrix}$ in  $\widetilde X_{\zab, new}$; see (\ref{eq:tildeXnew_zab})). 
Updating $T_\zab$ from the  TQ decomposition $\widetilde X_\zab = T_\zab\widetilde Q_\zab^T$  and the cross--product $\Gyq_{\zab} = \widetilde Y_\zab \widetilde Q_\zab$ follows similarly as in \S \ref{S=TQsDMD} -- it sufficed to apply the scaling by $\zab$ in (\ref{eq:XY_new}) to $T_{\zab}$ and $G$.
To be more precise, following the procedure and notation from equations \eqref{eq:rayleigh-ritz-gyq}, \eqref{eq:Xnew-compressed}, \eqref{eq:Tnew-scheme-upper}, \eqref{eq:streaming_updates_end}, 
\begin{equation}\label{eq:TQsdmd_xi_update}
    T_{\zab,new} = \begin{cases}
        \begin{pmatrix}
            \zab T_\zab & \widetilde x_n
        \end{pmatrix}H^T(:, 1:r_x), \quad &\gamma_n = 0\\
        \begin{pmatrix}
            \zab T_\zab & \widetilde x_n \\
            \mathbf{0} & \gamma_n
        \end{pmatrix}, \quad &\gamma_n \neq 0
    \end{cases}, 
    \quad \Gyq_{\zab, new} = \begin{cases}
        \begin{pmatrix}
            \zab \Gyq_{\zab} & \widetilde x_{n+1}
        \end{pmatrix}H_{\gamma_n}^T, \quad &\gamma_{n+1} = 0\\
        \begin{pmatrix}
            \zab \Gyq_{\zab} & \widetilde x_{n+1} \\
            \mathbf 0 & \gamma_{n+1}
        \end{pmatrix}H_{\gamma_n}^T, \quad &\gamma_{n+1} \neq 0
    \end{cases},
\end{equation}
where $H$ is a square orthogonal matrix of accumulated Givens rotations that transform the last column of expanded $T_\zab$ into zeros (while keeping the upper triangular structure in the first part of the matrix, \S \ref{S=TQsDMD}). The matrix $H_{\gamma_n}$ is either $H(1:r_x,:)$
or identity, depending on $\gamma_n$.\footnote{If $T$ is lower triangular and $\gamma_n \neq 0$, Givens rotations will have to be used to return the expanded matrix back to lower triangular.} The case $\gamma_n=\gamma_{n+1}=0$ is illustrated in Figure \ref{fig:givens_mixing}, and the structure of the update in a special case is illustrated in Figure \ref{fig:backward_prop_weights}. For more details of this procedure see \cite{Drmac-Djimoti-StrDMD-2026}.

  \begin{figure}[ht]
  \centering
 \input{sections/fig_rq_givens.tex}
 \caption{\label{fig:givens_mixing} Updating the TQ decomposition in the case $\gamma_n=\gamma_{n+1}=0$ induces backward mixing of information from the most recent to oldest columns of the triangular factor. See \S \ref{S=TQsDMD}.}
  \end{figure}

  \begin{figure}[ht]
  \centering
\providecommand{\rqsmallscale}{1}%
\begin{tikzpicture}[>=stealth, line cap=round, scale=\rqsmallscale]
  \definecolor{magbase}{RGB}{31,90,200}%
  \definecolor{srcx}{RGB}{210,35,35}%
  \tikzset{
    magcell/.style={inner sep=0pt, minimum size=0.580cm, font=\scriptsize},
    mag0/.style={magcell, fill=magbase!90, text=white},
    mag1/.style={magcell, fill=magbase!58, text=white},
    mag2/.style={magcell, fill=magbase!34},
    mag3/.style={magcell, fill=magbase!17},
    mag4/.style={magcell, fill=magbase!6},
    zeroentry/.style={inner sep=0pt, font=\small, gray!55},
    newzero/.style={draw=srcx, fill=srcx!12, inner sep=0pt, minimum size=0.50cm, font=\small\bfseries, text=srcx!80!black},
    gridline/.style={gray!60, thin},
    rotframe/.style={draw=orange!90!black, line width=1.1pt},
    ttl/.style={font=\small},
    wlab/.style={font=\scriptsize, gray!40!black},
    lab/.style={font=\footnotesize},
    flow/.style={->, srcx!70!black, semithick},
    stagearrow/.style={->, thick, gray!60!black},
  }
  \node[mag4] at (0.290,-0.290) {$\zab^{4}$};
  \node[mag3] at (0.870,-0.290) {$\zab^{3}$};
  \node[mag2] at (1.450,-0.290) {$\zab^{2}$};
  \node[mag1] at (2.030,-0.290) {$\zab$};
  \node[mag0] at (2.610,-0.290) {$1$};
  \node[zeroentry] at (0.290,-0.870) {$0$};
  \node[mag3] at (0.870,-0.870) {$\zab^{3}$};
  \node[mag2] at (1.450,-0.870) {$\zab^{2}$};
  \node[mag1] at (2.030,-0.870) {$\zab$};
  \node[mag0] at (2.610,-0.870) {$1$};
  \node[zeroentry] at (0.290,-1.450) {$0$};
  \node[zeroentry] at (0.870,-1.450) {$0$};
  \node[mag2] at (1.450,-1.450) {$\zab^{2}$};
  \node[mag1] at (2.030,-1.450) {$\zab$};
  \node[mag0] at (2.610,-1.450) {$1$};
  \node[zeroentry] at (0.290,-2.030) {$0$};
  \node[zeroentry] at (0.870,-2.030) {$0$};
  \node[zeroentry] at (1.450,-2.030) {$0$};
  \node[mag1] at (2.030,-2.030) {$\zab$};
  \node[mag0] at (2.610,-2.030) {$1$};
  \draw[gridline] (0.000,0.000) rectangle (2.900,-2.320);
  \draw[gridline, densely dotted] (2.320,0.000) -- (2.320,-2.320);
  \node[ttl] at (1.450,0.620) {$T_\zab^+=\big(\,\zab T_{\zab}\ \ \widetilde x_n\,\big)$};
  \node[wlab] at (0.290,0.200) {$\zab^4$};
  \node[wlab] at (0.870,0.200) {$\zab^3$};
  \node[wlab] at (1.450,0.200) {$\zab^2$};
  \node[wlab] at (2.030,0.200) {$\zab$};
  \node[wlab] at (2.610,0.200) {$1$};
  \node[mag4] at (4.440,-0.290) {$\zab^{4}$};
  \node[mag3] at (5.020,-0.290) {$\zab^{3}$};
  \node[mag2] at (5.600,-0.290) {$\zab^{2}$};
  \node[mag0] at (6.180,-0.290) {$1$};
  \node[mag1] at (6.760,-0.290) {$\zab$};
  \node[zeroentry] at (4.440,-0.870) {$0$};
  \node[mag3] at (5.020,-0.870) {$\zab^{3}$};
  \node[mag2] at (5.600,-0.870) {$\zab^{2}$};
  \node[mag0] at (6.180,-0.870) {$1$};
  \node[mag1] at (6.760,-0.870) {$\zab$};
  \node[zeroentry] at (4.440,-1.450) {$0$};
  \node[zeroentry] at (5.020,-1.450) {$0$};
  \node[mag2] at (5.600,-1.450) {$\zab^{2}$};
  \node[mag0] at (6.180,-1.450) {$1$};
  \node[mag1] at (6.760,-1.450) {$\zab$};
  \node[zeroentry] at (4.440,-2.030) {$0$};
  \node[zeroentry] at (5.020,-2.030) {$0$};
  \node[zeroentry] at (5.600,-2.030) {$0$};
  \node[mag0] at (6.180,-2.030) {$1$};
  \node[newzero] at (6.760,-2.030) {$0$};
  \draw[gridline] (4.150,0.000) rectangle (7.050,-2.320);
  \draw[gridline, densely dotted] (6.470,0.000) -- (6.470,-2.320);
  \draw[rotframe] (5.890,0.000) rectangle (6.470,-2.320);
  \draw[rotframe] (6.470,0.000) rectangle (7.050,-2.320);
  \draw[flow] (6.760,-2.540) to[bend left=30] (6.180,-2.540);
  \node[ttl] at (5.600,0.280) {after $\Gamma_{4,5}$};
  \node[mag4] at (8.590,-0.290) {$\zab^{4}$};
  \node[mag3] at (9.170,-0.290) {$\zab^{3}$};
  \node[mag1] at (9.750,-0.290) {$\zab$};
  \node[mag0] at (10.330,-0.290) {$1$};
  \node[mag2] at (10.910,-0.290) {$\zab^{2}$};
  \node[zeroentry] at (8.590,-0.870) {$0$};
  \node[mag3] at (9.170,-0.870) {$\zab^{3}$};
  \node[mag1] at (9.750,-0.870) {$\zab$};
  \node[mag0] at (10.330,-0.870) {$1$};
  \node[mag2] at (10.910,-0.870) {$\zab^{2}$};
  \node[zeroentry] at (8.590,-1.450) {$0$};
  \node[zeroentry] at (9.170,-1.450) {$0$};
  \node[mag1] at (9.750,-1.450) {$\zab$};
  \node[mag0] at (10.330,-1.450) {$1$};
  \node[newzero] at (10.910,-1.450) {$0$};
  \node[zeroentry] at (8.590,-2.030) {$0$};
  \node[zeroentry] at (9.170,-2.030) {$0$};
  \node[zeroentry] at (9.750,-2.030) {$0$};
  \node[mag0] at (10.330,-2.030) {$1$};
  \node[zeroentry] at (10.910,-2.030) {$0$};
  \draw[gridline] (8.300,0.000) rectangle (11.200,-2.320);
  \draw[gridline, densely dotted] (10.620,0.000) -- (10.620,-2.320);
  \draw[rotframe] (9.460,0.000) rectangle (10.040,-2.320);
  \draw[rotframe] (10.620,0.000) rectangle (11.200,-2.320);
  \draw[flow] (10.910,-2.540) to[bend left=30] (9.750,-2.540);
  \node[ttl] at (9.750,0.280) {after $\Gamma_{3,5}$};
  \node[mag4] at (0.290,-4.440) {$\zab^{4}$};
  \node[mag2] at (0.870,-4.440) {$\zab^{2}$};
  \node[mag1] at (1.450,-4.440) {$\zab$};
  \node[mag0] at (2.030,-4.440) {$1$};
  \node[mag3] at (2.610,-4.440) {$\zab^{3}$};
  \node[zeroentry] at (0.290,-5.020) {$0$};
  \node[mag2] at (0.870,-5.020) {$\zab^{2}$};
  \node[mag1] at (1.450,-5.020) {$\zab$};
  \node[mag0] at (2.030,-5.020) {$1$};
  \node[newzero] at (2.610,-5.020) {$0$};
  \node[zeroentry] at (0.290,-5.600) {$0$};
  \node[zeroentry] at (0.870,-5.600) {$0$};
  \node[mag1] at (1.450,-5.600) {$\zab$};
  \node[mag0] at (2.030,-5.600) {$1$};
  \node[zeroentry] at (2.610,-5.600) {$0$};
  \node[zeroentry] at (0.290,-6.180) {$0$};
  \node[zeroentry] at (0.870,-6.180) {$0$};
  \node[zeroentry] at (1.450,-6.180) {$0$};
  \node[mag0] at (2.030,-6.180) {$1$};
  \node[zeroentry] at (2.610,-6.180) {$0$};
  \draw[gridline] (0.000,-4.150) rectangle (2.900,-6.470);
  \draw[gridline, densely dotted] (2.320,-4.150) -- (2.320,-6.470);
  \draw[rotframe] (0.580,-4.150) rectangle (1.160,-6.470);
  \draw[rotframe] (2.320,-4.150) rectangle (2.900,-6.470);
  \draw[flow] (2.610,-6.690) to[bend left=30] (0.870,-6.690);
  \node[ttl] at (1.450,-3.870) {after $\Gamma_{2,5}$};
  \node[mag3] at (4.440,-4.440) {$\zab^{3}$};
  \node[mag2] at (5.020,-4.440) {$\zab^{2}$};
  \node[mag1] at (5.600,-4.440) {$\zab$};
  \node[mag0] at (6.180,-4.440) {$1$};
  \node[newzero] at (6.760,-4.440) {$0$};
  \node[zeroentry] at (4.440,-5.020) {$0$};
  \node[mag2] at (5.020,-5.020) {$\zab^{2}$};
  \node[mag1] at (5.600,-5.020) {$\zab$};
  \node[mag0] at (6.180,-5.020) {$1$};
  \node[zeroentry] at (6.760,-5.020) {$0$};
  \node[zeroentry] at (4.440,-5.600) {$0$};
  \node[zeroentry] at (5.020,-5.600) {$0$};
  \node[mag1] at (5.600,-5.600) {$\zab$};
  \node[mag0] at (6.180,-5.600) {$1$};
  \node[zeroentry] at (6.760,-5.600) {$0$};
  \node[zeroentry] at (4.440,-6.180) {$0$};
  \node[zeroentry] at (5.020,-6.180) {$0$};
  \node[zeroentry] at (5.600,-6.180) {$0$};
  \node[mag0] at (6.180,-6.180) {$1$};
  \node[zeroentry] at (6.760,-6.180) {$0$};
  \draw[gridline] (4.150,-4.150) rectangle (7.050,-6.470);
  \draw[gridline, densely dotted] (6.470,-4.150) -- (6.470,-6.470);
  \draw[rotframe] (4.150,-4.150) rectangle (4.730,-6.470);
  \draw[rotframe] (6.470,-4.150) rectangle (7.050,-6.470);
  \draw[flow] (6.760,-6.690) to[bend left=30] (4.440,-6.690);
  \node[ttl] at (5.600,-3.870) {$\big(\,T_{\zab,{new}}\ \ \mathbf{0}\,\big)$};
  \draw[stagearrow] (3.050,-1.160) -- (4.000,-1.160) node[midway, above, lab] {$\Gamma_{4,5}$};
  \draw[stagearrow] (7.200,-1.160) -- (8.150,-1.160) node[midway, above, lab] {$\Gamma_{3,5}$};
  \draw[stagearrow, rounded corners=6pt] (11.550,-1.160) -- (11.550,-3.310) -- (1.450,-3.310) node[midway, above, lab] {$\Gamma_{2,5}$} -- (1.450,-3.600);
  \draw[stagearrow] (3.050,-5.310) -- (4.000,-5.310) node[midway, above, lab] {$\Gamma_{1,5}$};
  \node[lab, anchor=west] at (7.550,-3.850) {order of magnitude of an entry:};
  \node[mag0, minimum size=0.3cm, font=\scriptsize] at (7.745,-4.320) {};
  \node[lab, anchor=west] at (7.900,-4.320) {$1$};
  \node[mag1, minimum size=0.3cm, font=\scriptsize] at (7.745,-4.680) {};
  \node[lab, anchor=west] at (7.900,-4.680) {$\zab$};
  \node[mag2, minimum size=0.3cm, font=\scriptsize] at (7.745,-5.040) {};
  \node[lab, anchor=west] at (7.900,-5.040) {$\zab^{2}$};
  \node[mag3, minimum size=0.3cm, font=\scriptsize] at (7.745,-5.400) {};
  \node[lab, anchor=west] at (7.900,-5.400) {$\zab^{3}$};
  \node[mag4, minimum size=0.3cm, font=\scriptsize] at (7.745,-5.760) {};
  \node[lab, anchor=west] at (7.900,-5.760) {$\zab^{4}$};
  \draw[rotframe] (7.650,-6.340) rectangle (7.840,-6.100);
  \node[lab, anchor=west] at (7.900,-6.220) {columns rotated ($\approx$ swapped)};
  \node[newzero, minimum size=0.3cm] at (7.745,-6.600) {$0$};
  \node[lab, anchor=west] at (7.900,-6.600) {entry annihilated in this step};
  \node[align=center, font=\small] at (5.600,-7.920)
    {$c_j=O(\zab)$, $|s_j|=1-O(\zab^2)$: each $\Gamma_{j,5}$ is essentially a swap of columns $j$ and $5$. See the formulas for $c_j$, $s_j$ in Figure \ref{fig:givens_mixing}.
     };
\end{tikzpicture}
 \caption{\label{fig:backward_prop_weights} An asymptotic analysis of backward propagation of the information carried by $\widetilde x_n$ into the updated TQ decomposition in the case of sequential scaling (\ref{eq:X_zab}) and for $\gamma_n=\gamma_{n+1}=0$ (Figure \ref{fig:givens_mixing}). The forgetting factor $\zab$ is assumed small. The magnitudes shift one column left,
     $(\zab^4,\zab^3,\zab^2,\zab,1)\to(\zab^3,\zab^2,\zab,1)$, and the oldest level $\zab^4$
     is pushed out.}
  \end{figure}

\begin{rem}\label{REM:HTH}
    Let $\gamma_n = 0$. These updates stem from the fact that  $H^T H = I_{r_x+1}$ and
    \begin{equation*}
      \begin{pmatrix}
           \zab T_\zab & \widetilde x_n
       \end{pmatrix} \begin{pmatrix}
           \widetilde Q^T & \mathbf 0 \\
           \mathbf 0 & 1
       \end{pmatrix}  = \begin{pmatrix}
           \zab T_\zab & \widetilde x_n
       \end{pmatrix} H^TH \begin{pmatrix}
           \widetilde Q^T & \mathbf 0 \\
           \mathbf 0 & 1
       \end{pmatrix} = \begin{pmatrix}
           T_{\zab,new} & \mathbf{0} 
       \end{pmatrix} \begin{pmatrix}
           \widetilde Q_{\zab, new}^T \\
           \widetilde q^T
       \end{pmatrix} = T_{\zab,new} \widetilde Q_{\zab, new}^T. 
    \end{equation*} 
    For $\widehat H = H(1:r_x,:)$, the cross product is not the identity ($\widehat H^T \widehat H \neq I_{r_x+1}$) and generally can not be inserted in-between a matrix product without changing it. Specific structure (zero column) is crucial here --  getting first $r_x$ columns of $ (T_{\zab,new} \ \ \mathbf{0} 
       ) = (\zab T_\zab \ \  \widetilde x_n
       ) H^T$ is equivalent to multiplying $(\zab T_\zab \ \  \widetilde x_n
       )$ by $\widehat H$ (and similarly for $\widetilde Q_{\zab, new}$).
\end{rem}
\subsection{Numerical aspects}\label{SS:TDsSDMDzab-NumAsp}
\noindent In the Sherman--Morrison formula based updates in \cite{zhang_DMD}, one updates the inverse of
positive definite $P=\widetilde X \widetilde X^T$, which in the weighted case translates into the inverse of 
$P_\zab = \widetilde X \Zab^2 \widetilde X^T = \widetilde X_{\zab}\widetilde X_{\zab}^T$. The problem of squared condition number $\kappa_2(P)=\kappa_2(\widetilde X)^2$ (as compared to the TQ--sDMD that depends on $\kappa_2(\widetilde X)$) may be amplified by $\Zab$ that introduces strong grading in the columns of $\widetilde X$. Since $\widetilde X_\zab = T_\zab\widetilde Q_\zab^T$, $P_{\zab}=T_{\zab}T_{\zab}^T$, the 
problem of ill--conditioning is less severe in TQ--sDMD$[\zab]$ because $\kappa_2(\widetilde X_{\zab})=\kappa_2(T_{\zab})=\sqrt{\kappa_2(P_{\zab})}$, but, unfortunately, it remains and must be addressed.  Namely, it follows from (\ref{eq:TQsdmd_xi_update}) that the columns of $T_{\zab}$ may become heavily graded. An important difference from using the cross--product $P_\zab$ is that the scaling $\Zab$ in $\widetilde X_\zab$ is column--wise and it is transferred to $T_\zab$ and $G_\zab$ matrices (with a possibility of cancelling to some extent), while in $P_\zab$ it is ``trapped'' in the cross product $\widetilde X \Zab^2 \widetilde X^T$ and inflates the condition number of $P_\zab$.

To illustrate, consider the 
scenario in which the forgetting is implemented as in (\ref{eq:X_zab}, \ref{eq:Y_zab}) and each new 
snapshot  $\x_{n+1}, \x_{n+2},...$ expands the previous orthogonal basis (in each iteration $Q_{x,new} \neq Q_x$). This is the simplest scenario since the information from snapshots does not mix (as it does when using Givens rotations to restore triangular form as demonstrated in Figure \ref{fig:givens_mixing}).  The scheme for how  matrix $T_\zab$ changes after assimilating $k$ such independent snapshots is 
{\small
\begin{equation}\label{eq:T_omega-extd-rank}\begin{pmatrix} 
\zab T_{\zab} & \widetilde x_n\cr \mathbf{0} & \gamma_n
\end{pmatrix} \rightarrow 
\begin{pmatrix} 
\zab^2 T_{\zab} & \zab \widetilde x_n & \ast \cr \mathbf{0} & \zab \gamma_n & \ast \cr
\mathbf{0} & \mathbf{0} &\gamma_{n+1}
\end{pmatrix} \rightarrow \cdots \rightarrow 
    T_{\zab,new(k)}=\begin{pmatrix}
        \zab^k T_{\zab} & \zab^{k-1}\widetilde x_n & \zab^{k-2}* & \cdots & * \\
        \mathbf{0} & \zab^{k-1} \gamma_{n} & \zab^{k-2}* & \cdots & *\\
        \mathbf{0} & \mathbf{0} & \zab^{k-2}\gamma_{n+1} & \cdots & * \\
        \vdots & \vdots & \ddots & \ddots & \vdots \\
        \mathbf{0} & \mathbf{0} & \mathbf{0} & \mathbf{0} & \gamma_{n+k-1}
    \end{pmatrix} = T_{\zab;1,new(k)} \Zab_{(k)},
\end{equation}}
where $*$ denotes the elements of $\widetilde x_{n+j}$, $j=1,\ldots, k-1$, $T_{\zab;1,new(k)}$ denotes the matrix that is obtained by starting updates of $T_{\zab}$ with the forgetting factor equal to one, and $\Zab_{(k)}=\mathrm{diag}(\zab^k,\ldots,\zab,1)$. Note that in this scenario, the change of $G_{\zab,new}$ is analogous, $G_{\zab,new(k)}=G_{\zab;1,new(k)} \Zab_{(k)}$ and thus $G_{\zab,new(k)}T_{\zab,new(k)}^{-1}=G_{\zab;1,new(k)}T_{\zab;1,new(k)}^{-1}$.
Updating (\ref{eq:T_omega-extd-rank}) is combined with the operations illustrated in Figure \ref{fig:givens_mixing} and Figure \ref{fig:backward_prop_weights}, so that the effect of the forgetting factor is nontrivial. 

\begin{rem}\label{rem:cond_T}
When solving a triangular system, it can be shown (\cite{higham-asna}, \S 8.2) that the forward (relative) error bound for solving a triangular system $Mx = y$ involves $\mathrm{cond}(M) = \| |M^{-1}| \: |M|\|_\infty$ ($|M|$ denotes matrix element--wise absolute value). This condition number is prone to being large if rows have off-diagonal elements which are large relative to the diagonal elements. 
When we are solving $\widetilde A = \Gyqom T_\zab^{-1}$, we are looking for $\widetilde A \in \R^{r_x \times r_x}$ such that $T_\zab^T \widetilde A ^T= \Gyqom ^T$.
For each row of the solution  $\widetilde A$, the upper error bound includes $\mathrm{cond}(T_\zab^T)$. If the scenario is as \eqref{eq:T_omega-extd-rank},  $T_\zab = T\Zab$ and 
$\mathrm{cond}(T_\zab^T) = \| |T^{-T}\Zab^{-1}| | \Zab T^T | \|_\infty =  \| |T^{-T}|\: \Zab^{-1} \cdot \Zab\: |T^T| \|_\infty = \mathrm{cond}(T^T)$.
This seems to indicate that the bound on relative error for the computed rows of $\widetilde A$ (obtained using $T_\zab$ and $\Gyqom $) remains approximately the same, independent of the scaling by $\Zab$. 

However, this holds for the solution of triangular systems with the assumption that the coefficient matrix is error free and the perturbation is solely from the backward error analysis of the backward substitutions; in that case it can be bounded for each row of $\widetilde A$ entry--wise\footnote{Here the absolute value and the inequality are understood entry--wise.} as $|\delta T_\zab|\leq \varepsilon |T_\zab|$, where $\varepsilon$ is of the order of $r_x$ times the roundoff unit.  On the other hand, in practical application of TQ--sDMD$[\zab]$ in floating--point arithmetic, all matrices are results of series of computational steps, so that the error in $computed(T_\zab)$ is not bounded element--wise. To see this, consider representation of (\ref{eq:T_omega-extd-rank}) in finite--precision computation.
$$
\begin{pmatrix} 
\zab (T_{\zab}+\Delta T_{\zab}) & \widetilde x_n+\Delta\widetilde x_n\cr \mathbf{0} & \gamma_n + \Delta\gamma_n
\end{pmatrix} \rightarrow 
\begin{pmatrix} 
\zab^2 (T_{\zab} +\delta T_{\zab} )& \zab (\widetilde x_n + \Delta\widetilde x_n) & \ast \cr \mathbf{0} & \zab (\gamma_n + \Delta\gamma_n) & \ast \cr
\mathbf{0} & \mathbf{0} &\gamma_{n+1}+\Delta\gamma_{n+1}
\end{pmatrix},\;\;\begin{pmatrix} \ast \cr \ast\end{pmatrix} = \widetilde x_{n+1}+\Delta x_{n+1} ,
$$
where $\|\Delta \widetilde x_n\|_2\leq \epsilon_n \|\widetilde x_n\|_2$, $\|\Delta \widetilde x_{n+1}\|_2\leq \epsilon_{n+1} \|\widetilde x_{n+1}\|_2$, $|\Delta\gamma_n| \leq \epsilon_n^\prime |\gamma_n|$, $|\Delta\gamma_{n+1}| \leq \epsilon_{n+1}^\prime |\gamma_{n+1}|$. Although the error bounds $\epsilon_n, \gamma_n, \ldots$ are small, these are not entry--wise bounds. Furthermore, the matrix $G_\zab$ is also computed and and $computed(G_\zeta)$ also has perturbations that cannot be estimated entry--wise; even if $\Delta G_{\zeta}$ can be nicely bounded column--wise, the same may not hold row--wise. In effect, the scaling by the powers of the forgetting factor can damage the accuracy of the computed Rayleigh quotient, and moderate $\mathrm{cond}(T_\zab^T)$ does not guarentee hifg accuracy in computed $\widetilde A$. This is illustrated  in Figure \ref{fig:weight_vort}.
\end{rem}

\subsection{Resetting TQ--sDMD$[\zab]$: truncation + compression}\label{SS=TQsDMDzab-Reset}
\noindent It is clear that, independent of the forgetting factor, the matrix $T_{\zab}$ may become severely ill--conditioned and that its near numerical singularity may not be visible on its diagonal. Furthermore, although sequential adding new snapshots and computing their low--rank representations one at a time is done by carefully implemented  Gram--Schmidt algorithm, the procedure is not necessarily overall rank revealing with respect to $T_{\zab}$. Further, it is clear from (\ref{eq:X_zab}, \ref{eq:Y_zab}, \ref{eq:T_omega-extd-rank}) that scaling long sequence with relatively small $\zab$ (e.g. $0.8^{200}\approx 4.1\cdot 10^{-20}$) not only increases the condition number but it also makes the oldest columns less relevant, reduces parts of $T_{\zab}$ to the level of noise, and potentially causes underflows and related exceptions in floating--point arithmetic. The latter issue is in particular important in large scale simulations where the computational efficiency (including reduced communication cost) is often gained using lower/mixed precision arithmetic with the range of normal floating--point numbers much narrower than the usual $64$--bit double precision format.

One possible course of action is to explicitly recompute rank revealing decomposition of $X_{\zab}$ ($\widetilde X_{\zab}$) and identify the direction that can be discarded with small error. This will require updating the matrix $Q$ and the key variables in the TQ--sDMD. 
To ease the notation, drop the index $\zab$ and consider $X = Q_x \widetilde X = Q_x T \widetilde Q^T$, where $T$ is numerically rank deficient. 

The following notation will be convenient to describe the global structure of the new algorithm. 
We say that TQ--sDMD$[\zab]$ is in state A if the new snapshot increases the basis $Q$, in state B if the new snapshot is just projected without adding a new direction (\S \ref{S=TQsDMD}), and in state C if the new proposed truncation and compression is applied. (See Figure \ref{FIG:A<>B<>truncate}.)
The main steps of the new proposed algorithm are outlined in the following subsections. 

\subsubsection{Rank revealing decomposition of $T$ and reduced low--rank representation of $X$}
For the rank revealing decomposition, to be concrete, here we choose the QR factorization with column pivoting of $T^T$ or, equivalently, the LQ factorization with row pivoting of $T$. It is not optimal as the SVD (in the sense of the  Eckart--Young--Mirsky theorem) but it performs well in practice and it is less expensive. 

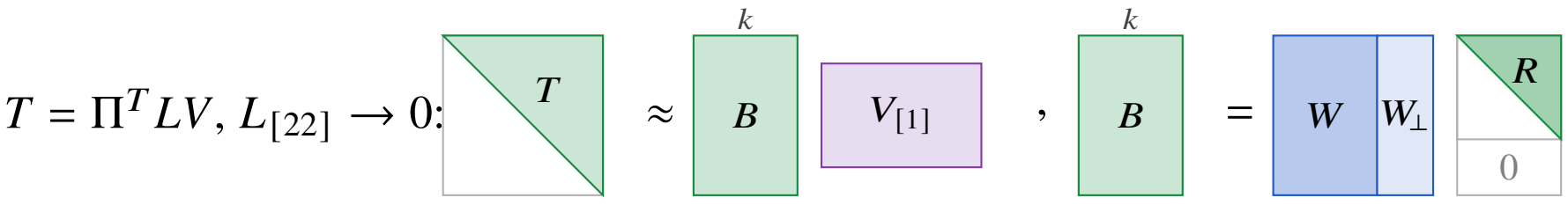
\begin{figure}[ht]
  \centering
\providecommand{\tqtruncAscale}{1}%
\providecommand{\tqmaxwidth}{\linewidth}%
\sbox0{\begin{tikzpicture}[>=stealth, line cap=round, scale=\tqtruncAscale]
  \definecolor{cbas}{RGB}{31,90,200}%
  \definecolor{ctri}{RGB}{20,140,60}%
  \definecolor{cv}{RGB}{130,60,170}%
  \definecolor{cg}{RGB}{230,130,0}%
  \definecolor{cdel}{RGB}{210,35,35}%
  \tikzset{
    outl/.style={draw=gray!60, thin},
    bas/.style={draw=cbas, fill=cbas!14, thin},
    basnew/.style={draw=cbas, fill=cbas!32, thin},
    tri/.style={draw=ctri, fill=ctri!22, thin},
    trinew/.style={draw=ctri, fill=ctri!40, thin},
    vv/.style={draw=cv, fill=cv!18, thin},
    vgray/.style={draw=gray!60, fill=gray!12, thin},
    gg/.style={draw=cg, fill=cg!20, thin},
    ggnew/.style={draw=cg, fill=cg!38, thin},
    del/.style={draw=cdel, fill=cdel!14, thin, densely dashed},
    impl/.style={draw=gray!70, densely dashed, thin},
    data/.style={draw=gray!70, fill=gray!10, thin},
    ident/.style={draw=gray!60, fill=white, thin},
    blab/.style={font=\scriptsize, inner sep=0pt},
    dlab/.style={font=\tiny, gray!50!black, inner sep=1.2pt},
    op/.style={font=\small},
    steplab/.style={font=\footnotesize\bfseries, anchor=west, gray!30!black},
    note/.style={font=\footnotesize, anchor=west, align=left},
    lab/.style={font=\footnotesize},
    bracearrow/.style={->, gray!60!black, thin},
  }
  \node[op] at (1.750,-0.750) {$T=\Pi^T LV$, $L_{[22]}\to 0$:\ \ \ \ };
  \draw[outl] (3.250,-0.150) rectangle (4.450,-1.350);
  \draw[tri] (3.250,-0.150) -- (4.450,-0.150) -- (4.450,-1.350) -- cycle;
  \node[blab] at (4.042,-0.558) {$T$};
  \node[op] at (4.880,-0.750) {$\approx$};
  \draw[tri] (5.130,-0.150) rectangle (5.910,-1.350);
  \node[blab] at (5.520,-0.750) {$B$};
  \node[dlab, anchor=south] at (5.520,-0.150) {$k$};
  \draw[vv] (6.090,-0.360) rectangle (7.290,-1.140);
  \node[blab] at (6.690,-0.750) {$V_{[1]}$};
  \node[op] at (7.570,-0.750) {};
  \node[op] at (7.745,-0.750) {,};
  \node[op] at (7.920,-0.750) {};
  \draw[tri] (8.020,-0.150) rectangle (8.800,-1.350);
  \node[blab] at (8.410,-0.750) {$B$};
  \node[dlab, anchor=south] at (8.410,-0.150) {$k$};
  \node[op] at (9.230,-0.750) {$=$};
  \draw[basnew] (9.480,-0.150) rectangle (10.260,-1.350);
  \node[blab] at (9.870,-0.750) {$W$};
  \draw[bas] (10.260,-0.150) rectangle (10.680,-1.350);
  \node[blab] at (10.470,-0.750) {$W_{\!\perp}$};
  \draw[outl] (10.860,-0.150) rectangle (11.640,-1.350);
  \draw[outl] (10.860,-0.150) rectangle (11.640,-0.930);
  \draw[trinew] (10.860,-0.150) -- (11.640,-0.150) -- (11.640,-0.930) -- cycle;
  \node[blab] at (11.375,-0.415) {$R$};
  \node[blab, text=gray] at (11.250,-1.140) {$0$};
\end{tikzpicture}}
\ifdim\wd0>\tqmaxwidth\resizebox{\tqmaxwidth}{!}{\usebox0}\else\usebox0\fi
 \caption{\label{FIG:TQsDMD-trunc1} Rank  revealing decomposition of $T$ using the LQ factorization with row pivoting of $T$ (see (\ref{eq:LQofPIT})), truncation and an additional QR factorization}
\end{figure}

Write this decomposition as $\Pi T = L V$, i.e.
\begin{equation}\label{eq:LQofPIT}
T = \Pi^T L V = \Pi^T\begin{pmatrix} L_{[11]} & 0 \cr L_{[21]} & L_{[22]} \end{pmatrix} \approx B V_{[1]},\;\; B = \Pi^T \begin{pmatrix} L_{[11]} \cr L_{[21]}\end{pmatrix}\in\R^{r_x\times k},\;
V_{[1]}=V(1:k,1:r_x),\; V_{[1]}V_{[1]}^T=I_k ,
\end{equation}
$k<r_x$, and the quality of the approximation is determined by $\eta=\|L_{[22]}\|_F$.
(In an implementation, $\eta$ is compared with a user--supplied threshold that is consistent with other threshold used for low--rank representations of $X$ and $Y$.)
At this point, $X = Q_x T\widetilde Q^T \approx Q_x B V_{[1]}\widetilde Q^T = Q_x B (\widetilde Q V_{[1]}^T)^T$ (Figure \ref{FIG:TQsDMD-trunc1}). 

Clearly, this approximate representation of $X$ does not use all directions in the range of $Q_x$ and the next step is to filter out the unused directions. To that end, let 
$$
B = \widehat W \begin{pmatrix} R \cr 0\end{pmatrix}= W R,\;\;\widehat{W}=\begin{pmatrix} W & W_{\perp}\end{pmatrix} ,\;\;W\in\R^{r_x\times k},
$$
be the QR factorization of $B$, so that $X \approx X^\prime = Q_x \widehat W \left(\begin{smallmatrix} R \cr 0\end{smallmatrix}\right)(\widetilde QV_{[1]}^T)^T$. 
Obviously, $Q_x W$ is enough to represent $X^\prime$, 
\begin{equation}\label{eq:tildeT}
X^\prime = Q_x^\prime T^\prime (\widetilde Q^\prime)^T,\;\;Q_x^\prime = Q_x W \in \R^{r_x\times k},\;\;T^\prime = R \in\R^{k\times k}, \;\; \widetilde Q^\prime = \widetilde Q V_{[1]}^T.
\end{equation}
If the original representation of the data $X=Q_x T\widetilde Q^T$ (which in numerical implementation already contains truncation with some prescribed tolerance) is replaced (this step is implicit) with $X^\prime = Q_x^\prime T^\prime (\widetilde Q^\prime)^T$, then 
\begin{equation}\label{eq:X-Xprime}
\Delta X = X-X^\prime = Q_x \Delta T\widetilde Q^T,\;\;\Delta T=T-BV_{[1]} = \Pi^T\begin{pmatrix} \mathbf{0}\cr L_{[22]}\end{pmatrix}V_{[2]},\;\;
\|X-X^\prime\|_F = \|\Delta T\|_F = \|L_{[22]}\|_F=\eta.
\end{equation}
This means that the threshold for $\eta$ should be of the same order as the threshold that is used in the numerical representation $X=Q_x\widetilde X$.
\subsubsection{Updating the Rayleigh quotient $\widetilde A$}
\noindent Since $X$ and $Y$ share the same basis $Q$, $\widehat W$ must update the entire basis $Q$.
Let $D_W =\widehat W \oplus I_{r-r_x}=\mathrm{diag}(\widehat W,I_{r-r_x})$  in state A, and  $D_W=\widehat W$ in state B.  Recall that in state B, $r=r_x$ and $Q_x=Q$; in state A, $r=r_x+1$, $Q=(Q_x \, \widehat q)$, so with this notation and proper context dependent interpretation, same formulas are used for both states.

Let $Q$ be updated as $Q^\prime = Q D_W = \begin{pmatrix} Q^\prime_x & Q^\prime_{\perp}\end{pmatrix}$, $Q^\prime_x=Q^\prime(:,1:k)$. 
Then
$Y=Q\widetilde Y = Q^\prime \widetilde Y^\prime$, with $\widetilde Y^\prime = D_W^T \widetilde Y$. Since $\widetilde Y$ is not stored, this updating is not done explicitly. Instead, its effect to the matrix $G=\widetilde Y\widetilde Q$ is implemented as $G^\prime = D_W^T G V_{[1]}^T=D_W^T\widetilde Y\widetilde QV_{[1]}^T = \widetilde Y^\prime\widetilde Q^\prime$.

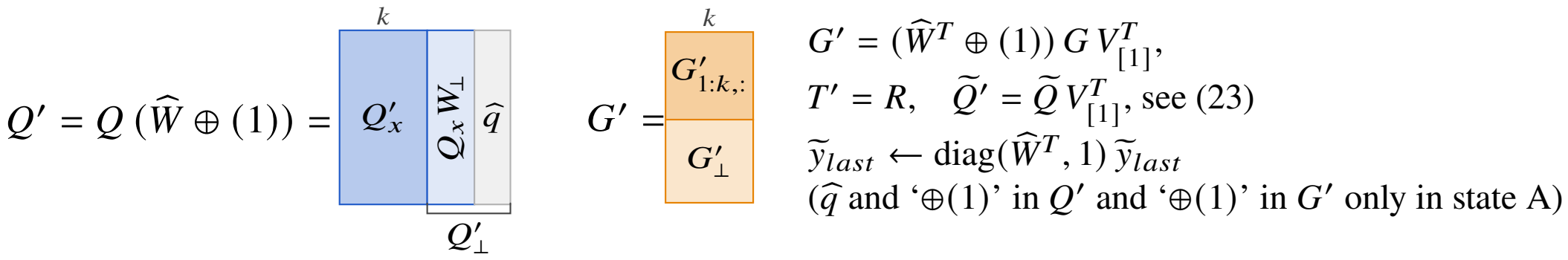
\begin{figure}[ht]
  \centering
\providecommand{\tqtruncBscale}{1}%
\providecommand{\tqmaxwidth}{\linewidth}%
\sbox0{\begin{tikzpicture}[>=stealth, line cap=round, scale=\tqtruncBscale]
  \definecolor{cbas}{RGB}{31,90,200}%
  \definecolor{ctri}{RGB}{20,140,60}%
  \definecolor{cv}{RGB}{130,60,170}%
  \definecolor{cg}{RGB}{230,130,0}%
  \definecolor{cdel}{RGB}{210,35,35}%
  \tikzset{
    outl/.style={draw=gray!60, thin},
    bas/.style={draw=cbas, fill=cbas!14, thin},
    basnew/.style={draw=cbas, fill=cbas!32, thin},
    tri/.style={draw=ctri, fill=ctri!22, thin},
    trinew/.style={draw=ctri, fill=ctri!40, thin},
    vv/.style={draw=cv, fill=cv!18, thin},
    vgray/.style={draw=gray!60, fill=gray!12, thin},
    gg/.style={draw=cg, fill=cg!20, thin},
    ggnew/.style={draw=cg, fill=cg!38, thin},
    del/.style={draw=cdel, fill=cdel!14, thin, densely dashed},
    impl/.style={draw=gray!70, densely dashed, thin},
    data/.style={draw=gray!70, fill=gray!10, thin},
    ident/.style={draw=gray!60, fill=white, thin},
    blab/.style={font=\scriptsize, inner sep=0pt},
    dlab/.style={font=\tiny, gray!50!black, inner sep=1.2pt},
    op/.style={font=\small},
    steplab/.style={font=\footnotesize\bfseries, anchor=west, gray!30!black},
    note/.style={font=\footnotesize, anchor=west, align=left},
    lab/.style={font=\footnotesize},
    bracearrow/.style={->, gray!60!black, thin},
  }
  \node[op] at (1.425,-3.225) {$Q^\prime = Q\,(\widehat W\oplus (1))=\;\;\;\;\;\;\;$};\ \ \ 
  \draw[basnew] (2.600,-2.450) rectangle (3.380,-4.000);
  \node[blab] at (2.990,-3.225) {$Q_x'$};
  \draw[bas] (3.380,-2.450) rectangle (3.800,-4.000);
  \node[blab, rotate=90] at (3.590,-3.225) {$Q_x W_{\!\perp}$};
  \draw[vgray] (3.800,-2.450) rectangle (4.120,-4.000);
  \node[blab] at (3.960,-3.225) {$\widehat q$};
  \node[dlab, anchor=south] at (2.990,-2.450) {$k$};
  \draw[gray!55!black, thin] (3.380,-3.990) -- (3.380,-4.080) -- (4.120,-4.080) -- (4.120,-3.990);
  \node[blab, anchor=north, inner sep=1.5pt] at (3.750,-4.100) {$Q^\prime_\perp$};
  \node[op] at (4.550,-3.225) {};
  \node[op] at (5.150,-3.225) {$G'=$};
  \draw[ggnew] (5.500,-2.465) rectangle (6.280,-3.245);
  \node[blab] at (5.890,-2.855) {$G'_{1:k,:}$};
  \draw[gg] (5.500,-3.245) rectangle (6.280,-3.985);
  \node[blab] at (5.890,-3.615) {$G'_\perp$};
  \node[dlab, anchor=south] at (5.890,-2.465) {$k$};
  \node[note] at (6.630,-3.225) {$G'=(\widehat W^{T}\oplus (1))\,G\,V_{[1]}^{T}$,\\ $T'=R$,\quad $\widetilde Q'=\widetilde Q\,V_{[1]}^{T}$, see (\ref{eq:tildeT})\\ $\widetilde y_{last}\leftarrow\mathrm{diag}(\widehat W^{T},1)\,\widetilde y_{last}$\\ ($\widehat q$ and `$\oplus (1)$' in $Q^\prime$ and `$\oplus (1)$' in $G^\prime$ only in state A)};
\end{tikzpicture}}
\ifdim\wd0>\tqmaxwidth\resizebox{\tqmaxwidth}{!}{\usebox0}\else\usebox0\fi
 \caption{\label{FIG:TQsDMD-trunc2} The column dimension of $Q_{\perp}^\prime=Q^\prime(:,k+1:end)$ depends on the state (A, B, C). Rayleigh quotient $G^\prime(1{:}k,:)(T^\prime)^{-1}$ and residuals from $G^\prime_{\perp}=G^\prime(k+1:r_x,:)$ are available in every state. 
 }
\end{figure}

Note that, up to the error of the truncation in (\ref{eq:LQofPIT}), the DMD matrix $A$ is defined by 
$A Q_x^\prime T^\prime (\widetilde Q^\prime)^T \approx Q^\prime \widetilde Y^\prime$, implying that $A Q_x^\prime \approx Q^\prime\widetilde Y^\prime(\widetilde Q^\prime)^T(T^\prime)^{-1}$ and the Rayleigh quotient $\widetilde A = (Q_x^\prime)^T AQ_x^\prime = (Q_x^\prime)^T Q^\prime \widetilde Y^\prime\widetilde Q^\prime (T^\prime)^{-1}$ reads
\begin{equation}
\widetilde A = (Q_x^\prime)^T AQ_x^\prime = \begin{pmatrix} I_k & \mathbf{0}\end{pmatrix}\widetilde Y^\prime\widetilde Q^\prime (T^\prime)^{-1} = G^\prime(1:k,:)(T^\prime)^{-1} .
\end{equation}
Since 
\begin{eqnarray}
A Q_x^\prime &=& \begin{pmatrix} Q_x^\prime & Q^\prime_{\perp}\end{pmatrix} G^\prime (T^\prime)^{-1} = Q_x^\prime G^\prime(1:k,1:k)(T^\prime)^{-1} + Q^\prime_{\perp}G^\prime(k+1:r_x,1:k)(T^\prime)^{-1} \\  
&=& Q_x^\prime \widetilde A +  Q^\prime_{\perp}G^\prime(k+1:r_x,1:k)(T^\prime)^{-1}, \label{eq:AQx-Arnoldi-like}
\end{eqnarray}
every eigenpair $(\lambda,v)$ of $\widetilde A$ is lifted to the corresponding approximate eigenpair $(\lambda, Q_x v)$ of $A$, with the residual 
\begin{equation}\label{eq;Krylov-block-rezid}
r = A (Q_x v) - \lambda (Q_x v) = Q^\prime_{\perp}G_\perp^\prime(T^\prime)^{-1} v,\;\;
\|r\|_2 = \| G_\perp^\prime(T^\prime)^{-1} v\|_2 ,
\end{equation}
{where $G_\perp^\prime = G^\prime(k+1:r_x,1:k)$.}
Note that (\ref{eq:AQx-Arnoldi-like}) is an Arnoldi--type relation, and that the matrix $G^\prime$ encodes information on both the Rayleigh quotient and on the residuals of the computed approximate eigenpairs of the DMD matrix. See Algorithm \ref{ALG:DMD_TQ}, Remark \ref{rem:zero_res} and Figure \ref{FIG:TQsDMD-trunc2}. 
\begin{rem}
Let us examine the effect on $Q$ when we multiply $Q_x$ by $D_W$. If $Q \neq Q_x$ (state A) that means that the newest snapshot $\y_n$ expanded the basis $Q_x$ with a new direction ($\widehat q$). Then $\mathcal{R}(Q_xD_W) \subsetneq \mathcal{R}(Q_x)$. Since  $\y_n$ was linearly independent of $Q_x$, it will also be linearly independent of  $Q_xD_W$. Now let $Q = Q_x$ (state B). It is possible that $\y_n \in \mathcal{R}(Q_x)$ but $\y_n \notin \mathcal{R}(Q_xD_W)$ (it is also possible $\y_n \in \mathcal{R}(Q_xD_W)$). Furthermore, it should be clear that the new orthogonal direction from $\y_n$ (obtained for example using Gram-Schmidt procedure) will  be different when orthogonalizing it with respect to $Q_xD_W$ instead of $Q_x$.
\end{rem}

\subsubsection{Restoring the single basis representation}\label{s:weighted-reorth_yn}
The last detail that must be resolved is the relation between $Q^\prime$ and $Q_x^\prime$. Two separate bases are required for $X$ and $Y$. In fact, even the scheme that is designated as ``single basis''  actually works with two bases ($Q_x$ and $Q$), but they coincide or differ only by one vector (since $Y$ is just shifted $X$). 

Replacing $X$ with $X^\prime$ induces a perturbation $\Delta X=X-X^\prime$ whose size is controlled by the truncation parameter $\eta$ as shown in (\ref{eq:X-Xprime}). The truncation has annihilated component of $X$ in the range of $Q^\prime_{\perp}=Q_x W_{\perp}$, 
$$
X = Q_x (B V_{[1]} + \Delta T)\widetilde Q^T = \begin{pmatrix} Q_x W & Q_x W_{\perp}\end{pmatrix}\left( \begin{pmatrix} R \cr \mathbf{0}\end{pmatrix} + \widehat W^T \Delta T\right)\widetilde Q^T = Q_x^\prime T^\prime (\widetilde Q^\prime)^T + \underbrace{Q^\prime_{\perp} W_{\perp}^T \Delta T \widetilde Q^T}_{\mathrm{truncated}} ,
$$
and the component of $Y$ in $\mathcal{R}(Q^\prime_{\perp})$ is
$$
(Q^\prime_{\perp})^T Y = \begin{pmatrix} (Q^\prime_{\perp})^T X(:,2:n-1), (Q^\prime_{\perp})^T \y_{n-1}\end{pmatrix} = \begin{pmatrix} \Delta Y_{\perp} &  (Q^\prime_{\perp})^T \y_{n-1} \end{pmatrix},\;\;
\|\Delta Y_{\perp}\|_F \leq \eta.
$$
Ignoring (truncating) $\Delta Y_{\perp}$ incurs an error in $Y$ that is of the same order as the already committed $\Delta X$ in replacing  $X$ with $X^\prime$. Let $Y^\prime$ be thus obtained approximation of $Y$.  
\paragraph*{\underline{Representation of $Y$ in compressed basis}.}
Any change in $Y$ must be consistently transferred to the corresponding change of 
$G^\prime=D_W^T G V_1^T = D_W^T Q^T Y \widetilde Q^\prime$, i.e. of (see Figure \ref{FIG:TQsDMD-trunc2}) 
$$
G^\prime_{\perp}= (Q^\prime_{\perp})^T Y\widetilde Q^\prime = \begin{pmatrix} \Delta Y_{\perp} & \y_{n-1}^\perp \end{pmatrix}\widetilde Q^\prime \approx 
\begin{pmatrix} \mathbf{0} & \y_{n-1}^\perp \end{pmatrix}\widetilde Q^\prime = \y_{n-1}^\perp g ,\;\;\mbox{where } \y_{n-1}^\perp = (Q^\prime_{\perp})^T\y_{n-1}, \; g= \widetilde Q^\prime(end,:). 
$$
Hence, once $Y^\prime$ is accepted instead of $Y$, $G^\prime_{\perp}$ becomes  rank one matrix $G^{\prime\prime}_{\perp}=\y_{n-1}^\perp g$.

It is important to preserve the consistency of the dynamics of the single trajectory that generated the data meaning that only one direction (in addition to $Q^\prime_x$) should suffice for the ``single basis'' representation for both $X^\prime$ and $Y^\prime$.

We can think of $\y_{n-1}^\perp$ as the additional part of $\y_{n-1}$ that was not captured by $Q_x^\prime$. We use $\y_{n-1}^\perp$ to generate the required direction orthogonal to the range of $Q_x$ as follows. First, write $Y^\prime$ as 
$$
Y^\prime = Q_x^\prime \widetilde Y'_{[1]} + Q^\prime_{\perp} \begin{pmatrix} \mathbf{0} & \y_{n-1}^\perp\end{pmatrix},\;\;\widetilde Y^\prime = D_W^T\widetilde Y=\begin{pmatrix} \widetilde Y^\prime_{[1]} \cr \widetilde Y^\prime_{[2]}\end{pmatrix} 
 = \begin{pmatrix}
    \bigstar & \bigstar \\
    \mathbf{0} & \y_{n-1}^\perp
\end{pmatrix}
,\;\; \widetilde Y^\prime_{[1]} = \widetilde Y^\prime(1:k,:),\;\widetilde Y^\prime_{[2]}=\begin{pmatrix} \mathbf{0} & \y_{n-1}^\perp\end{pmatrix} .
$$
If $\y_{n-1}^\perp = \mathbf{0}$, $Q' = Q_x'$. If it is not, our idea is to use an orthogonal matrix $\Theta$ that would turn $\widetilde Y_{[2]}^\prime$ into $\left( \begin{smallmatrix}
    \mathbf 0 & \gamma_\perp \\
    \mathbf{0} & \mathbf{0}
\end{smallmatrix}\right)$, with $\gamma_\perp \in \R$. Then the new orthogonal direction $\y_{n-1}$ brings is obtained from $Q_\perp^\prime$ as $(Q_\perp^\prime \Theta)(:, 1)$. 

Let $\Theta = \Theta^T$ be the Householder reflector such that
$\Theta \y_{n-1}^\perp = \begin{pmatrix} \gamma_\perp & 0\, \ldots \, 0\end{pmatrix}^T$, $\gamma_\perp=\|\y_{n-1}^\perp\|_2$. Then
\begin{eqnarray}
Y^\prime &=& Q_x^\prime \widetilde Y'_{[1]} + (Q^\prime_{\perp}\Theta) \Theta \begin{pmatrix} \mathbf{0} & \y_{n-1}^\perp\end{pmatrix} =  Q_x^\prime \widetilde Y'_{[1]} + (Q^\prime_{\perp}\Theta) \begin{pmatrix}  \mathbf{0} & \gamma_\perp \cr \mathbf{0} &  \mathbf{0}\end{pmatrix}  
= Q_x^\prime \widetilde Y'_{[1]} + \begin{pmatrix} \mathbf{0} & \gamma_{\perp}Q^{\prime\prime}_{\perp}(:,1) \end{pmatrix} \label{eq:YQp-compress1}\\ &=& 
\begin{pmatrix} Q_x^\prime & q_\perp\end{pmatrix} \begin{pmatrix} \widetilde Y'_{[1]}(:,1:end-1) & \widetilde Y'_{[1]}(:,end) \cr \mathbf{0} & \gamma_{\perp}\end{pmatrix}
,\;\;\mbox{where } q_\perp = Q^{\prime\prime}_{\perp}(:,1), \;
Q^{\prime\prime}_{\perp} = Q^\prime_{\perp}\Theta .\label{eq:YQp-compress2}
\end{eqnarray}
As before, the new direction is accepted if $\gamma_{\perp} > \mathrm{tol}$ (the computation is in state A); otherwise it is rejected and the computation is in state B. (These options are shown as red arrows in Figure \ref{FIG:A<>B<>truncate}.) This change of $Y$ implies that $G^{\prime\prime}_\perp$ becomes (See Figure \ref{FIG:TQsDMD-trunc3}.)
\begin{equation}\label{eq:YQp-compress3}
G^{\prime\prime\prime}_\perp = \Theta G^{\prime\prime}_\perp = \Theta \y_{n-1}^\perp g = \begin{pmatrix}\gamma_{\perp} \cr \mathbf{0} \end{pmatrix} g \;\;(\mbox{Note that }\Theta G^\prime_\perp = \begin{pmatrix} \gamma_\perp g \cr O(\eta)\end{pmatrix}).
\end{equation}
 \paragraph*{\underline{Rayleigh quotient and the residuals}.} The formula for the Rayleigh quotient $\widetilde A$ is unaffected by this compression of $Q^\prime_\perp$, so that the matrix $G$ finally reads
$$
G^{\prime\prime}=\begin{pmatrix} G^{\prime}(1:k,:) \cr
\gamma_{\perp}g\end{pmatrix} = \begin{pmatrix} \widetilde A \cr
\gamma_{\perp}g\end{pmatrix}
$$
and from (\ref{eq:AQx-Arnoldi-like}) it follows that 
\begin{equation}\label{eq:Krylov-decomp}
A Q_x^\prime = Q_x^\prime \widetilde A + \gamma_\perp\, q_\perp\, g\, (T^\prime)^{-1} .
\end{equation}
This is a general form of the Krylov decompostion, advocated by Stewart \cite{Stewart-Krylov-Schur-2002}, where for an eigenpair $(\lambda,v)$ of $\widetilde A$, the residual for the corresponding approximate eigenpair $(\lambda, Q_x^\prime v)$ of $A$ can be computed as
\begin{equation}\label{eq:Krylov-dec-resid}
r = A (Q_x^\prime v) - \lambda (Q_x^\prime v) = 
\gamma_{\perp}\, q_{\perp}\, g\,(T^\prime)^{-1} v .
\end{equation}
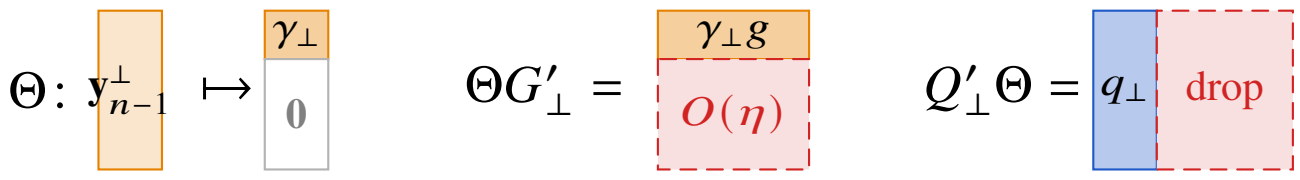
\begin{figure}[ht]
  \centering
\providecommand{\tqtruncCscale}{1}%
\providecommand{\tqmaxwidth}{\linewidth}%
\sbox0{\begin{tikzpicture}[>=stealth, line cap=round, scale=\tqtruncCscale]
  \definecolor{cbas}{RGB}{31,90,200}%
  \definecolor{ctri}{RGB}{20,140,60}%
  \definecolor{cv}{RGB}{130,60,170}%
  \definecolor{cg}{RGB}{230,130,0}%
  \definecolor{cdel}{RGB}{210,35,35}%
  \tikzset{
    outl/.style={draw=gray!60, thin},
    bas/.style={draw=cbas, fill=cbas!14, thin},
    basnew/.style={draw=cbas, fill=cbas!32, thin},
    tri/.style={draw=ctri, fill=ctri!22, thin},
    trinew/.style={draw=ctri, fill=ctri!40, thin},
    vv/.style={draw=cv, fill=cv!18, thin},
    vgray/.style={draw=gray!60, fill=gray!12, thin},
    gg/.style={draw=cg, fill=cg!20, thin},
    ggnew/.style={draw=cg, fill=cg!38, thin},
    del/.style={draw=cdel, fill=cdel!14, thin, densely dashed},
    impl/.style={draw=gray!70, densely dashed, thin},
    data/.style={draw=gray!70, fill=gray!10, thin},
    ident/.style={draw=gray!60, fill=white, thin},
    blab/.style={font=\scriptsize, inner sep=0pt},
    dlab/.style={font=\tiny, gray!50!black, inner sep=1.2pt},
    op/.style={font=\small},
    steplab/.style={font=\footnotesize\bfseries, anchor=west, gray!30!black},
    note/.style={font=\footnotesize, anchor=west, align=left},
    lab/.style={font=\footnotesize},
    bracearrow/.style={->, gray!60!black, thin},
  }
  \node[op] at (0.650,-5.925) {$\Theta\!:$};
  \draw[gg] (1.050,-5.400) rectangle (1.470,-6.450);
  \node[blab] at (1.260,-5.925) {$\y_{n-1}^\perp$};
  \node[op] at (1.900,-5.925) {$\mapsto$};
  \draw[ggnew] (2.150,-5.400) rectangle (2.570,-5.720);
  \node[blab] at (2.360,-5.560) {$\gamma_\perp$};
  \draw[ident] (2.150,-5.720) rectangle (2.570,-6.450);
  \node[blab, text=gray] at (2.360,-6.085) {$\mathbf{0}$};
  \node[op] at (3.000,-5.925) {};
  \node[op] at (4.000,-5.925) {$\Theta G'_\perp=$};
  \draw[ggnew] (4.750,-5.400) rectangle (5.750,-5.720);
  \node[blab] at (5.250,-5.560) {$\gamma_\perp g$};
  \draw[del] (4.750,-5.720) rectangle (5.750,-6.450);
  \node[blab, text=cdel] at (5.250,-6.085) {$O(\eta)$};
  \node[op] at (6.180,-5.925) {};
  \node[op] at (7.030,-5.925) {$Q^\prime_\perp \Theta=$};
  \draw[basnew] (7.630,-5.400) rectangle (8.050,-6.450);
  \node[blab] at (7.840,-5.925) {$q_\perp$};
  \draw[del] (8.050,-5.400) rectangle (8.950,-6.450);
  \node[blab, text=cdel] at (8.500,-5.925) {drop};
\end{tikzpicture}}
\ifdim\wd0>\tqmaxwidth\resizebox{\tqmaxwidth}{!}{\usebox0}\else\usebox0\fi
 \caption{\label{FIG:TQsDMD-trunc3} The component of $Y$ in the range of $Q^\prime_\perp$ is reduced to one direction, as in (\ref{eq:YQp-compress1}, \ref{eq:YQp-compress2}, \ref{eq:YQp-compress3}). }
\end{figure}
\begin{rem}
The residuals in (\ref{eq;Krylov-block-rezid},\ref{eq:Krylov-dec-resid}) include the inverse of $T^\prime$, which in the case of scaling by forgetting factors may include strong column grading with the leading columns becoming possibly very tiny. 
However, it follows from (\ref{eq:TQsdmd_xi_update}) that as long the algorithm is in state A, $G$ is scaled in the same way as $T$, so that this grading cancels in the formula for the residual. 
\end{rem}
\subsubsection{Overal strucure and further development}\label{TQsDMDzab-Strucure}
\begin{figure}[ht]
  \centering
\providecommand{\tqalgoscale}{0.85}%
\providecommand{\tqmaxwidth}{\linewidth}%
\sbox0{\begin{tikzpicture}[>=stealth, line cap=round, scale=\tqalgoscale]
  \definecolor{cbas}{RGB}{31,90,200}%
  \definecolor{ctri}{RGB}{20,140,60}%
  \definecolor{cv}{RGB}{130,60,170}%
  \definecolor{cg}{RGB}{230,130,0}%
  \definecolor{cdel}{RGB}{210,35,35}%
  \tikzset{
    outl/.style={draw=gray!60, thin},
    bas/.style={draw=cbas, fill=cbas!14, thin},
    basnew/.style={draw=cbas, fill=cbas!32, thin},
    tri/.style={draw=ctri, fill=ctri!22, thin},
    trinew/.style={draw=ctri, fill=ctri!40, thin},
    vv/.style={draw=cv, fill=cv!18, thin},
    vgray/.style={draw=gray!60, fill=gray!12, thin},
    gg/.style={draw=cg, fill=cg!20, thin},
    ggnew/.style={draw=cg, fill=cg!38, thin},
    del/.style={draw=cdel, fill=cdel!14, thin, densely dashed},
    impl/.style={draw=gray!70, densely dashed, thin},
    data/.style={draw=gray!70, fill=gray!10, thin},
    ident/.style={draw=gray!60, fill=white, thin},
    blab/.style={font=\scriptsize, inner sep=0pt},
    dlab/.style={font=\tiny, gray!50!black, inner sep=1.2pt},
    op/.style={font=\small},
    steplab/.style={font=\footnotesize\bfseries, anchor=west, gray!30!black},
    note/.style={font=\footnotesize, anchor=west, align=left},
    lab/.style={font=\footnotesize},
    bracearrow/.style={->, gray!60!black, thin},
  }
  \node[draw=cbas, fill=cbas!12, circle, minimum size=2.2cm, align=center, font=\small] (A) at (0,0) {state A\\[1pt] $r=r_x+1$\\[2pt] {\scriptsize next $X$-update:}\\[-1pt] {\scriptsize bordering}};
  \node[draw=ctri, fill=ctri!14, circle, minimum size=2.2cm, align=center, font=\small] (B) at (7.5,0) {state B\\[1pt] $r=r_x$\\[2pt] {\scriptsize next $X$-update:}\\[-1pt] {\scriptsize Givens RQ}};
  \node[draw=cdel, fill=cdel!8, rounded corners, densely dashed, align=center, font=\small, inner sep=5pt] (TR) at (3.75,-3.1) {state C truncation + compression\\[1pt] {\scriptsize RR decomposition of $T$, rotate $X$ part, compress $Q^\prime_{\perp}$, update}};
  \draw[->, thick, gray!60!black] (A) to[bend left=20] node[above, lab] {new snapshot projected} (B);
  \draw[->, thick, gray!60!black] (B) to[bend left=20] node[below, lab] {new snapshot adds a direction} (A);
  \draw[->, thick, gray!60!black] (A) edge[loop above, looseness=5, min distance=1cm] node[above, lab] {new snapshot adds a direction} (A);
  \draw[->, thick, gray!60!black] (B) edge[loop above, looseness=5, min distance=1cm] node[above, lab] {new snapshot projected} (B);
  \draw[->, thick, cdel!80!black, densely dashed] (A.south) to[bend right=25] node[left, lab, text=cdel!80!black, align=right] {$\kappa(T)>\mathrm{tol}_\kappa$\\ (or $r_x=r_{\max}$)} (TR.west);
  \draw[->, thick, cdel!80!black, densely dashed] (B.south) to[bend left=25] node[right, lab, text=cdel!80!black, align=left] {$\kappa(T)>\mathrm{tol}_\kappa$\\ (or $r_x=r_{\max}$)} (TR.east);
  \draw[->, thick, cdel!80!black] (TR.north west) to[bend left=12] node[pos=0.55, right, lab, text=cdel!80!black] {$\gamma_\perp>\mathrm{tol}$} (A.south east);
  \draw[->, thick, cdel!80!black] (TR.north east) to[bend right=12] node[pos=0.55, left, lab, text=cdel!80!black] {$\gamma_\perp\le\mathrm{tol}$} (B.south west);
\end{tikzpicture}}
\ifdim\wd0>\tqmaxwidth\resizebox{\tqmaxwidth}{!}{\usebox0}\else\usebox0\fi
 \caption{\label{FIG:A<>B<>truncate} Gray: one streaming step; Red: occasional truncation depending on $\kappa(T)$, where $\kappa(\cdot)$ is some convenient condition number that can be estimated , for instance using an ICE (incremental condition estimator). In state C, $r_x$ is set to $k$, and $r$ is $k$ or $k+1$, depending on $\gamma_\perp$.}
\end{figure}
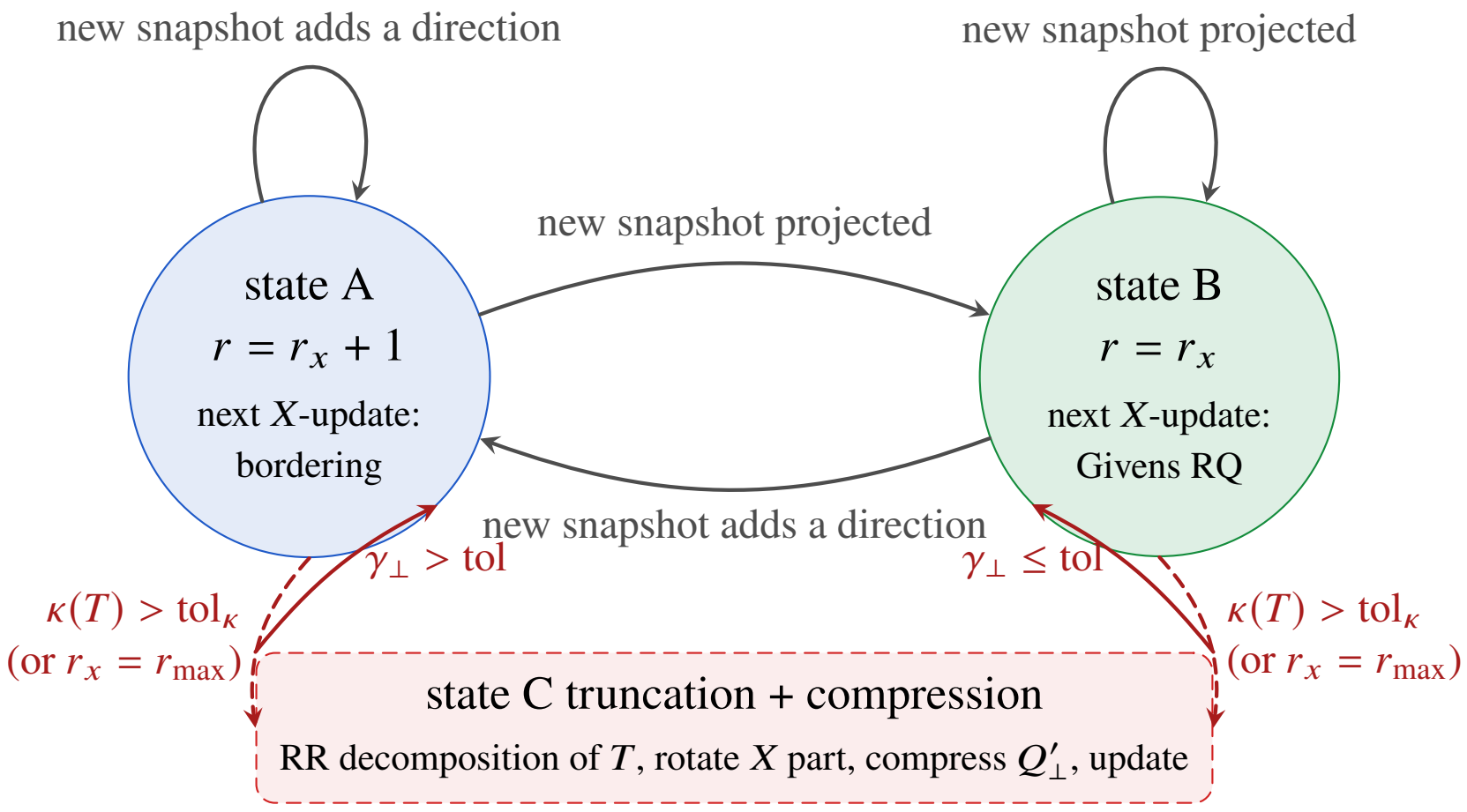

\noindent If the above described procedure of truncation  of the low rank representation and the compression of the orthogonal basis is added as a special device to the TQ--sDMD$[\zab]$, then the structure of the thus obtained algorithm can be represented as in Figure \ref{FIG:A<>B<>truncate}. In essence, TQ--sDMD$[\zab]$ runs as before, but the condition number of $T_\zab$ is monitored and compared against prescribed tolerance $\mathrm{tol}_\kappa$, which an trigger state C -- truncating the basis $Q$ and continuing in new reduced representation either in state A or in state B.  (Another trigger may be reaching the maximal affordable dimension -- number of snapshots that can be accommodated in computer memory.)

The standard DMD may have serious numerical difficulties in cases of highly non--normal DMD matrix $A$. An alternative proposed in \cite{Drmac-Mezic-Koopman-Schur-2026} is to compute the Schur decomposition of the Koopman operator, with the corresponding version of the (E)DMD.
The Krylov decomposition (\ref{eq:Krylov-decomp}) and the Krylov--Schur algorithm \cite{Stewart-Krylov-Schur-2002} perfectly fit into this framework, so that this section provides the first implementation of  streaming weighted Koopman--Schur DMD. The global structure of the TQ--sDMD$[\zab]$ algorithm is the same, and instead of the (partial) eigenvalue problem for the DMD matrix, we compute the (partial) Schur decomposition and use it for analysis and forecasting as described in  \cite{Drmac-Mezic-Koopman-Schur-2026}. The details are omitted here and will be presented elsewhere.

\subsection{Resetting TQ-sDMD[$\zeta$] using SVD}\label{SS:TQsDMDzabSVD}

If matrix $T$ is small, SVD will be inexpensive and can be employed. Let the truncated SVD of $T$ be $T = W\Sigma V^T$, $\Sigma \in\R^{k \times k}$, $k < r_x$. 
Then  $X^\prime = Q_x^\prime T^\prime \widetilde (Q^\prime)^T$ with $Q_x^\prime = Q_xW$, $T^\prime = \Sigma$ and $\widetilde Q^\prime = \widetilde QV$. We still have to update $\Gyq$ and $Q$. The discussion from \S \ref{s:weighted-reorth_yn} holds here. We will present another idea as to how $g_\perp$ and $q_\perp$ can be computed. 

Assume $\y_{n-1} = \x_n \notin \mathcal{R}(Q_x)$ (state A). 
 Using GS orthogonalization to expand $Q_x$  we had originally computed 
\begin{equation*}
    g_{n-1} = Q_x^Ty_{n-1}, \ \ \gamma_{n-1} = \|{y_{n-1} - Q_xg_{n-1}}\|_2, \ \ q_{n-1} = (y_{n-1} - Q_xg_{n-1})/\gamma_{n-1}.
\end{equation*}
If we change the basis for $X$ to be $Q_{x,rem} = Q_xW$, then 
\begin{equation*}
    g_{\perp} =  W^TQ_x^Ty_{n-1} = W^T g_{n-1}, \ \gamma_{\perp} = \|{y_{n-1} - Q_x WW^Tg_{n-1}}\|_2, \ q_\perp^\prime = (y_{n-1} - Q_xWW^Tg_{n-1})/\gamma_{n-1}.
\end{equation*}
Vector $g_{n}^\prime$ can easily be recomputed from $g_{n-1}$ as shown above, but computing $q_{n}^\prime$ and $\gamma_{n}^\prime$ is not that straightforward. 

Let us compare the structure of original $\Gyq = (Q^TY)\widetilde Q$ and the version after truncation $\Gyq_{new} = \left((Q_x' \ \ q_\perp)^TY\right)(\widetilde QV)$,
\begin{equation}\label{eq:fin_gyq-svd}
    \Gyq = \begin{pmatrix}
        \widetilde Y_{[1]} & g_{n-1} \\
        \mathbf 0 & \gamma_{n-1}
    \end{pmatrix}\widetilde Q,  \quad \Gyq_{new} = \begin{pmatrix}
        W^T \widetilde Y_{[1]} & W^T g_{n-1} \\
        \mathbf 0 & \gamma_\perp 
    \end{pmatrix}\widetilde QV =
        \begin{pmatrix}
        W^T & \mathbf 0 \\
        \mathbf 0 & \frac{\gamma_\perp}{\gamma_{n-1}}
    \end{pmatrix}\Gyq V. 
\end{equation}

\begin{rem}
    Keep in mind that $\gamma_{n-1}$ is reasonably larger than zero (depending on it we decided that $y_{n-1}\notin \mathcal R(Q_x)$). Moreover, 
    \begin{align*}
        \gamma_\perp&^2 = \norm{y_{n-1} - Q_xQ_x^T y_{n-1} + Q_x Q_x^Ty_{n-1} - Q_xW W^TQ_x^T y_{n-1}  }_2^2 \\
        &= \norm{y_{n-1} - Q_xQ_x^T y_{n-1}}_2^2 + \norm{g_{n-1}- WW^Tg_{n-1}}_2^2 \geq \gamma_{n-1}^2.    
    \end{align*} 
    Meaning, if $\gamma_{n-1}$ was non-zero (larger than some tolerance), value $\gamma_\perp$ will also be. Moreover, fraction $\gamma_\perp/\gamma_{n-1}$ will not run into overflow/underflow.
\end{rem}

Alternatively, assume $\y_{n-1}\in \mathcal{R}(Q_x)$. If $\gamma_\perp = 0$ then $\y_{n-1}\in \mathcal{R}(Q_xW)$ and $\Gyq_{new}$ can be obtained simply by multiplications with $W^T$ (left) and $V$ (right). Let us assume $\gamma_\perp \neq 0$. Before SVD we had
$\Gyq = (\widetilde Y_{[1]} \ \ g_{n-1} )\widetilde Q^T$.
Then $\Gyq_{new}$ (\eqref{eq:fin_gyq-svd}) is equal to
\begin{equation*}
    \Gyq_{new} = \begin{pmatrix}
        W^T\Gyq V \\
        \mathbf 0
    \end{pmatrix} +\begin{pmatrix}
        \mathbf{0} & \mathbf 0 \\
        \mathbf 0 & \gamma_\perp
    \end{pmatrix}  
   \begin{pmatrix}
       \widetilde Q_{prev} & \mathbf 0 \\
       \mathbf 0 & 1
   \end{pmatrix} H^T
   =
    \begin{pmatrix}
        W^T\Gyq V \\
        \mathbf 0
    \end{pmatrix} + \begin{pmatrix}
        \mathbf{0} & \mathbf 0 \\
        \mathbf 0 & \gamma_\perp
    \end{pmatrix}\begin{pmatrix}
        \bigstar \\
        h^T
    \end{pmatrix}, 
\end{equation*}
where $H$ is the orthogonal matrix used to return $T$ back to upper triangular after we added the newest snapshot (see \eqref{eq:Tnew-scheme-upper}, \eqref{eq:streaming_updates_end}) and $h^T$ is the last row of $H^T$. 
Then, depending on $\gamma_\perp$, matrix $\Gyq_{new}$ can be computed as
\begin{equation*}
    \Gyq_{new} = \begin{cases}
         W^T\Gyq V , \quad &\gamma_\perp = 0 \\
         \begin{pmatrix}
             W^T \Gyq V \\
             \gamma_\perp h^T
         \end{pmatrix}, \quad &\gamma_\perp \neq 0
    \end{cases}.
\end{equation*}

\subsection{Example: Vorticity data with $Re = 300$.}\label{ex:vort_data_300-weights}

\begin{figure}[h]
    \centering
    \includegraphics[width=0.32\linewidth]{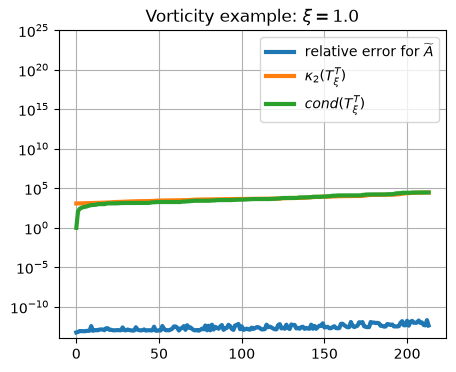}
    \includegraphics[width=0.32\linewidth]{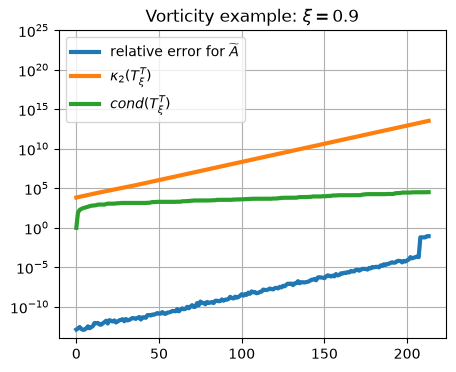}
    \includegraphics[width=0.32\linewidth]{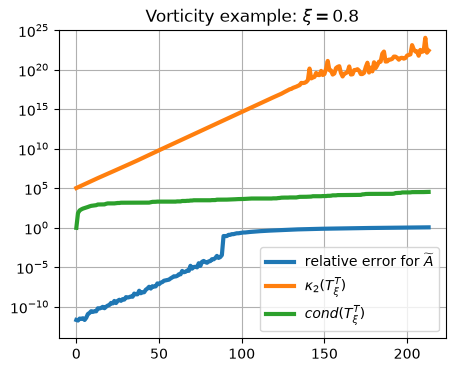}
    \caption{Error in $\widetilde A=\Gyqom T_\zab^{-1}$ relative to $(Q_x^TY_\zab)(Q_x^TX_\zab)^\dagger$, alongside $\mathrm {cond}(T_\zab^T)$ and $\kappa_2(T_\zab)$. Left: $\zab=1$ (no scaling), middle: $\zab=0.9$, right: $\zab=0.8$. We can see that $\mathrm{cond}(T_\zab^T)$ is approximately the same in all three figures even though the condition number in $2$ norm ($\kappa_2(T_\zab)$ grows with smaller $\zab$.}
    \label{fig:weight_vort}
\end{figure}

We generate vorticity data from a flow around a cylinder (based on \cite{github_cylinder}). 
For the simulation we used Reynolds number $300$ which should make the flow unsteady after enough time has passed. The length of each snapshot is $75600$ ($=180 \times 420$). We examine $\mathrm{cond}(T^T_\zab)$, $\kappa_2(T_\zab^T)$ and  error in $\widetilde A=\Gyqom T_\zab^{-1}$ relative to $(Q_x^TY_\zab)(Q_x^TX_\zab)^\dagger$ in figure \ref{fig:weight_vort}. In each step, the orthogonal basis is extended (as in \eqref{eq:T_omega-extd-rank}). Our simulation confirms what was established in remark \ref{rem:cond_T}, that $\mathrm{cond}(T_\zab^T)$ does not depend on scaling.  Furthermore,  computation of $\widetilde A$ should not depend on the  scaling of $T_\zab^T$. However, our simulation shows that the relative error for $\widetilde A$ grows proportionately with $\kappa_2(T_\zab^T)$. The result we obtained is for an exact right-hand side. In our experiments $\Gyq_\zab^T$ is not exact due to iterative computation. It is possible this introduces dependence on $\kappa_2(T_\xi^T)$ in computation of $\widetilde A$.

\section{Updating and downdating truncated UTV decomposition}\label{S:UTV}

The most time consuming part of the Rayleigh--Ritz method in hte case  $M \gg n$ is the computation of the SVD of $X$. If the SVD could be updated quickly after adding or dropping columns from $X$, computing $\widetilde A$ would also be simpler and faster. The role of the SVD in Rayleigh--Ritz method is to provide an orthonormal matrix spanning the same subspace as $X$. 
This can also be achieved using the truncated (rank-revealing) UTV decomposition of $X$, which can be updated much simpler than the  SVD.

Truncated UTV decomposition combines good properties of the SVD (revealing the low--rank structure) and the QR factorization (simple updates), making it a good candidate for online applications. A lot of work on updating and downdating truncated UTV decomposition had already been done 
(\cite{Barlow_Erbay-modifiable-rr-ulv-tulv}, \cite{Barlow_Ebru_Erbay-block-truncated-rr-ulv}, \cite{stewart_updating_rr_ULV}, \cite{griffin_boman_stewart-rr_urv-updating}, 
\cite{elden_haesun_downdating_urv}, \cite{wu_downdating_urv}, \cite{Barlow1996ModifyingTO}), motivated mostly by applications in  signal processing. In such applications, truncated UTV of a tall and skinny matrix is done and new \textit{rows} are added or removed.\footnote{Typically such papers  also avoid explicitly keeping the matrix $U$ or $V$.}  We will focus on a similar scenario with a tall and skinny matrix but whose \textit{columns} are added or removed. Let $X \in \R^{M\times n}$ be a matrix such that $M \gg n$, and let $X = Q_x T \widetilde Q^T$ be its truncated UTV decomposition,
where $r_x = rank(X)$, $Q_x \in \R^{M \times r_x}$ and $\widetilde Q \in \R^{n \times r_x}$ are orthonormal matrices $(Q_x^TQ_x = I, \widetilde Q^T\widetilde Q = I)$ and $T \in \R^{r_x\times r_x}$ is triangular. For now we assume $T$ is upper triangular, $T=R$.

\subsection{Adding incoming snapshots}\label{ss:adding_snaps}
The algorithm that can be used to update the truncated $UTV$ decomposition has been implicitly described in \cite{Drmac-Djimoti-StrDMD-2026} and is comprised of the following. As a new column for $X$ (new snapshot) is made available, we 
\begin{enumerate}
    \item[1)] project the new column onto space spanned by $Q_x$ (and potentially expand $Q_x$) using Gram-Schmidt (re)orthogonalization,
    \item[2)] update TQ decomposition of $\widetilde X = T\widetilde Q^T$ using methods for updates of RQ/LQ decomposition ($r_x$ Givens rotations).  
\end{enumerate}

More precisely, let $X = \left(\x_1 \ \x_2 \ \cdots \ \x_{n-1} \right)
= Q_x T \widetilde Q^T$ and $g_n = Q_xQ_x^T \x_n$ be the representation of $\x_n$ in basis $Q_x$. If $\x_n \notin \mathrm{Range}(X)$, the vector $q_n = \x_n - g_n$ is orthogonal to $Q_x$. Otherwise, it is zero. Then $X_{new} = \left(\x_1 \ \cdots \ \x_{n-1} \ \x_n\right)$ is
\begin{equation*}
    X_{new} = \begin{cases}
        Q_x \begin{pmatrix}
            T & g_n
        \end{pmatrix}\begin{pmatrix}
            \widetilde Q^T &\mathbf{0} \\
            \mathbf 0 & 1
        \end{pmatrix}, \quad \x_n \in \mathrm{Range}(X) \\
        \begin{pmatrix}
        Q_x & q_n
        \end{pmatrix}
        \begin{pmatrix}
            T & g_n\\
             \mathbf 0 & \|q_n\|_2
        \end{pmatrix}\begin{pmatrix}
            \widetilde Q^T &\mathbf{0} \\
            \mathbf 0 & 1
        \end{pmatrix}, \quad \x_n \notin \mathrm{Range}(X)
    \end{cases},
\end{equation*}
and Givens rotations that depend solely on $T$ can be used between the last two (smaller matrices) to return them to TQ decomposition when necessary. For example, for $T$ upper triangular, if $\x_n \notin \mathrm{Range}(X)$, we have exactly URV decomposition. If $\x_n \in \mathrm{Range}(X)$, Givens rotations are applied on columns $(i, r_x+1)$ of $T$, for $i=r_x, r_x-1,...,1$, nullifying the last column bottom to top as in \eqref{eq:Tnew-scheme-upper}.
We will denote the orthogonal matrix of accumulated Givens rotations (using notation from \eqref{eq:Tnew-scheme-upper}) as $H = G_1G_2\cdots G_{r_x}$. After applying Givens rotations, the updated UTVD is
\begin{equation*}
    X_{new} = \begin{pmatrix}
        \x_1 & \cdots & \x_{n-1} & \x_n
    \end{pmatrix} = Q_{x,new} \begin{pmatrix}
        T & \widetilde x_n
    \end{pmatrix}{H^T H}\begin{pmatrix}
        \widetilde Q^T & \mathbf 0 \\
        \mathbf{0} & 1
    \end{pmatrix} = \begin{cases}
        \begin{pmatrix}
            Q_x & q_n
        \end{pmatrix}T_{new} \widetilde Q_{new}^T, \ &\x_n\notin \mathrm{Range}(X) \\
        Q_{x}\begin{pmatrix}
            T_{new} & \mathbf 0
        \end{pmatrix} \begin{pmatrix}
            \widetilde Q_{new}^T \\ 
            \widetilde q
        \end{pmatrix}, \ &\x_n\in \mathrm{Range}(X)
    \end{cases}.
\end{equation*}
Using  $Q_{x,new}$ to be either $Q$ or $(Q \ \ q_n)$ (depending on the scenario) and the notation above,  $X_{new} = Q_{x,new}T_{new}\widetilde Q_{new}$.\\

\noindent The main difference from the method proposed in \S \ref{SS=Weighted_TQsDMD}, is that here we explicitly remove the oldest snapshots.

\subsection{Removing the oldest snapshot}\label{ss:utv-removing}

We now address the problem of removing the first column from $X= Q_x T \widetilde Q^T \in \R^{M \times n}$, where $Q_x$, $\widetilde Q$ are orthonormal and $T$ is $r_x\times r_x$ nonsingular upper triangular. This is equivalent to removing the 
first row of $\widetilde Q$. If we remove the first row, $\widetilde Q$ loses orthogonality. To maintain it, the idea from \cite{qr_reorthogonalizaion-1976}  on how to remove a row from QR factorization is used.

First, bring the whole mass of the first column of $\widetilde Q^T$ onto its first element. This is accomplished by 
applying Givens rotations on rows $(1, i)$, $i=2,3,...,r_x$ of $\widetilde Q^T$ (in that order).  If the accumulated product of these $r_x-1$ rotations  is denoted by $H_1$, then 
\begin{equation}\label{eq:XQxTQT}
    X = Q_x T \widetilde Q^T = Q_x (T H_1^T)(H_1\widetilde Q^T), \;
    \mbox{where} \quad \: H_1\widetilde Q^T  = \begin{pmatrix}
        \alpha & w_1^T \\ \mathbf 0 & W_2^T
    \end{pmatrix}, \;\;|\alpha|=\|\widetilde Q^T(:,1)\|_2 .
\end{equation}
The selected ordering of the Givens rotations ensures that $TH_1^T$ stays almost triangular; it is upper triangular with possibly non--zero elements in its first column, i.e.
\begin{equation*}
    (TH_1^T)(H_1\widetilde Q^T)  =  \left(\begin{smallmatrix}
        * & * & * &* &* \\
        + & * & * & * &* \\
        + &  & * & * &* \\
         + & & & * &* \\
         + & & & & *
    \end{smallmatrix}\right) 
     \begin{pmatrix}
         \alpha & w_1^T  \\ \mathbf{0} &  W_2^T
     \end{pmatrix} .
\end{equation*}
Due to the orthogonality of $\widetilde Q H_1^T$, 
\begin{equation}\label{eq:orth-GQ_tilde}
    I = H_1\widetilde Q^T \widetilde Q H_1^T = \begin{pmatrix}
        \alpha & w_1^T \\ \mathbf{0} &  W_2^T
    \end{pmatrix} \begin{pmatrix}
        \alpha & \mathbf{0} \\  w_1 &  W_2
    \end{pmatrix} = \begin{pmatrix}
        \alpha^2 + \|w_1\|_2^2 &  w_1^T W_2 \\  W_{2}^T  w_1 &  W_{2}^T W_{2}
    \end{pmatrix} .
\end{equation}
Hence, the matrix $\begin{pmatrix}
    w_1 &  W_2 \end{pmatrix}
     $ is almost orthonormal -- the only thing missing is the unitarity of the first column, since $\alpha^2 + \|w_1\|_2^2 = 1$ implies $\|w_1\|_2 \leq 1$. 
We consider two scenarios: $|\alpha| = 1$ and $|\alpha| \neq 1$.  

\subsubsection{$|\alpha|=1$ ($w_1=\mathbf{0}$)}
If ${|\alpha| = 1}$, then $w_1 = \mathbf{0}$, i.e. $\widetilde Q H_1^T = \left( \begin{smallmatrix}
    \alpha & \mathbf 0 \\ \mathbf{0} & W_2
\end{smallmatrix}\right)$ and $W_2$ is evidently orthonormal. Plugging this into (\ref{eq:XQxTQT}) gives
\begin{equation}\label{eq:first_alpha_1}
    X = Q_x (TH_1^T) (H_1\widetilde Q^T) = Q_x (TH_1^T) \begin{pmatrix}
        \alpha & \mathbf 0 \\ \mathbf{0} & W_2^T
    \end{pmatrix}.
\end{equation}
In this representation of $X$, removing the first column of $\widetilde Q^T$ (equivalent to removing the first column of $H_1\widetilde Q^T$) produces an orthogonal factorization
\begin{equation}
    X_{rem} = \begin{pmatrix}
        \x_2 & \cdots \x_{n-1} 
    \end{pmatrix}
    = Q_x (TH_1^T) \begin{pmatrix}
        \mathbf{0} \\ W_2^T
    \end{pmatrix} = Q_x \left( TH_1^T\right)\left(1:r_x, 2:r_x \right) W_2^T .
\end{equation}
The $r_x \times (r_x-1)$ full column rank matrix $T_2 := (TH_1^T)(1:r_x, 2:r_x)$ can be reduced  to  $(r_x-1)\times (r_x-1)$ upper triangular form by using Givens rotations of the rows $(i, i+1), i=1,2,..., r_x-1$, in that order. Schematically,
\begin{equation}\label{eq:alpha1-scheme-T}
    TH_1^T = \left(\begin{smallmatrix}
        * & * & * &* & *\\
    + & * & * &* & * \\
    + &  & * &* & * \\
    + &  &  &* & * \\
    + &  & &  & * 
    \end{smallmatrix}\right); 
    \quad (TH_1^T)(:, 2:r_x) = \left(\begin{smallmatrix}
          * & * &* & *\\
     \color{red}* & * &* & * \\
      & \color{red}* &* & * \\
      &  &\color{red}* & * \\
      & &  & \color{red}* 
    \end{smallmatrix}\right) \xrightarrow{\text{Givens}} 
     \left(\begin{smallmatrix}
          * & * &* & *\\
     & * &* & * \\
      &  &* & * \\
      &  & & * \\
      0& 0& 0 & 0 
    \end{smallmatrix}\right) =: \begin{pmatrix}
        T_{rem} \\ \mathbf{0}
    \end{pmatrix} .
\end{equation}
Let $H_2$ be the accumulated product of those rotations and let $\widetilde Q_{rem} = W_2$. Then
\begin{equation}\label{eq:utv-alpha1-r-1}
\!\!\!\!\!\!\!\!\!\!\!\!\!    X_{rem} = (Q_xH_2^T)(H_2T_2) W_2^T = (Q_xH_2^T) \begin{pmatrix}
        T_{rem} \\ \mathbf{0}
    \end{pmatrix}\widetilde Q_{rem}^T = (Q_xH_2^T)(:, 1:r_x-1)T_{rem}\widetilde Q_{rem}^T =: Q_{x,rem} T_{rem} \widetilde Q_{rem}^T
\end{equation}
produces a  downdated URV decomposition (and rank of $X_{rem}$ has decreased to $r_x-1$).

\subsubsection{$|\alpha|<1$}\label{sss:alpha<1_first}

Consider the case ${|\alpha| < 1}$. Note that this implies $n>r_x$. For, if $r_x=n$ then $\widetilde Q$ is a square orthogonal matrix and necessarily $|\alpha|=1$. 
Again, we remove the first column of $H_1^T\widetilde Q^T$ and get
\begin{equation*}
    X_{rem} = Q_x (T H_1^T)\begin{pmatrix}
        w_1^T \\ W_2^T
    \end{pmatrix} , 
\end{equation*}
but now the matrix $\begin{pmatrix}
    w_1 & W_2
\end{pmatrix}$ is not  orthonormal,
\begin{equation*}
   \begin{pmatrix}
        w_1^T \\ W_2^T
    \end{pmatrix} \begin{pmatrix}
        w_1 & W_2
    \end{pmatrix} = \begin{pmatrix}
        \|w_1\|_2^2 & w_1^TW_2 \\ W_2^Tw_1 & W_2^TW_2
    \end{pmatrix} = [\text{using \eqref{eq:orth-GQ_tilde}}] = \begin{pmatrix}
        1-\alpha^2 & \mathbf{0} \\ \mathbf{0} & I_{r_x-1}
    \end{pmatrix}.
\end{equation*}
Direct approach is to  normalize  $w_1$ by $\|w_1\|_2=\sqrt{1-\alpha^2}$:
\begin{equation}\label{eq:Dalpha}
    X_{rem} = Q_x ( TH_1^TD_\alpha^{-1})\left(D_\alpha\begin{pmatrix}
        w_1^T \\ W_2^T
    \end{pmatrix}\right), \quad D_{\alpha} = \text{diag}\left(1/\sqrt{1-\alpha^2}, 1, 1, \dots, 1\right).
\end{equation}
Let $\widetilde W = D_\alpha \begin{pmatrix}
    w_1 & W_2
\end{pmatrix}^T$ and $T_3 = TH_1^TD_\alpha^{-1}$ 
The matrix $\widetilde W$ is now orthonormal,  but the matrix $T_3$ is no longer upper triangular. Since it is not far from triangularity, it is most efficient to use Givens rotation on its columns by annihilating elements bottom to top and taking column pairs $(1, r_x-i), i=0,1,2,..., r_x-2$. Schematically,
$$
T_3 = \left(\begin{smallmatrix}
    * & * & * &* & *\\
    + & * & * &* & * \\
    + &  & * &* & * \\
    + &  &  &* & * \\
    \color{red}+ &  & &  & \color{red}*
\end{smallmatrix}\right)  \rightarrow \left(\begin{smallmatrix}
    * & * & * &* & *\\
    + & * & * &* & * \\
    + &  & * &* & * \\
    \color{red}+ &  &  &\color{red}* & * \\
    0 &  & &  & *
\end{smallmatrix}\right)  \rightarrow \; \cdots \; \rightarrow \left(\begin{smallmatrix}
    * & * & * &* & *\\
    0 & * & * &* & * \\
    0 &  & * &* & * \\
    0 &  &  &* & * \\
    0 &  & &  & *
    \end{smallmatrix}\right) .
$$
Then, by denoting the accumulated product of the used rotations as $H_3$, we can write
\begin{equation*}
    X_{rem} = Q_x (T_3H_3^T) (H_3 \widetilde W^T) =: Q_x T_{rem} \widetilde Q_{rem}^T .
\end{equation*}
Note that, unlike (\ref{eq:utv-alpha1-r-1}), the matrix $Q_x$ remains unchanged, and $T_{rem}$ is of full rank $r_x$.  
\begin{prop}
Using notation as above, $|\alpha|=1$ if and only if $r(X_{rem})=r(X)-1 =r_x - 1$.
\end{prop}
The downdating procedure for the case of upper triangular $T$ is summarized in Algorithm \ref{alg:URV_rem}. The scenario where $L$ is lower triangular is described in the appendix (\S \ref{ss:appendix-ulv}). We will use $\boldsymbol\Gamma(\xi_i, \xi_j)$ to denote the $2 \times 2$ Givens rotation matrix that when applied to vector $\xi = (\xi_1,..., \xi_{end})^T$ nullifies $\xi_j$ onto $\xi_i$. 

\begin{algorithm}[!h]
\caption{$[Q_x, R, \widetilde Q] = \texttt{UTV\_rem}(Q_x, R, \widetilde Q, \tol_\alpha)$}\label{alg:URV_rem}
    \begin{algorithmic}[1]
        \REQUIRE $Q_x, R, \widetilde Q$ from RR-UTV decomposition of $X$; $\tol_\alpha$ tolerance for $\alpha$ in downdate
        \ENSURE Updated $Q_x, R, \widetilde Q$
        \STATE $r_x = \texttt{size}(R, 1)$
            \FOR{$i=2,3,...,r_x$}
               \STATE $\widetilde Q[:,[1 \; i]] = \widetilde Q [:, [1 \; i]]\boldsymbol{\Gamma}(\widetilde Q_{1,1}, \widetilde Q_{1,i})^T$; \quad $R[1:i,[1 \; i]] = R[1:i,[1 \; i]] \boldsymbol{\Gamma}(\widetilde Q_{1,1}, \widetilde Q_{1,i})^T$
            \ENDFOR
        \STATE $\alpha = \widetilde Q[1,1]$
        \IF{$|\alpha| > \tol_\alpha$ }
        \STATE $\widetilde Q = \widetilde Q[2:n, 2:r_x]$; \quad $R = R[:, 2:r_x]$; $r_x = r_x-1$
        \FOR{$i=1,2,...,r_x$}
        \STATE $R[[i \; i+1], i:r_x] = \boldsymbol{\Gamma}(R_{i,i}, R_{i+1,i}) R[[i \; i+1], i:r_x]$
        \STATE $Q_x[:, [i \; i+1]] = Q_x[:, [i \; i+1]]\boldsymbol{\Gamma}(R_{i,i}, R_{i+1,i})^T$
        \ENDFOR
        \ELSIF{$|\alpha| < \tol_\alpha$}
        \STATE $\widetilde Q[:, 1] = \frac{1}{\sqrt{1-\alpha^2}}\widetilde Q[:, 1]$; \quad $R[:, 1] = \sqrt{1-\alpha^2}R[:,1]$; \quad $\widetilde Q = \widetilde Q[2:n, :]$
        \FOR{$i=r_x,..., 2$}
        \STATE $R[1:i, [1 \; i]] = R[1:i, [1 \; i]] \boldsymbol{\Gamma}(R_{i,i}, R_{i,1})^T$; \quad $\widetilde Q[:, [1 \; i]] = \widetilde Q[:, 1 \; i]\boldsymbol{\Gamma}(R_{i,i}, R_{i,1})^T$
        \ENDFOR
        \ENDIF
    \end{algorithmic}
\end{algorithm}

\subsubsection{$|\alpha|<1$, a different approach}\label{sss:alpha<1_second}

Another approach in case of $|\alpha|
< 1$, that follows procedures for QR downdates more faithfully, is the following. Take the canonical vector $e_1 = (1, 0, \dots , 0)^T \in \R^{n}$, and let $u = \frac{1}{c}(e_1 -\widetilde Q\widetilde Q^T e_1)$, where $c \in \R$ will be defined soon. Vector $u$ is  orthogonal to $\widetilde Q$. We take $c$ such that $\|u\|_2 = 1$,
\begin{equation*}
    u^Tu = \frac{1}{c^2}(e_1^T-\widetilde q_1^T \widetilde Q^T)(e_1 - \widetilde Q \widetilde q_1) = \frac{1}{c^2} (1-\|\widetilde q_1\|_2^2) = \frac{1}{c^2}(1-\alpha^2), \quad c= \sqrt{1-\alpha^2}.
\end{equation*}
The matrix $(\widetilde Q \ \ u)$ is orthonormal. Using notation $\widetilde q_1$ for the first row of $\widetilde Q$ ($\widetilde Q^T e_1 = \widetilde q_1$) we can write
\begin{equation*}
    T\widetilde Q^T = \begin{pmatrix}
        T & \mathbf{0}
    \end{pmatrix} \begin{pmatrix}
        \widetilde Q^T \\ u^T
    \end{pmatrix} 
    =\begin{pmatrix}
        T & \mathbf{0}
    \end{pmatrix} \begin{pmatrix}
        \widetilde q_1 & * \\
        c & *
    \end{pmatrix}.
\end{equation*}
The vector $ f = \begin{pmatrix}
    \widetilde q_1 & c
\end{pmatrix}$ is of unit norm ($\|f\|_2^2 = \|\widetilde q_1\|_2^2 + c^2 = 1$). Using orthogonal transformations we can turn the first column of $\widetilde Q^T$ into $\pm e_{r_x+1} = (0,..., 0, \pm 1)$. Let $H$ denote the matrix of accumulated Givens rotations on rows $(i, r_x), i=1,2,...,r_x-1$ such that $H^Tf = \pm e_{r_x+1}$. Then
\begin{equation*}
    T\widetilde Q^T =  \begin{pmatrix}
        T & \mathbf 0
    \end{pmatrix}HH^T\begin{pmatrix}
        \widetilde Q^T \\ u^T
    \end{pmatrix}  = \begin{pmatrix}
        T_{rem} & t
    \end{pmatrix}\begin{pmatrix}
       \mathbf{0} &  \widetilde Q_{rem}^T
        \\ \pm 1 & \mathbf{0}
    \end{pmatrix} = \begin{pmatrix}
        \pm  t & T_{rem} \widetilde Q_{rem}^T
    \end{pmatrix}, \quad \text{where $T_{rem}$ is upper triangular.}
\end{equation*}
Then $X_{rem}  = Q_x T_{rem} \widetilde Q_{rem}^T$. 

\begin{rem}
    If we try to apply this method when $|\alpha| = \|\widetilde q_1\|_2 = 1$, the norm of $(e_1 - \widetilde Q\widetilde Q^Te_1)$ is zero, and there is no $c$ that can turn $u$ into a unit vector. Expanding $\widetilde Q^T$ with zeros and following the procedure will end up in the same scenario as the original approach for $|\alpha| = 1$, just in a more complex way.
\end{rem}

\subsubsection{Example: Vorticity data with $Re = 100$}\label{sss:vort_data_100}
\begin{figure}[H]
\centering
  \includegraphics[width=0.31\linewidth]{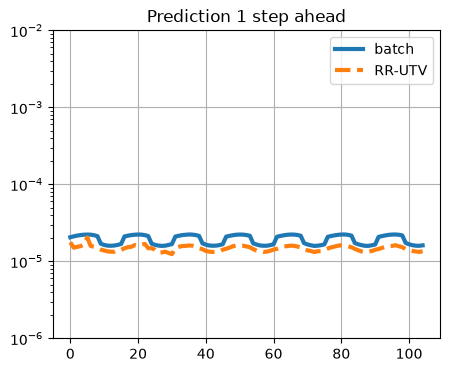}
  \includegraphics[width=0.31\linewidth]{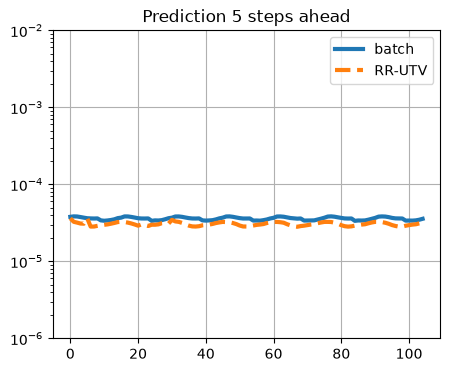}
  \includegraphics[width=0.24\linewidth]{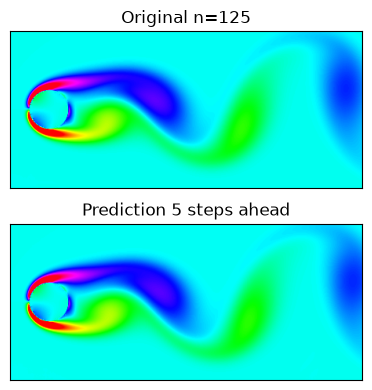}
\caption{Prediction errors for vorticity data with fixed window size $40$ using batch processing and RR-UTV-oDMD one step ahead (\emph{left}) and five steps ahead (\emph{middle}). Errors are approximately the same. \emph{Right:} Visual comparison of $125$-th (\emph{top}) and prediction of it after observing $120$-th snapshot (\emph{bottom}) are almost identical.}
\label{fig:vorticity-book}
\end{figure}

For our first application of rank-revealing UTV online DMD (RR-UTV-oDMD) we will use vorticity data with $Re=100, M=89351, n=151$  from \cite{Kutz-SIAM-BOOK-2016}. 
We tested the algorithm on a sliding window of fixed size $40$, making predictions one to five steps ahead. Tolerances we used are $tol_{SVD} = 10^{-6}$, $tol_{\alpha}=1-10^{-6}$, $tol_1 = 10^{-6}$, $tol_2 = 10^{-1}$. The errors when using RR-UTV-oDMD compared to batch processing (recomputing DMD vectors and values from the beginning in each step) are shown in figure \ref{fig:vorticity-book}. The errors are almost the same, around $10^{-5}$ when predicting one step ahead, and $5\cdot 10^{-5}$ when predicting five steps ahead. The difference between predictions done using batch processing and RR-UTV-oDMD are negligible.  

\subsection{Preserving numerical orthogonality}\label{S:numerical_ortho_FFT}
Maintaining the numerical orthonormality of the matrices $Q_x$ and $\widetilde Q$ is essential to ensure the robustness of the updating/downdating scheme in finite--precision computation (software implementation). Clearly, even when only numerical transformations (Givens rotations) are used, after many steps the roundoff may build up and the departure from orthogonality (measured e.g. as $\|\widetilde Q^T\widetilde Q - I\|_2$) will behave as the roundoff unit $\varepsilon$ times the dimension times the number of steps. 

Besides this accumulated roundoff noise, another more dangerous sources of errors are ill-conditioned sections of the computation, where just a single computational step can trigger a catastrophic cancellation, causing an immediate and possibly massive error that propagates into the next steps. In addition, the persistent accumulation of minor rounding errors can interact destructively with such occasional cancellations, yielding a catastrophic synergistic effect on overall accuracy.
Rescaling the vector $w_1^T$ in (\ref{eq:Dalpha}) with $1/\sqrt{1-|\alpha|^2}=1/\|w_1\|_2$ carries such a risk, and that is why in \S \ref{ss:utv-removing} we treat two separate cases -- it is not only the matter of linear algebra but also has numerical reasons.

To illustrate, let $\widetilde w_1$ be the actual computed vector stored in the machine memory in the working precision with the roundoff unit $\varepsilon$, and let $\widetilde\alpha$ be the computed value of $\alpha$. It holds that $|\widetilde\alpha|^2+\|\widetilde w_1\|_2^2=1+\epsilon_1$, where only an upper bound on $|\epsilon_1|$ is available -- in the best scenario, it is the roundoff $\varepsilon$ times a modestly growing polynomial of the dimension of $\widetilde Q$ at the moment of downdate and the number of previous downdating steps (and assuming that nothing extremely bad happened during those downdates). Note that $\epsilon_1$ can have either sign and that it cannot be guaranteed that $\max(|\widetilde\alpha|, \|\widetilde w_1\|_2)\leq 1$.
Let $\xi=\|\widetilde w_1\|_2^2 = 1+\epsilon_1-|\widetilde\alpha|^2$ and 
$\widetilde\xi=1-|\widetilde\alpha|^2 = \xi + \delta\xi$. It is easily checked that 
\begin{equation}\label{eq:sqrttildexi}
\sqrt{\widetilde\xi} = \sqrt{\xi} \sqrt{1 + \frac{\delta\xi}{\xi}} = \|\widetilde w_1\|_2 \sqrt{1 + \frac{-\epsilon_1}{\epsilon_1+1-|\widetilde\alpha|^2}} .
\end{equation}
Suppose that $\widetilde Q$ is numerically orthonormal so that $|\epsilon_1|\leq O(n)\varepsilon$ is small, say $O(10^{-15})$. If 
$1-|\widetilde\alpha|^2$ is, say, $O(10^{-5})$ then it will dominate the denominator ($O(10^{-5}+O(10^{-15}))$) and the relative error in $\widetilde\xi$ becomes $O(10^{-10})$. (Note that (\ref{eq:sqrttildexi}) is exact computation with variables in the computer memory. Actual computation has few extra rounding errors, that do not change the conclusion.)

\begin{example}\label{example:FFT_prviput}
The easiest way to illustrate the problem discussed above is to generate a synthetic example for which extreme loss of accuracy is likely to occur.  To that end, we take $\widetilde Q$ as the leading $r$ columns of the real part of the $n\times n$ FFT matrix (Matlab: \texttt{fft(eye(n))}), additionally scaled (column-wise) to have unit columns, so that 
$\widetilde Q^T\widetilde Q=I_r$. To get to the point, we ignore the details of the UTV decomposition, and just keep removing leading columns of $\widetilde Q^T$, and monitor numerical orthogonality of the computed downdated orthonormal matrices. The loss of orthogonality is measured by computing $\|\widetilde Q^T\widetilde Q-I\|_2$.  
We also monitor the values of $|\alpha|$, explicitly computed norm $\|\widetilde w_1\|_2$ and examine $\sqrt{\alpha^2 + \|\widetilde w_1\|_2^2}$ (which should be equal to one).
The results shown in Figure \ref{FIG:FFTQ} illustrate the preceeding discussion.
\begin{figure}[H]
\includegraphics[width=0.32\linewidth]{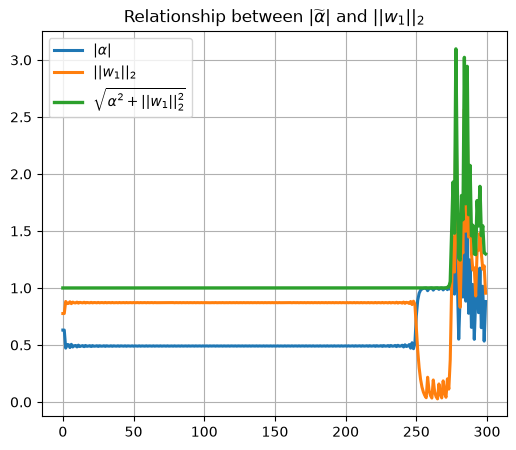}
\includegraphics[width=0.32\linewidth]{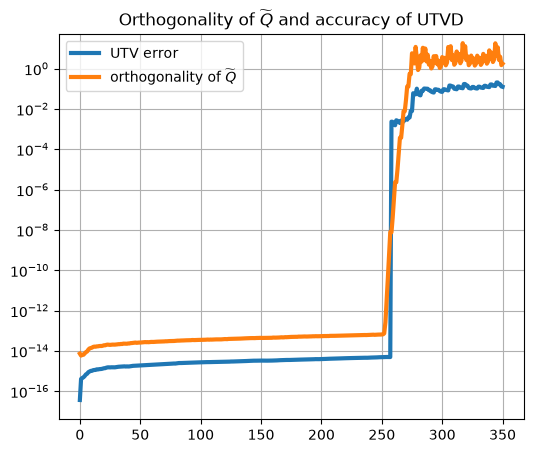}
\includegraphics[width=0.32\linewidth]{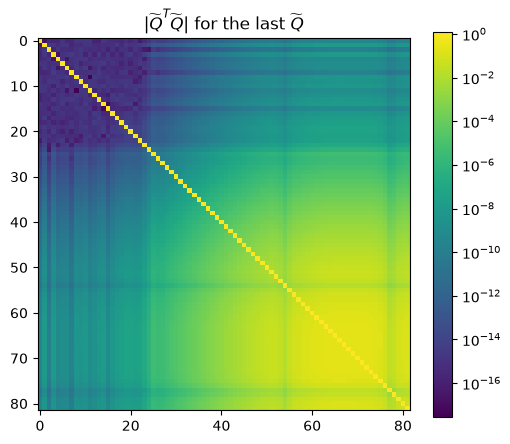}
\caption{\label{FIG:FFTQ} $\widetilde Q$ is $500\times 100$ and it is downdated $300$ times to a  $200\times 100$ matrix, $\tol_\alpha = 0.999$. \emph{Left:} Sharp increase of $|\widetilde\alpha|$ corresponds to the increase of errors shown in the middle panel. 
\emph{Middle:} The relative UTV decomposition error  and the numerical orthogonality of $\widetilde Q$ are well behaved up to the (roughly) $250$th downdate.  \emph{Right:} Visual orthogonality check: the matrix $\log_{10}|\widetilde Q^T \widetilde Q|$. 
}
\end{figure}
Of course, the matrix in Example \ref{example:FFT_prviput} is chosen to exhibit the worst case scenario, and it is useful for stress--test. In many applications, such catastrophic loss of orthogonality is unlikely. 

\subsubsection{Reorthogonalization}

As we multiply $\widetilde Q$ with Givens rotations from the right (\eqref{eq:XQxTQT}), columns mantain their unitary norm. Pushing all the mass of the first row onto the first element $\widetilde Q(1,1)$  thus minimizes the rest of the elements in the column. As we already shown, if $|\alpha| \neq 1$, the vector $w_1$ is non--zero and orthogonal to $W_2$. However, $w_1$ might be small and (small) perturbations as a result of Givens transformations (i.e. finite--precision computation) might have significant effect on its orthogonality. Rescaling it back to a vector of norm $1$, emphasises this loss of orthogonality. Orthogonality of the matrix $\widetilde Q$ is crucial for the downdating. We propose using Gram-Schmidt reorthogonalization in these liminal scenarios.

Let $|\alpha| <1$. If $| \alpha| < {1}/{\sqrt{2}}$ (or some other user-determined tolerance), then $\|w_1\|_2 \geq {1}/{\sqrt{2}}$, and the small errors from floating--point arithmetic will have negligible effect on orthogonality. To return the matrix $\left( w_1 \ \ W_2\right)$ back to orthonormal, we multiply the matrix with $D_\alpha$ as described in section \ref{S:UTV}. Assume now that $|\alpha| \geq {1}/{\sqrt{2}}$, i.e. $\|w_1\|_2 \leq {1}/{\sqrt{2}}$. To ensure $w_1$ is orthogonal to $W_2$, we perform Gram-Schmidt with reorthogonalization, resulting in 
\begin{equation*}
    \widetilde w = W_2^Tw_1, \quad \gamma =\norm{w_1 - W_2 \widetilde w}_2, \quad q_w = (w_1 - W_2 \widetilde w_1)/\gamma.
\end{equation*}
Now $\|q_w\|_2 = 1$ and $W_2^T q_w = \mathbf 0$, and we can write
\begin{equation*}
    \begin{pmatrix}
        w_1 & W_2 
    \end{pmatrix} = 
    \begin{pmatrix}
        q_w & W_2
    \end{pmatrix}\begin{pmatrix}
        \gamma & \mathbf{0} \\
        \widetilde w & I
    \end{pmatrix}.
\end{equation*}
We have to ensure that $TH_1^T$ efficiently absorbs the matrix $\left( \begin{smallmatrix}
            \gamma & \widetilde w^T \\
       \mathbf{0}  & I
\end{smallmatrix}\right)$. Here, the matrix $TH_1^T$ is almost upper triangular -- it has non--zero elements in the first column. Let $\widehat T = TH_1^T$ and
\begin{equation*}
    \widehat T = \begin{pmatrix}
        \tau  & t_1 \\
        t_2 & T_2
    \end{pmatrix}, \quad T_2 \in \R^{(r-1)\times (r-1)} \text{ upper triangular}.
\end{equation*}
Then
\begin{equation*}
    \widehat T \begin{pmatrix}
        w_1^T \\ W_2^T
    \end{pmatrix} =  \begin{pmatrix}
       \tau  & t_1 \\
        t_2 & T_2
    \end{pmatrix}
   \begin{pmatrix}
       \gamma &  \widetilde w^T \\
       \mathbf 0 & I
   \end{pmatrix} 
    \begin{pmatrix}
        q_w^T \\ W_2^T
    \end{pmatrix}  = \left[\begin{pmatrix}
        0 & t_1 \\ 
        \mathbf 0 & T_2
    \end{pmatrix} + \begin{pmatrix}
        \tau \\ t_2 
    \end{pmatrix}\begin{pmatrix}
        \gamma & \widetilde w^T
    \end{pmatrix}
    \right]\begin{pmatrix}
        q_w^T \\ W_2^T
    \end{pmatrix}.
\end{equation*}
Motivated by rank--one updates of the QR factorization, we will multiply $\left(\begin{smallmatrix}
    \gamma & \widetilde w^T
\end{smallmatrix} \right)$ by Givens rotations (from the right) in order to transform it into $(\widehat \gamma \ \  \mathbf 0)$. Denote those transformations by $H_{gs}$ ($H_{gs}^TH_{gs} = I$). Then 
\begin{equation*}
    \left[\begin{pmatrix}
        0 & \widehat t_1 \\ 
         \mathbf 0 & \widehat T_2
    \end{pmatrix} + \begin{pmatrix}
        \tau \\ t_2 
    \end{pmatrix}\begin{pmatrix}
        \widehat \gamma & \mathbf 0
    \end{pmatrix}
    \right]H_{gs}\begin{pmatrix}
        q_w^T \\ W_2^T
    \end{pmatrix} = \begin{pmatrix}
         \tau \widehat \gamma & \widehat t_1 \\
         t_2\widehat \gamma & \widehat T_2
    \end{pmatrix}H_{gs}\begin{pmatrix}
        q_w^T \\ W_2^T
    \end{pmatrix} = T_{gs} H_{gs}\begin{pmatrix}
        q_w^T \\ W_2^T
    \end{pmatrix} ,
\end{equation*}
where Givens rotations are done 
on columns $(1, i)$ for $i=2,...,r$, in that order. 
As a result of these transformations, $T_{gs}$ has the same structure as $\widehat T = TH_1^T$, and can be returned to upper triangular form in the same matter (Givens rotations nullifying the first column). The effect of this to the matrix in Example \ref{example:FFT_prviput} is shown in figure \ref{FIG:FFTQ-gs1}. To ensure high precision of RR-UTV as a decomposition of the leading data matrix, high threshold for $|\alpha| = 1$ can be used. In figure \ref{FIG:FFTQ-gs1}, $\tol_\alpha = 1-10^{-10}$ was used. Higher threshold for $\alpha$, makes decision whether $\|{w_1}\|_2$ is zero more rigorous, maintaining higher precision when discarding snapshots (in comparison to lower precision). 

\begin{figure}[!h]
\includegraphics[width=0.32\linewidth]{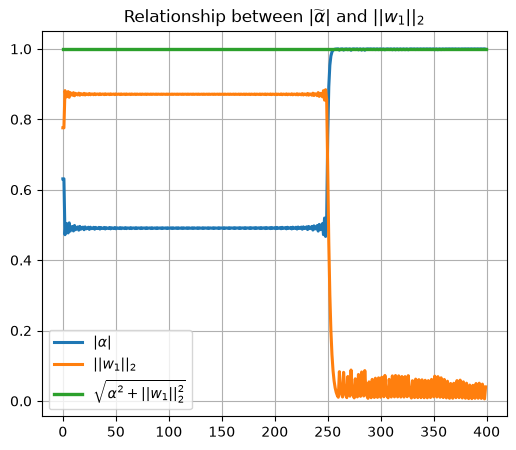}
\includegraphics[width=0.32\linewidth]{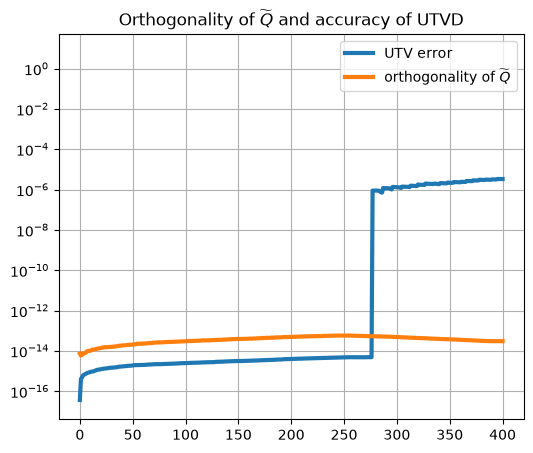}
\includegraphics[width=0.32\linewidth]{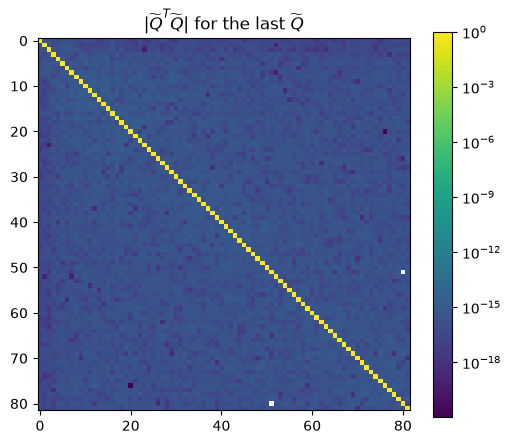}
\caption{\label{FIG:FFTQ-gs1}Downdating real part of $500 \times 100$ FFT matrix, this time with reorthogonalization. \emph{Left:} $|\alpha|$ stays below $1$, and the norm stays $1$. \emph{Middle:} $\widetilde Q$ stays orthogonal over time with high precision, relative UTVD error stays small (grows to $10^{-6}$ after the first discarding). \emph{Right:} Visual orthogonality check of the last $\widetilde Q$.}
\end{figure}
\vspace{-3mm}
\noindent \paragraph{\textbf{Example for the second method ($|\alpha| < 1$).}}

It might seems that the second method circumvents this problem. After all, if $|\alpha|$ is large, the first element of $u$, $e_1^Tu = c = \sqrt{1-\alpha^2}$ will be small which means (due to $\|u\|_2 = 1$) that the rest of $u$ will be relatively large (perturbation errors will not have significant effect). While this step is safe, large $|\alpha|$ can  cause problems in the preceding moment, when we form $u$. If $|\alpha|$ is close to $1$, the vector $e_1 - \widetilde Q\widetilde Q^T e_1$ will be small (its norm is $c=\sqrt{1-\alpha^2}$) and perturbation (as a result of finite--precision arithmetic) can affect it causing loss of orthogonality when it is scaled to a larger vector (of norm one). To combat that, reorthogonalization is used whenever $|\widehat \alpha| > 1/\sqrt{2}$. Orthogonality and approximation error (with and without) reorthogonalization are shown in figure \ref{fig:fft_method2}.
\begin{figure}[!h]
    \centering
    \includegraphics[width=0.30\linewidth]{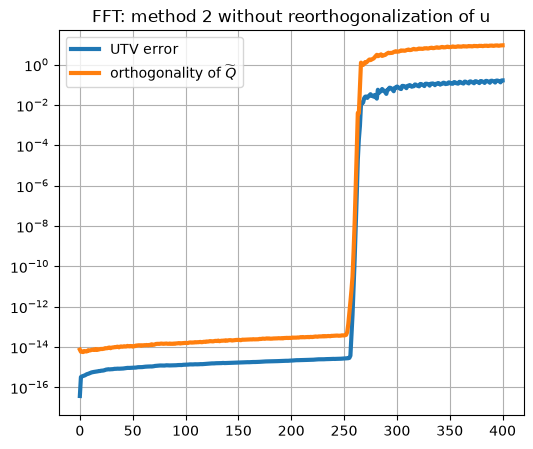}
    \includegraphics[width=0.30\linewidth]{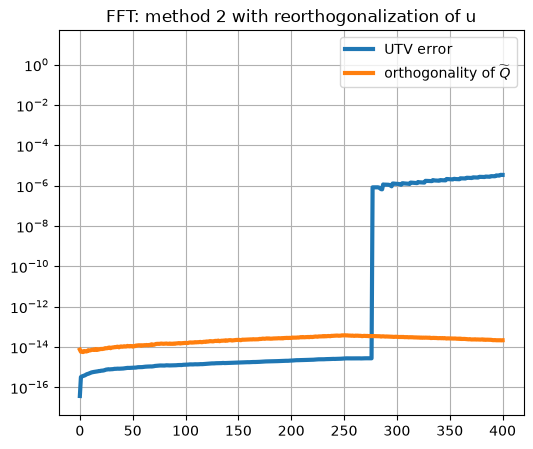}
    \caption{The same FFT example when using method 2. \emph{Left:} No reorthogonalization of $u$ results in loss of orthogonality around the $250$th discard and consequently large relative error in UTV decomposition. \emph{Right:} Reorthogonalization is done when necessary. Orthogonality and relative error stay small.}
    \label{fig:fft_method2}
\end{figure}

\end{example}

\subsection{Updating Rayleigh quotient matrix $\widetilde A$}
Let $X = \left(
    \x_1 \ \x_2 \ \cdots \ \x_{n-1} \right) = Q_x T \widetilde Q^T$, $g_n = Q_xQ_x^T \x_n$ and $q_n = \x_n - g_n$. The low rank decomposition of data matrix of all snapshots $S = (\x_1 \ \x_2 \ \cdots \ \x_n)$  is $S = Q \widetilde S$, where
\begin{equation*}
Q = \begin{cases}
    Q_x, \: \x_n \in \mathrm{Range}(X)\\
    \begin{pmatrix}
        Q_x & q_n
    \end{pmatrix}, \: \x_n \notin \mathrm{Range}(X)
\end{cases}, \quad 
\widetilde S = \begin{cases}
    \begin{pmatrix}
        T\widetilde Q^T & g_n
    \end{pmatrix}, \: \x_n \in \mathrm{Range}(X)\\
    \begin{pmatrix}
        T\widetilde Q^T & g_n \\
        \mathbf{0} & \|q_n\|_2
    \end{pmatrix}, \: \x_n \notin \mathrm{Range}(X)
\end{cases}.
\end{equation*}
Then, using $r_x = \mathrm{rank}(X)$, Rayleigh-Ritz quotient \eqref{eq:rayleigh-ritz-gyq} reads
\begin{equation}\label{eq:rayleigh-ritz-utv}
    \widetilde A = \widetilde S(1:r_x, 2:n)\widetilde Q T^{-1} = \begin{pmatrix}
        T\widetilde Q^T(:, 2:n-1) & g_n 
    \end{pmatrix}\widetilde QT^{-1} .
\end{equation}

Let us describe the update of $\widetilde A$ in a scenario where we mantain a fixed window width. In the next step, we want to remove $\x_1$ and add $\x_{n+1}$. With $X = (\x_1 \ \cdots \ \x_{n-1}) = Q_xT\widetilde Q^T$, $g_n$ and $q_n$ available,
\begin{equation*}
    X_{new} = \begin{pmatrix}
        \x_1 & \cdots & \x_{n-1} & \x_n
    \end{pmatrix} = Q_{x,new}T_{new} \widetilde Q_{new}^T, \quad \text{as described in \S \ref{ss:adding_snaps}}.
\end{equation*}
After removal of the first snapshot, we get
\begin{equation*}
    X_{rem} = \begin{pmatrix}
        \x_2 & \cdots & \x_{n-1} & \x_n
    \end{pmatrix} = Q_{x,rem}T_{rem}\widetilde Q_{rem}^T, \quad \text{as described in \S \ref{ss:utv-removing}}.
\end{equation*}
To form the Rayleigh quotient matrix $\widetilde A$ on data $\x_2,...,\x_{n+1}$, we are only missing the low-rank representation of $\x_{n+1}$ in $Q_{x,rem}$, which we get using the Gram-Schmid procedure ($g_n = Q_{x,rem}Q_{x,rem}^T\x_{n+1}$). We can then form the Rayleigh-Ritz matrix, find its eigenvectors $(\lambda_i, \w_i)$ and lift them back to the original space $(\lambda_i, Q_{x,rem}\w_i) = (\lambda_i, \z_i)$. The algorithm is given below (algorithm \ref{alg:DMD_UTV}).
The algorithm can be modified for varying window size.

\begin{algorithm}[!h]
    \caption{$[Q_{x}, T, \widetilde Q, [W, \Lambda, [Z], r]] = \texttt{DMD\_UTV}(Q_x, T, \widetilde Q, \x_{new}, tol_1, tol_2, tol_\alpha, \mathrm{tri})$}\label{alg:DMD_UTV}
\begin{algorithmic}[1]
\REQUIRE  $Q_x, T, \widetilde Q$ from RR-UTV decomposition of $X$; new snapshot $\x_{new}$, tolerances for Gram-Schmidt $tol_1, tol_2$; tolerances for $\alpha$ in downdates $tol_\alpha$; character tri $\in \{'U', 'L' \}$ indicating if $T$ is upper or lower-triangular.
\ENSURE matrices $ Q_{x}, T, \widetilde Q $ from UTVD of $X$, $ W, \Lambda, Z, r$ DMD vectors, values and residuals (see \ref{ALG:DMD_TQ})
    \STATE $[Q_{x}, T, \widetilde Q] = \texttt{UTV\_rem}(Q_x, T, \widetilde Q, \tol_\alpha, \text{tri})$
    \STATE $[q, g_y, \gamma_y] = \texttt{GS\_reorth}(Q_{x},  \x_{new}, tol_1, tol_2)$, \quad \COMMENT{see \S \ref{ss:appendix-gs}}
    \STATE $\widehat \Gyq   = \begin{pmatrix}
        (T\widetilde Q^T)(:, 2:end) & g_y
    \end{pmatrix}\widetilde Q$; \quad \COMMENT{optional}
    \STATE $[W, \Lambda, [Z], r] = \texttt{DMD\_TQ}(Q_x, \widehat \Gyq  , T)$; \quad \COMMENT{optional}
    \IF{$\gamma_y \neq 0$}
    \STATE $Q_{x} = \begin{pmatrix}
        Q_x & q
    \end{pmatrix}$; \quad $\widetilde x_{new} = \begin{pmatrix}
        g_y \\ \gamma_y
    \end{pmatrix}$
    \ELSE 
    \STATE $\widetilde x_{new} = g_y$
    \ENDIF
    \STATE Add the newest snapshot $\widetilde x_{new}$ using updates of RR-UTV (\S \ref{ss:adding_snaps}); $Q_x = Q_{x,new}, T=T_{new}, \widetilde Q = \widetilde Q_{new}$
\end{algorithmic}
\end{algorithm}

Regarding the computational complexity, in the scenario $|\alpha| <1$, the largest matrix $Q_x$ does not change. Instead we do $4r_x-4$ Givens rotations, both on smaller matrices ($r_x\times r_x$ or $r_x\times n$), making computational complexity $\mathcal{O}\left((4r_x(n+r_x)\right)) = \mathcal{O}(n r_x)$. In the scenario $|\alpha| = 1$, we do $3r_x-3$ Givens rotations on smaller matrices and $r_x-1$ Givens rotations on larger matrix $Q_x$ giving rise to complexity $\mathcal{O}\left(2r_x(M+n+2r_x)\right))=\mathcal{O}(Mr_x)$. Fast Givens rotations can be used to speed up the process. 
For efficient updating of $Q_x$ to $Q_{x,rem}=(Q_x H_2^T)(:, 1:r_x-1)$ in the case of extremely large $M$ ($M\gg r_x$), the matrix $H_2$ is explicitly computed and then $(Q_x H_2^T)(:, 1:r_x-1)$ is computed as a BLAS 3 operation (xGEMM).

\subsection{Gray-Scott model} 
\begin{figure}[H]
    \centering
    \includegraphics[width=0.34\linewidth]{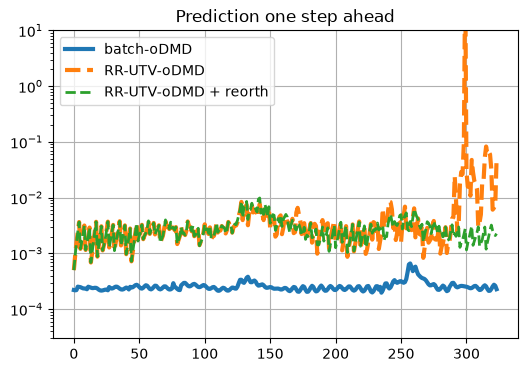}
    \includegraphics[width=0.34\linewidth]{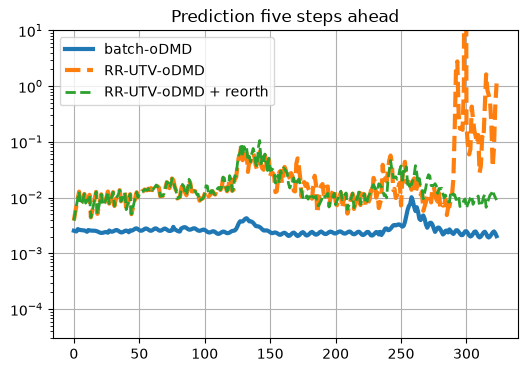}
    \includegraphics[width=0.28\linewidth]{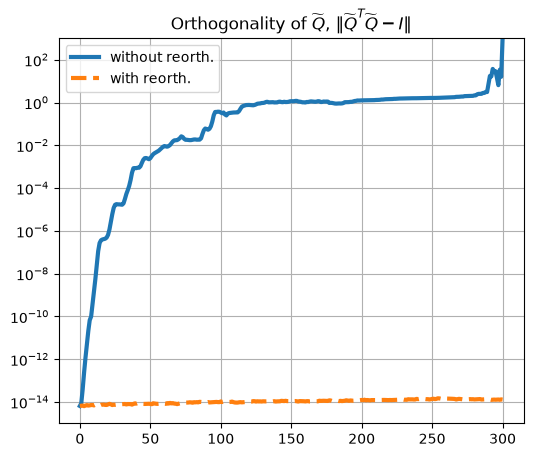}
    \caption{Reorthogonalization (when necessary) keeps  $\widetilde Q$ strictly orthonormal (\emph{right}) and thus provides better UTV decomposition and prediction one step ahead (\emph{left}) and five steps ahead (\emph{middle}).}
    \label{fig:gs-window-reorth}
\end{figure}

We will demonstrate the necessity of reorthogonalization on a concrete example from dynamical systems. Let us look at a Gray-Scott model of reaction-diffusion system with  
parameters $D_u = 1, D_v = 0.5, F = 0.062, k = 0.061 $, initialized with three randomly placed squares on a $350 \times 350$ grid ($M = 122500$).
We gather $n=300$ data snapshots and maintain a fixed window width  $w=150$ for DMD. We  use only the last  $30$ snapshots from the window for prediction. In the first iteration we  use downdates without numerical adjustment (reorthogonalization). 
 \begin{figure}[h]
\centering
  \includegraphics[width=0.34\linewidth]{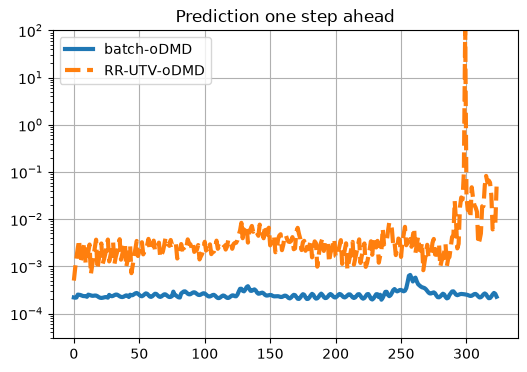}
  \includegraphics[width=0.34\linewidth]{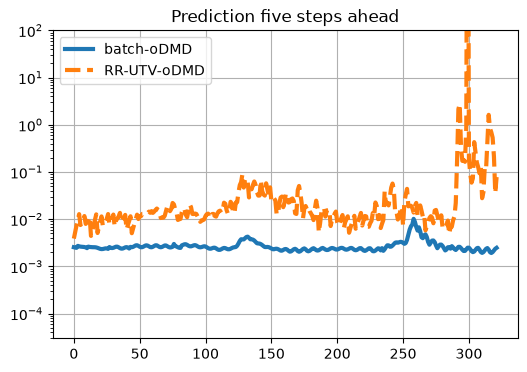}
  \includegraphics[width=0.28\linewidth]{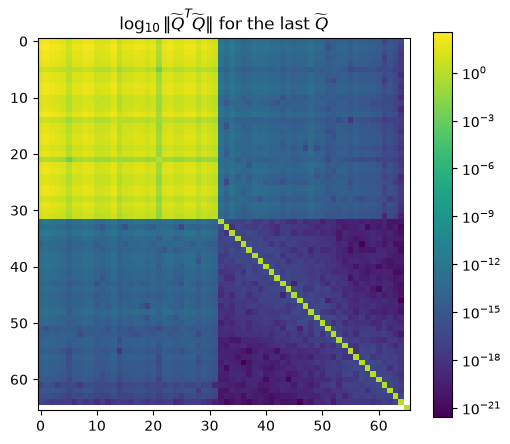}
\caption{Relative error when predicting one (\emph{left}) or five (\emph{middle}) steps ahead using RR-UTV-oDMD and batch-oDMD. The errors are similar, but UTV error explodes near the end. \emph{Right:} orthogonality of $\widetilde Q$ after the final update is almost completely lost.}
\label{fig:gs-window}
\end{figure}
Relative errors for prediction one step ahead using RR-UTV-oDMD and batch-oDMD are shown in figure \ref{fig:gs-window}.  RR-UTV-oDMD has somewhat larger errors, but still relatively small, until the end when the error explodes. We observed that the final $\widetilde Q$ was far away from orthogonal and its orthogonality is critical in the algorithm. We compare the results obtained when using reorthogonalization in figure \ref{fig:gs-window-reorth}. This modified method is more robust compared to the naive implementation as can be seen in prediction errors and orthogonality of $\widetilde Q$ over time. 

\begin{figure}[!h]
\centering
 \includegraphics[width=0.66\linewidth]{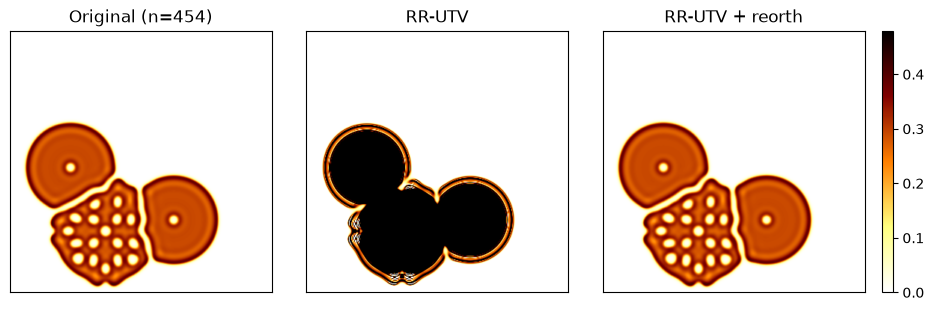}
 \centering
  \includegraphics[width=0.32\linewidth]{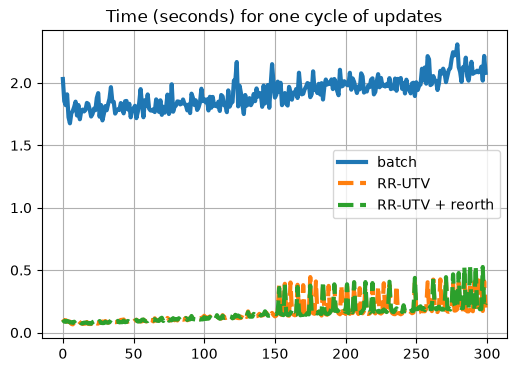}
  
\caption{\emph{Left:} Reconstruction of snapshots one step ahead  after $299$ updates (largest relative error for RR-UTV without reorthogonalization -- its elements reach values of $56$, even though original snapshots stay under $0.5$). \emph{Right:} Time (in seconds) for one cycle of RR-UTV-oDMD and RR-UTV-oDMD with reorthogonalization compared to batch-oDMD. Both UTV methods took $\approx 10\%$ of time compared to batch approach. Reorthogonalization did not introduce significant increase in timing. }
\label{fig:gs-time}
\end{figure}

Figure \ref{fig:gs-time} displays (in the rightmost panel) the time needed for one cycle of oDMD relative to batch-oDMD.  One cycle includes removing one snapshot, adding one snapshot and making a prediction five steps ahead (using least squares). Relative time is smaller when using RR-UTV-oDMD since all calculations are done in $r_x$-dimensional space, then lifted back into original dimension ($\R^M$). Spikes on the graph coincide with the steps in which rank of $X$ decreased, i.e. when Givens rotations needed to be performed on the large matrix $Q_x$. This can additionally be made faster by using a blocking method (in our implementation we applied each rotation independently to $Q_x$). 

\subsection{RR-UTV for a wide data matrix ($M\ll n)$}\label{ss:RR-UTV-wide}

RR-UTV-oDMD can also be applied in wide data matrix scenario.
If $X$ is rank-deficient the solution of $\min_A\norm{X^TA^T-Y^T}_F$ is again non-unique, and Rayleigh-Ritz method should be employed. Starting from two sided orthogonal rank-revealing decomposition 
$X = Q_x T \widetilde{Q}^T, \quad Q_x\in\R^{M\times r_x}, T\in \R^{r_x \times r_x}, \widetilde{Q}\in\R^{n\times r_x}$ we can proceed exactly as in section \ref{S:UTV} -- updating Rayleigh quotient $\widetilde{A}$ and $Q_x$.

\begin{rem}
    If $X$ starts from full rank, we can consider RQ or LQ decomposition our RR-UTV decomposition 
$$X = T \widetilde{ Q}^T = I T\widetilde{Q}^T.$$ While matrix stays full rank, $|\alpha|$ (from \eqref{eq:orth-GQ_tilde}) will be less than $1$, and no modification of orthogonal basis $I$ will be done. If the rank reduces ($|\alpha|=1$), Givens rotations will be applied to identity matrix $I$, and last row discarded giving rank-revealing orthonormal basis for current leading snapshot matrix $X$. 
\end{rem}

Operations that were cheap and dominant in tall matrix scheme (manipulations of $\widetilde Q$) are now expensive as $\widetilde Q$ has $n\gg M$ columns. Forming $\widetilde Y$ for each DMD (algorithm \ref{alg:DMD_UTV} and the following remark) can also be expensive. This can be resolved by using orthogonal transformations in a different order on a lower triangular matrix. Let $X = Q_x L \widetilde Q^T$ ($L$ is lower triangular).

The scheme for downdates is as follows. We start with a lower triangular matrix $L$, then, to transform first row of $\widetilde Q$ into $\begin{pmatrix}
    \alpha & 0 & \cdots & 0
\end{pmatrix}^T$, while keeping $L$ in a "close-to-triangular" form, we apply Givens rotations to pairs  $(i, i+1)$ of columns of $\widetilde Q$, with $i=r_x-1, r_x-2,...,1$ (in that order) resulting in
\begin{equation*}
    L = \left(\begin{smallmatrix}
        * &  & & & \\
        * & * & & & \\
        * & * & * & & \\
        * & * & * & * & \\
        * & * & * & * & * 
    \end{smallmatrix}\right) \xrightarrow{\text{Givens}} \left(\begin{smallmatrix}
        * & + & & & \\
        * & * & + & & \\
        * & * & * &+ & \\
        * & * & * & * &+ \\
        * & * & * & * & * 
    \end{smallmatrix}\right) =: LH_1^T.
\end{equation*}
 Then, depending on whether $|\alpha|$ is one or smaller than one, we remove the first column, or transform $LH_1^T$ back to lower-triangular. Assume $|\alpha| = 1$, then $L_2 = (LH_1^T)(:, 2:r_x)$
\begin{equation*}
    L_2 = \left(\begin{smallmatrix}
         + & & & \\
         * & + & & \\
         * & * &+ & \\
         * & * & * &\color{red}+ \\
         * & * & * & \color{red}* 
    \end{smallmatrix}\right) \rightarrow 
     \left(\begin{smallmatrix}
         + & & & \\
         * & + & & \\
         * & * &\color{red}+ & \\
         * & * & * &* \\
         * & * & \color{red}* & 0 
    \end{smallmatrix}\right) \rightarrow \cdots \rightarrow \left(\begin{smallmatrix}
         * & & & \\
         * & * & & \\
         * & * &* & \\
         * & * & * &* \\
         0 & 0 & 0 & 0 
    \end{smallmatrix}\right) = \begin{pmatrix}
        L_{rem} \\ \mathbf{0}
    \end{pmatrix}.
\end{equation*}
Sine the orthogonal transformations were applied on rows of $L_2$, we were multiplying it from the left. That means that transposed orthogonal transformations will be applied to $Q_x$ (to maintain equality). If $|\alpha| <1$, then, we denote $L_2 = LH_1^TD_\alpha^{-1}$. We apply Givens rotations to return it back to lower triangular but this time also from the right in order to avoid manipulating the (now large) matrix $\widetilde Q$. We perform Givens rotations on rows $(i, i+1)$ for $i=r_x-1,...,1$ (in that order).
\begin{equation*}
    L_2 = \left(\begin{smallmatrix}
         * & + & & & \\
        * & * & + & & \\
        * & * & * &+ & \\
        * & * & * & * &\color{red}+ \\
        * & * & * & * & \color{red}* 
    \end{smallmatrix}\right) \rightarrow \left(\begin{smallmatrix}
         * &  & & & \\
        * & * & + & & \\
        * & * & * &\color{red}+ & \\
        * & * & * & \color{red}* & \\
        * & * & * & * & * 
    \end{smallmatrix}\right)  \rightarrow \cdots \rightarrow \left(\begin{smallmatrix}
        * &  & & & \\
        * & * &  & & \\
        * & * & * & & \\
        * & * & * & * & \\
        * & * & * & * & * 
    \end{smallmatrix}\right) = L_{rem}.
\end{equation*}
The transposed orthogonal rotation matrices are then applied to $Q_x$.
\begin{rem}
    If $X$ can be assumed to have full (row) rank throught the sliding window, solution to the DMD problem \eqref{eq:min_A} is unique and equal to $A = YX^\dagger$. Moreover, $Q_x$ will be $I$ throughout the whole time (if we use the first version with updates focused on $\widetilde Q$) and this method is reduced to simpler LQ (RQ) updates and downdates with a square orthogonal matrix. We  address this method in a separate paper.
\end{rem}

\section{Compressed online DMD}\label{S:COmpressedDMD}

The streaming DMD and the TQ-sDMD are both designed for fast updating of the Rayleigh quotient DMD matrix after receiving new data snapshots. Moreover, both are suitable for long high dimensional trajectories from low dimensional manifold by using (updating after adding new data) the cross products $\widetilde Y\widetilde X^T$, $\widetilde X\widetilde X^T$ and $\widetilde Y\widetilde Q$, respectively, without effectively storing $\widetilde X, \widetilde Y$, $\widetilde Q$. In this way, even large number $n$ of snapshots cannot increase memory footprint.

Compressed updates were already addressed in \cite{Drmac-Djimoti-StrDMD-2026} and touched upon in \S \ref{S=TQsDMD}. 
The advantage of using and updating the cross--product matrices is limited to only adding new snapshots. Such simplification is not possible if oldest snapshot is to be removed, because the individual columns of $\widetilde X$ and $\widetilde Y$ are blended in and cannot be uniquely restored from $\widetilde Y\widetilde X^T$, $\widetilde X\widetilde X^T$ and $\Gyq =\widetilde Y\widetilde Q$. Indeed, those matrices remain unchanged if $\widetilde X$ and $\widetilde Y$ are multiplied from the right by an arbitrary orthogonal matrix. However, some additional information from $\widetilde Q$ (or $\widetilde X$) can make these downdates possible.

\subsection{Compressed downdates}

In this section, we propose a compressed downdating method that fully removes old snapshots (instead of dampening their influence).   
UTV downdates from the previous section will be employed, but mainly on compressed matrices $T \in \R^{r_x \times r_x}$ and $\Gyq   \in \R^{r\times r_x}$. 
We will additionally assume $\widetilde X$ or $\widetilde Q$ is stored somewhere in memory (among other things, $\widetilde X = T\widetilde Q^T$ will be needed for forecasting). 

 Let $\widetilde q_1^T$ be the first row of $\widetilde Q$ as before. We start by computing $|\alpha| = \|{\widetilde q_1}\|_2$. 
Matrix $T$ is downdated as described in \S \ref{ss:utv-removing}.
The important thing to keep in mind is that we did not need the whole $\widetilde Q$ to update $T$, but instead only  $\widetilde q_1 = T^{-1}\widetilde x_1$. We can compute $\alpha$ and $c = \sqrt{1-\alpha^2}$ from $\widetilde q_1$, and find orthogonal transformations $H_1$ such that $H_1^T \widetilde q_1 = (\alpha, 0, \cdots, 0)$, or $H$ such that $H^T (\widetilde q_1^T \ \ c)^T = \pm e_{r_x+1}$ (depending on if we do first method (\S \ref{sss:alpha<1_first}),  or second (\S \ref{sss:alpha<1_second}).

We shall now focus on downdates of $\Gyq  $. Let $\boxed{|\alpha| = 1}$. Then, with $H_1$ such that $H_1\widetilde q_1 = (\pm \alpha, 0, \dots, 0) = \pm e_1$,
\begin{equation*}
   \Gyq  H_1^T = \begin{pmatrix}
        \widetilde y_1 & \widetilde Y_{rem}
    \end{pmatrix}\begin{pmatrix}
        \pm1 & \mathbf 0 \\
        \mathbf{0} & W_2
    \end{pmatrix} = \left[ W_2 = \widetilde Q_{rem}\right] = \begin{pmatrix}
        \pm\widetilde y_1 & \widetilde Y_{rem}\widetilde Q_{rem}
    \end{pmatrix} = \begin{pmatrix}
       \pm \widetilde y_1 & \Gyq'  _{rem}
    \end{pmatrix},
\end{equation*}
meaning $\Gyq ' _{rem} = \Gyq  H_1^T(:, 2:r_x)$. Changes to orthogonal basis of $X$ are not yet manifested in $\Gyq'_{rem}$ (hence the apostrophe in notation). To fully update $\Gyq_{rem}$ procedure from  \S \ref{s:weighted-reorth_yn}. 
Now let $\boxed{|\alpha|<1}$. In the first scenario (\S \ref{sss:alpha<1_first}), the same $H_1$ is applied first, 
keeping in mind that now $w_1$ is not zero. 
\begin{equation*}
    \Gyq  H_1^T = \begin{pmatrix}
        \widetilde y_1 & \widetilde Y_{rem}
    \end{pmatrix}\begin{pmatrix}
        \alpha & \mathbf 0 \\
        w_1 & W_2
    \end{pmatrix} = \begin{pmatrix}
        \alpha\widetilde y_1 + \widetilde Y_{rem}w_1 & \widetilde Y_{rem}W_2
    \end{pmatrix} = \widetilde Y_{rem}\begin{pmatrix}
        w_1 & W_2
    \end{pmatrix} + \begin{pmatrix}
        \alpha \widetilde y_1 & \mathbf 0
    \end{pmatrix}.
\end{equation*}
On the other hand, using notation from \S \ref{sss:alpha<1_first},  $\Gyq  _{rem} = \left[\widetilde Y_{rem} (w_1 \ \ W_2)\right]D_\alpha H_3^T$. Meaning $\Gyq  $ can be updated as 
\begin{equation*}
    \Gyq  ' = \Gyq  H_1^T- (\alpha \widetilde y_1 \  \ \mathbf{0}), \quad \Gyq  _{rem} = \Gyq  'D_\alpha  H_3^T.
\end{equation*}
In the second scenario (\S \ref{sss:alpha<1_second}), the orthogonal matrix $\widetilde Q$ is first expanded with $u = \frac{1}{c}(e_1 - \widetilde Q\widetilde q_1)$ (recall $c = \sqrt{1-\alpha^2}$).
\begin{equation*}
    \widetilde Y \begin{pmatrix}
        \widetilde Q & u
    \end{pmatrix} = \begin{pmatrix}
        \widetilde Y \widetilde Q & \widetilde Y u
    \end{pmatrix} = \left[ \widetilde Yu = \frac{1}{c}(\widetilde y_1 - \Gyq \widetilde q_1) \right] = \begin{pmatrix}
        \Gyq  & \frac{1}{c}(\widetilde y_1 - \Gyq \widetilde q_1)
    \end{pmatrix} 
\end{equation*}
We still have to apply $H^T$ from the right. 
\begin{equation*}
    \widetilde Y \begin{pmatrix}
        \widetilde Q & u
    \end{pmatrix}H^T = \begin{pmatrix}
        \widetilde y_1 & \widetilde Y_{rem}
    \end{pmatrix}\begin{pmatrix}
        \mathbf 0 & \pm 1 \\
        \widetilde Q_{rem} & \mathbf 0
    \end{pmatrix} = \begin{pmatrix}
        \widetilde Y_{rem} \widetilde Q_{rem} & \pm\widetilde y_1
    \end{pmatrix}.
\end{equation*}
The updates are done, first by expanding $\Gyq  $ with a new column, then orthogonal matrix $H$ is applied and the last column cut off,
\begin{equation*}
    g_{y} = \frac{1}{c}(\widetilde y_1 - \Gyq  \widetilde q_1), \quad \Gyq  ' = (\Gyq   \ \ g_y), \quad \Gyq   _{rem} = \Gyq  'H^T(:, 1:r_x).
\end{equation*}

Aside from $\widetilde q_1$, in these updates we needed $\widetilde y_1$, which is either $\widetilde y_1 = \widetilde x_2$ (if $Q = Q_x$) or $\widetilde y_1 = (\widetilde x_2^T \ \ 0)^T$ (if $Q$ has one more column than $Q_x$). It will be clear in which scenario we are depending on the size of $\Gyq   \in \R^{r \times r_x}$. 

When $|\alpha|=1$, we had made changes to $Q_x$ ($Q_{x,rem} = (Q_xH_2^T)(:, 1:r_x-1) = Q_x \left[ H_2(1:r_x-1,:)\right]^T$). These changes have to be passed onto $\widetilde X = Q_x^TX$ and $\Gyq   =(Q^T Y) \widetilde Q$. Let $\widehat H_2 = H_2(1:r_x-1,:)$, then
\begin{equation*}
    (Q_{x,rem}^T)X_{rem} = \widehat H_2 Q_x^T X_{rem} = \widehat H_2\widetilde X_{rem}.
\end{equation*}
Changes to $\Gyq$ are as described in \S \ref{s:weighted-reorth_yn}. The only difference is that $G_\perp'$ has either two rows (state A) or one row (state B). In the latter scenario, no householder transformations are necessary, we just need to read if the last element is zero (we remain in state B) or not (we move onto state A). In the first scenario, in place of Householder reflectors, one Givens rotation can be used. 

After we downdate $\Gyq  $ and $T$, Rayleigh-quotient matrix $\widetilde A = \Gyq  (1:r_x,:)T^{-1}$ can be formed and the rest of the DMD procedure done. We summarize this compressed version of downdates in algorithm \ref{alg:compressed_downdates}. 

\begin{algorithm}[!h]
    \caption{$[Q_{x}, \Gyq  , T] = \texttt{compressed\_downdate}(Q_x, \Gyq  , T, \widetilde x_1, \widetilde y_1, tol_\alpha)$}\label{alg:compressed_downdates}
\begin{multicols}{2}
\begin{algorithmic}[1]
\REQUIRE  $Q_x$ orthonormal basis of $X$, compressed matrices $\Gyq  , T$; $\widetilde x_1, \widetilde y_1$ two oldest snapshots (in current window);  tolerances for $\alpha$ in downdates $tol_\alpha$
\ENSURE updated matrices $ Q_{x}, \Gyq  , T$
    \STATE form $\widetilde q_1 = T^{-1}\widetilde x_1$ \COMMENT{\emph{possibly with CSNE}}
    \STATE compute $|\alpha| = \|\widetilde q_1\|_2$
    \STATE $r_x = \mathrm{size}(T, 1)$; $r = \mathrm{size}(\Gyq, 1)$
    \IF{$|\alpha| \geq \tol_\alpha$}
    \STATE find $H_1$ such that $H_1 \widetilde q_1 = \alpha e_1$ \COMMENT{$w_2 = \mathbf 0$}
    \STATE $T = TH_1(2:r_x,:)^T$; $\Gyq   = \Gyq  H_1(2:r_x,:)^T$
    \STATE find $H_2$ such that $H_2 T_2 = \left( \begin{smallmatrix}
        T_{rem} \\ \mathbf 0
    \end{smallmatrix}\right) $
    \STATE let $\widehat H_2 = H_2(1:r_x-1,:)$
    \STATE $T = \widehat H_2T$;  $Q_x = Q_x\widehat H_2^T$
    \STATE  $\Gyq(1:r_x,:)   = 
        \widehat H_2 \Gyq(1:r_x,:)  $ 
    \STATE update the last row of $\Gyq$ and $Q$ (if necessary) \COMMENT{as in \S \ref{s:weighted-reorth_yn})} 
    \ELSIF{$|\alpha|<\tol_\alpha$ \AND method 1}
    \STATE find $H_1$ such that $H_1 \widetilde q_1 = \alpha e_1$
    \STATE $T = TH_1^T$;  \quad $\Gyq   = \Gyq  H_1^T - \alpha \widetilde y_1$
    \STATE $c = \sqrt{1-\alpha^2}$
    \STATE $T[:, 1]= c\cdot T[:, 1]$; $\quad \Gyq  [:, 1] = \Gyq  [:, 1]/c$
    \STATE find $H_3$ such that $TH_3^T$ is triangular 
    \STATE $T = TH_3^T$; $\Gyq   = \Gyq  H_3^T$
    \ELSIF{$|\alpha|<\tol_\alpha$ \AND method 2}
    \STATE form $g_y = (\widetilde y_1 - \Gyq  \widetilde q_1)/c$ 
    \STATE $\Gyq   = (\Gyq   \ \ g_y) $ 
    \STATE find $H$ such that $(\widetilde q_1 \ \ c)H^T = (0,\dots, 0, \pm 1)$
    \STATE $T = TH(1:r_x,:)^T$; $\Gyq   = \Gyq  H(1:r_x,:)^T$
    \ENDIF
\end{algorithmic}
\end{multicols}
\end{algorithm}

\subsubsection{Numerical issues and remedies}

\begin{figure}[!h]
\centering
   \includegraphics[width=0.32\linewidth]{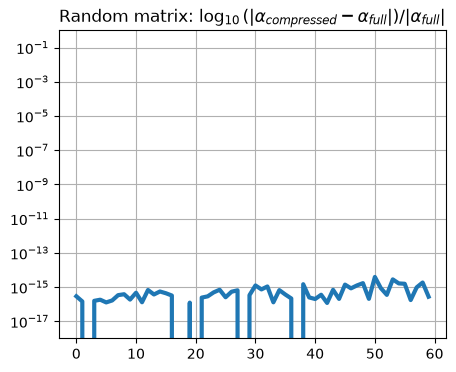}
\includegraphics[width=0.32\linewidth]{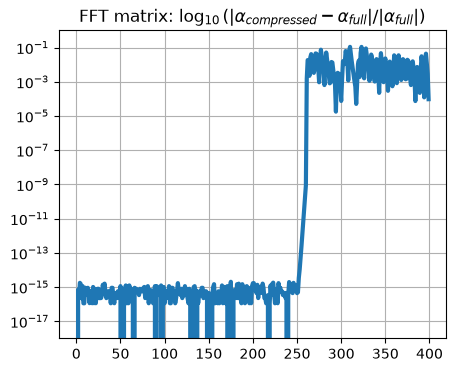}
\includegraphics[width=0.32\linewidth]{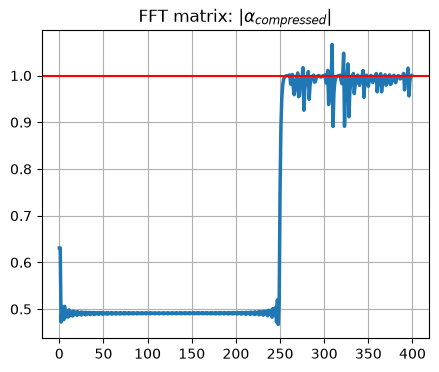}
\caption{\label{FIG:compressed_downdates}  \emph{Left:} On a random matrix, computed $|\alpha|$ coincide up to $10^{-15}$. \emph{Middle:} On the FFT matrix, $|\alpha|$ coincide until around $250$-th snapshot when $|\alpha|$ grows. \emph{Right:} $|\alpha|$ computed in a compressed application grows past $1$.}
\end{figure}

Numerical properties of compressed downdates will now be empirically examined. We will compare values of $\alpha$ obtained from explicitly downdating UTV decomposition to the ones obtained when implicitly using it. In figure \ref{FIG:compressed_downdates} we compare computed values of $\alpha$ for a random matrix $S$ (left) and for FFT matrix as in \S \ref{S:numerical_ortho_FFT} (we take $\widetilde S = (\widetilde X_{FFT} \ \  \widetilde y_{n})$, with $\widetilde y_n$ a random vector). The proposed updates work well on a random matrix, but encounter some problems on a more complicated example (such as FFT), with $|\alpha|$ surpassing $1$.  

\noindent What we observed in figure \ref{FIG:compressed_downdates} was not unexpected - we had already observed two numerical shortcomings in UTV downdates in the third section (\S \ref{S:numerical_ortho_FFT}): 
\begin{itemize}
\itemsep0em
    \item loss of orthogonality of $\widetilde Q$ due to  large $\alpha < \tol_\alpha$ (method 1) and
    \item loss of orthogonality of $\widetilde Q$ due to vector $u$  not being numerically orthogonal to $\widetilde Q^T$ (method 2).
\end{itemize}
Another loss of accuracy can occur due to the fact that we do not store $\widetilde Q$ explicitly but instead form $\widetilde q_1$ as $\widetilde q_1 = T^{-1}\widetilde x_1$. A similar problem was thoroughly addressed in \cite{bjorck1994accurate}. Downdates of $T$ can be understood as downdates of $\widetilde X \widetilde X^T = TT^T$ (as long as $\widetilde X$ is full rank). This is equivalent to Cholesky decomposition (exactly Cholesky decomposition if $T$ is lower-triangular). As it was noted in paper \cite{bjorck1994accurate} using $T$ to form the downdating transformations can be a much more ill-conditioned problem than downdating original matrix $\widetilde X$. Instead, they propose using corrected seminormal equations (CSNE). We will first briefly introduce CSNE in this context.

Consider the optimization problem 
\begin{equation*}
    \min_x \|e_1 - \widetilde X^T x\|_2 = \min_x \| e_1 - \widetilde Q T^T x\|_2.
\end{equation*}
Due to projection theorem, the minimum is obtained for $T^Tx = \widetilde Q^T e_1 = \widetilde q_1$ ($x = T^{-T}\widetilde q_1$). For such $x$, norm of $e_1 - \widetilde X^Tx$ will be exactly $c$ from definition of $u = \frac{1}{c}(e_1 - \widetilde Q \widetilde q_1)$.

We will solve the minimization problem using two iterations. Assume $T, \widetilde x_1$ and $\widetilde X$ are available. 
\begin{enumerate}
    \item $Tq = \widetilde x_1, \quad T^Tv = q, \quad t = e_1 - \widetilde X^Tv$.
    \item $T \delta q = \widetilde Xt \ \text{ and } \ q = q+\delta q, \quad T^T\delta v = \delta q, \quad t = t-\widetilde X^T \delta v$.
\end{enumerate}
As we have announced $c = \|t\|_2$, and computed $\widetilde q_1$ will be $\widehat q_1 = q$.  Using CSNE returns a more correct approximation of $\widetilde q_1$ (\cite{bjorck1994accurate}). 
When we applied CSNE for the FFT problem, it did not resolve the problem of $|\alpha|$ surpassing $1$ -- reorthogonalization was necessary. 

\begin{figure}[!h]
    \centering
    \includegraphics[width=0.31\linewidth]{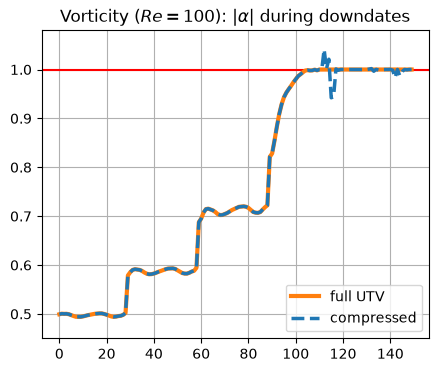}
    \includegraphics[width=0.31\linewidth]{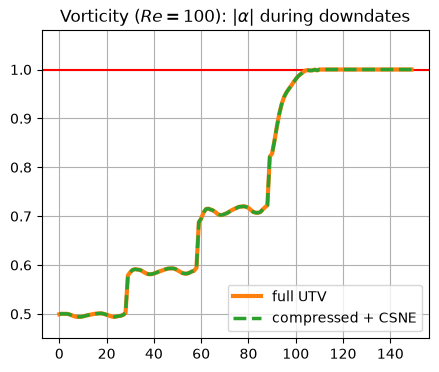}
    \includegraphics[width=0.32\linewidth]{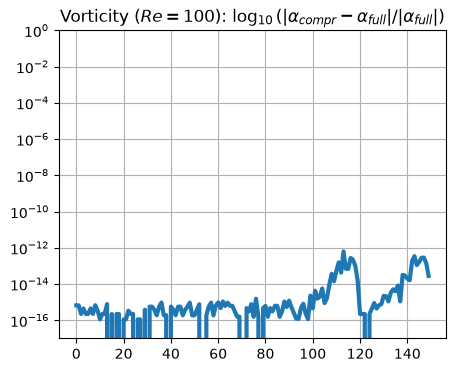}
    \caption{Computed $|\alpha|$ on vorticity data with $Re=100$. \emph{Left:} $|\alpha|$ from compressed downdates (without CSNE) sometimes deviates from true value (including surpassing $1$). \emph{Middle:} When CSNE is employed, values of $|\alpha|$ align well, up to relative error $10^{-12}$ (\emph{right}). }
    \label{fig:vort_100_csne}
\end{figure}

We then applied compressed downdates to a less ill-condition dataset, vorticity data with $Re=100$ from \S \ref{sss:vort_data_100}. We had already seen that this data is less ill-conditioned. We start with $T$ and $\Gyq$ computed for the whole data matrix then iteratively downdate, until we remove all snapshots. The same thing is done explicitly for the matrices $Q_x$, $T$ and $\widetilde Q$ from UTV decomposition. Computed $|\alpha|$ are shown in figure \ref{fig:vort_100_csne}. We take the  values of $|\alpha|$ computed with full UTV (with reorthogonalization) to be correct and compare compressed computed values to them.  Without CSNE it occurred that $|\alpha|$ deviated a bit (including surpassing $1$). When we added CSNE, values of $|\alpha|$ aligned with those computed using full UTV decomposition. 
Further research into possibility of compressed downdates without explicitly storing $\widetilde Q$ is necessary. 

For now, to perform reorthogonalization, we assume that matrix  $\widetilde Q$ is  stored somewhere in memory instead of $\widetilde X$. These matrices require the same computer storage (they both have $nr_x$ elements). With  $\widetilde X$ stored, downdates are computationally less expensive. If $|\alpha| <1$ we do not need to change $\widetilde X$, only $T$. This is not the case if we have $\widetilde Q$ (we need to update both matrices $T$ and $\widetilde Q$ regardless of $|\alpha|$). The advantage of updates with $\widetilde Q$ stored is that we have one system less to solve as there is no need to compute $T^{-1}\widetilde x_1 (=\widetilde q_1)$ nor CSNE. We can directly read $\widetilde q_1$ from $\widetilde Q$. Updates to $\widetilde Q$ are done as described in \S \ref{ss:utv-removing}. 

\begin{rem}
    In the latter case we are downdating $Q_x, T, \widetilde Q$ and $\Gyq$ (more matrices than when doing direct UTV downdates). This method should be employed if $n$ is large and $r_x \ll n$. Formation of $\widetilde A = \Gyq T^{-1}$ will be faster than forming $\widetilde Y \widetilde Q$ each time (inner dimension $n$). In this case orthogonal rotations on $\widetilde Q$ should not be done one by one, but instead blocked to take advantage of BLAS 3 operations.
\end{rem}

\section{Concluding remarks and future work}
We have defined a new framework for developing efficient and numerically robust implementations of online (E)DMD and Koopman-Schur (E)DMD, with particular attention to numerical aspects of downdating. Downdating is inherently ill--conditioned and we have identified several critical issues and successfully addressed some of them. However, some key questions remain unresolved, and we plan to explore them in future studies. For example, 
repeated truncations (\S \ref{SS=TQsDMDzab-Reset}) perturb the exact shift structure between $X$ and $Y$. A sharper analysis of how this defect  accumulates, together with cheap running estimates of the total error, could
be used to  guide restarts.
Further, the tolerance for detecting a new direction and the truncation tolerance  should be chosen adaptively. They could be linked to the noise level of the data, to the forgetting factor and to the required residual accuracy of the Ritz pairs.

On the software development side, blocked updates and mixed--precision arithmetic could make the scheme efficient for large--scale and high--performance computing applications. 

\section*{Acknowledgment}
Both authors are supported by the Croatian Science Foundation (HRZZ) Grant IP-2025-02-3733 \emph{``Data driven identification and dimension reduction of dynamical systems''}
and in parts by the European Union – NextGenerationEU through the National Recovery and Resilience Plan 2021-2026,  institutional grant of University of Zagreb Faculty of Science (IK IA 1.1.3. Impact4Math) and the \emph{``Implementation of cutting-edge research and its application as part of the Scientific Center of Excellence for Quantum and Complex Systems, and Representations of Lie Algebra''},  Grant No. PK.1.1.10.0004, co-financed by the European Union through the European Regional Development Fund - Competitiveness and Cohesion Programme 2021-2027.

\newpage 
\bibliographystyle{plain} 
\bibliography{bibliography}

@article{Colbrook_Ayton_Szőke_2023-resDMD, title={Residual dynamic mode decomposition: robust and verified Koopmanism}, volume={955}, DOI={10.1017/jfm.2022.1052}, journal={Journal of Fluid Mechanics}, author={Colbrook, Matthew J. and Ayton, Lorna J. and Szőke, Máté}, year={2023}, pages={A21}}

@article{Colbrook-AnotherLook-2024,
  title    = {Another look at residual {Dynamic Mode Decomposition} in the regime of fewer snapshots than dictionary size},
  journal  = {Physica D: Nonlinear Phenomena},
  volume   = {469},
  pages    = {134341},
  year     = {2024},
  issn     = {0167--2789},
  doi      = {https://doi.org/10.1016/j.physd.2024.134341},
  url      = {https://www.sciencedirect.com/science/article/pii/S0167278924002926},
  author   = {Matthew J. Colbrook}
}

@article{Colbrook-Townsend-Rigor-2024,
  author   = {Colbrook, Matthew J. and Townsend, Alex},
  title    = {Rigorous data--driven computation of spectral properties of {Koopman} operators for dynamical systems},
  journal  = {Communications on Pure and Applied Mathematics},
  volume   = {77},
  number   = {1},
  pages    = {221--283},
  doi      = {https://doi.org/10.1002/cpa.22125},
  year     = {2024}
}

@article{ANANTHARAMU2019355,
title = {A parallel and streaming Dynamic Mode Decomposition algorithm with finite precision error analysis for large data},
journal = {Journal of Computational Physics},
volume = {380},
pages = {355-377},
year = {2019},
issn = {0021-9991},
doi = {https://doi.org/10.1016/j.jcp.2018.12.012},
url = {https://www.sciencedirect.com/science/article/pii/S0021999118308088},
author = {Sreevatsa Anantharamu and Krishnan Mahesh}
}

@inproceedings{Barlow1996ModifyingTO,
  title={Modifying two-sided orthogonal decompositions: algorithms, implementation, and applications},
  author={Jesse L. Barlow and Peter A. Yoon},
  year={1996},
  url={https://api.semanticscholar.org/CorpusID:56506773}
}

@article{bjorck1994accurate,
  author  = {Bj{\"o}rck, {\AA}ke and Park, Haesun and Eld{\'e}n, Lars},
  title   = {Accurate downdating of least squares solutions},
  journal = {SIAM Journal on Matrix Analysis and Applications},
  volume  = {15},
  number  = {2},
  pages   = {550--570},
  year    = {1994},
  doi     = {10.1137/S089547989222895X}
}

@article{
soft_robotics_koopman,
author = {David A. Haggerty  and Michael J. Banks  and Ervin Kamenar  and Alan B. Cao  and Patrick C. Curtis  and Igor Mezić  and Elliot W. Hawkes },
title = {Control of soft robots with inertial dynamics},
journal = {Science Robotics},
volume = {8},
number = {81},
pages = {eadd6864},
year = {2023},
doi = {10.1126/scirobotics.add6864},
URL = {https://www.science.org/doi/abs/10.1126/scirobotics.add6864},
eprint = {https://www.science.org/doi/pdf/10.1126/scirobotics.add6864}
}

@ARTICLE{Drmac-Djimoti-StrDMD-2026,
       author = {{Drma{\v{c}}}, Z. and {{\DJ}imoti}, E.},
        title = {New Robust Streaming DMD with Forecasting},
      journal = {arXiv e-prints},
         year = 2026,
        month = apr,
          doi = {10.48550/arXiv.2604.02928},
archivePrefix = {arXiv},
       eprint = {2604.02928},
 primaryClass = {cs.NA},
       adsurl = {https://ui.adsabs.harvard.edu/abs/2026arXiv260402928D}
}

@article{Barlow_Erbay-modifiable-rr-ulv-tulv,
author = {Barlow, Jesse L. and Erbay, Hasan},
title = {Modifiable low-rank approximation to a matrix},
journal = {Numerical Linear Algebra with Applications},
volume = {16},
number = {10},
pages = {833-860},
doi = {https://doi.org/10.1002/nla.651},
url = {https://onlinelibrary.wiley.com/doi/abs/10.1002/nla.651},
eprint = {https://onlinelibrary.wiley.com/doi/pdf/10.1002/nla.651},
year = {2009}
}

@InProceedings{Barlow_Ebru_Erbay-block-truncated-rr-ulv,
author="Barlow, Jesse L.
and Aydo{\u{g}}an, Ebru
and Erbay, Hasan",
editor="Nagamalai, Dhinaharan
and Kumar, Ashok
and Annamalai, Annamalai",
title="Block Updates on Truncated ULV Decomposition",
booktitle="Advances in Computational Science, Engineering and Information Technology",
year="2013",
publisher="Springer International Publishing",
address="Heidelberg",
pages="73--79",
isbn="978-3-319-00951-3"
}

@article{SCHMID_2010, 
title={Dynamic mode decomposition of numerical and experimental data}, 
volume={656}, 
DOI={10.1017/S0022112010001217}, 
journal={Journal of Fluid Mechanics}, 
author={Schmid, P. J.}, 
year={2010}, 
pages={5-28}}

@article{Schmid-Sesterhenn-DMD-2008,
	author = {Schmid, P. J. and Sesterhenn, J.},
	year = {2008},
	pages = {208},
	title = {{Dynamic Mode Decomposition} of numerical and experimental data},
	journal = {Bull. Amer. Phys. Soc., 61st APS meeting, San Antonio.}
}

@article{hemati_williams_rowley_2014, 
title={Dynamic mode decomposition for large and streaming datasets}, 
volume={26}, DOI={https://doi.org/10.1063/1.4901016}, 
number={11}, 
journal={Physics of Fluids}, 
publisher={American Institute of Physics}, 
author={Hemati, M. S. and Williams, M. O. and Rowley, C. W.}, year={2014} }

@article{zhang_DMD,
author = {Zhang, H. and Rowley, C. W. and Deem, E. A. and Cattafesta, L. N.},
title = {Online Dynamic Mode Decomposition for Time-Varying Systems},
journal = {SIAM Journal on Applied Dynamical Systems},
volume = {18},
number = {3},
pages = {1586-1609},
year = {2019},
doi = {10.1137/18M1192329}
}

@article{qr_reorthogonalizaion-1976,
author = {Daniel, J. and Gragg, William and Kaufman, Linda and Steward, G},
year = {1976},
month = {10},
pages = {772-795},
title = {Reorthogonalization and Stable Algorithms for Updating the Gram-Schmidt QR Factorization},
volume = {30},
journal = {Mathemathics of Computation},
doi = {10.1090/S0025-5718-1976-0431641-8}
}

@book{higham-asna,
author = {Higham, N. J.},
title = {Accuracy and Stability of Numerical Algorithms},
publisher = {Society for Industrial and Applied Mathematics},
year = {2002},
doi = {10.1137/1.9780898718027},
address = {},
edition   = {Second},
URL = {https://epubs.siam.org/doi/abs/10.1137/1.9780898718027},
eprint = {https://epubs.siam.org/doi/pdf/10.1137/1.9780898718027}
}

@ARTICLE{jovschnicPOF14,
AUTHOR = {M. R. Jovanovi\'c and P. J. Schmid and J. W. Nichols},
TITLE = {Sparsity-Promoting Dynamic Mode Decomposition},
JOURNAL = {Phys. Fluids},
VOLUME = {26},
NUMBER = {2},
PAGES = {024103 (22 pages)},
YEAR = {2014}
}

@article{Korda_Mezic-convergence_EDMD,
   title={On Convergence of Extended Dynamic Mode Decomposition to the Koopman Operator},
   volume={28},
   ISSN={1432-1467},
   url={http://dx.doi.org/10.1007/s00332-017-9423-0},
   DOI={10.1007/s00332-017-9423-0},
   number={2},
   journal={Journal of Nonlinear Science},
   publisher={Springer Science and Business Media LLC},
   author={M. Korda and I. Mezi\'{c}},
   year={2017},
   month=nov, pages={687–710} }

@article{Drmac-DMD-TOMS-2024,
	author = {Z. Drma\v{c}},
	title = {A {LAPACK} Implementation of the {Dynamic Mode Decomposition}},
	year = {2024},
	issue_date = {March 2024},
	publisher = {Association for Computing Machinery},
	address = {New York, NY, USA},
	volume = {50},
	number = {1},
	issn = {0098-3500},
	url = {https://doi.org/10.1145/3640012},
	doi = {10.1145/3640012},
	journal = {ACM Trans. Math. Softw.},
	month = mar,
	articleno = {1},
	numpages = {32}
}

@article{dmd_enhancements-qrdmd,
author = {Drma\v{c}, Z. and Mezi\'{c}, I. and Mohr, R.},
title = {Data Driven Modal Decompositions: Analysis and Enhancements},
journal = {SIAM Journal on Scientific Computing},
volume = {40},
number = {4},
pages = {A2253-A2285},
year = {2018},
doi = {10.1137/17M1144155},
URL = { https://doi.org/10.1137/17M1144155},
eprint = { https://doi.org/10.1137/17M1144155
}
}

@article{Drmac-Mezic-Mohr-LS-Khatri-Rao-2020,
author = {Drma\v{c}, Z. and Mezi\'{c}, I. and Mohr, R.},
title = {On Least Squares Problems with Certain {Vandermonde--Khatri--Rao} Structure with Applications to DMD},
journal = {SIAM Journal on Scientific Computing},
volume = {42},
number = {5},
pages = {A3250-A3284},
year = {2020},
doi = {10.1137/19M1288474},
URL = {https://doi.org/10.1137/19M1288474},
eprint = {https://doi.org/10.1137/19M1288474}
}

@article{Nedzhibov_2023-ONLINE_DMD, title={Extended Online DMD and Weighted Modifications for Streaming Data Analysis}, volume={11}, rights={http://creativecommons.org/licenses/by/3.0/}, ISSN={2079-3197}, DOI={10.3390/computation11060114}, abstractNote={We present novel methods for computing the online dynamic mode decomposition (online DMD) for streaming datasets. We propose a framework that allows incremental updates to the DMD operator as data become available. Due to its ability to work on datasets with lower ranks, the proposed method is more advantageous than existing ones. A noteworthy feature of the method is that it is entirely data-driven and does not require knowledge of any underlying governing equations. Additionally, we present a modified version of our proposed approach that utilizes a weighted alternative to online DMD. The suggested techniques are demonstrated using several numerical examples.}, number={66}, journal={Computation}, publisher={Multidisciplinary Digital Publishing Institute}, author={Nedzhibov, G.}, year={2023}, month=jun, pages={114}, language={en} }

@book{Kutz-SIAM-BOOK-2016,
	author = {J. N. Kutz and S. L. Brunton and B. W. Brunton and J. L. Proctor},
	title = {Dynamic Mode Decomposition},
	publisher = {Society for Industrial and Applied Mathematics},
	year = {2016},
	doi = {10.1137/1.9781611974508},
	address = {Philadelphia, PA},
	edition   = {},
	URL = {https://epubs.siam.org/doi/abs/10.1137/1.9781611974508},
}

@article{ROWLEY_MEZIC_BAGHERI_SCHLATTER_HENNINGSON_2009, 
	title={Spectral analysis of nonlinear flows}, 
	volume={641}, 
	DOI={10.1017/S0022112009992059}, 
	journal={Journal of Fluid Mechanics}, 
	author={Rowley, C. W. and Mezi\'{c}, I. and Bagheri, S. and Schlatter, P. and Henningson, D. S.}, 
	year={2009}, 
	pages={115--127}}

@article{schmid-2011-dmd-exp-fluids,
	author = {P. J. Schmid},
	title = {Application of the dynamic mode decomposition to experimental data},
	journal = {Experiments in Fluids},
	volume = {50},
	number = {4},
	pages = {1123--1130},
	URL = {https://doi.org/10.1007/s00348-010-0911-3},
	doi = {10.1007/s00348-010-0911-3},
	year = {2011}
}

@incollection{SCHMID2021243,
	title = {Data--driven and operator--based tools for the analysis of turbulent flows},
	editor = {Paul Durbin},
	booktitle = {Advanced Approaches in Turbulence},
	publisher = {Elsevier},
	pages = {243--305},
	year = {2021},
	isbn = {978-0-12-820774-1},
	doi = {https://doi.org/10.1016/B978-0-12-820774-1.00012-4},
	url = {https://www.sciencedirect.com/science/article/pii/B9780128207741000124},
	author = {P. J. Schmid}
}

@article{mezic_annual_reviews-2013,
	Author = {I. Mezi{\'c}},
	Journal = {Annual Reviews of Fluid Mechanics},
	Pages = {357--378},
	Title = {Analysis of Fluid Flows via Spectral Properties of the {K}oopman Operator},
	Volume = {45},
	Year = {2013}}

@article{GIANNAKIS2020132211,
	title = {Extraction and prediction of coherent patterns in incompressible flows through space--time {Koopman} analysis},
	journal = {Physica D: Nonlinear Phenomena},
	volume = {402},
	pages = {132211},
	year = {2020},
	issn = {0167-2789},
	doi = {https://doi.org/10.1016/j.physd.2019.132211},
	url = {https://www.sciencedirect.com/science/article/pii/S0167278917303317},
	author = {D. Giannakis and S. Das}
}

@article{Mezic-Koop-Spectrum-2020,
	author = {Mezi\'{c}, I.},
	year = {2020},
	pages = {2091--2145},
	title = {Spectrum of the {Koopman} Operator, Spectral Expansions in Functional Spaces, and State--Space Geometry},
	volume = {30},
	number = {5},
	journal = {Nonlinear Science},
	doi = {10.1007/s00332-019-09598-5}
}

@ARTICLE{Colbrook-Drmac-Horning-2025,
       author = {{Colbrook}, M. J. and {Drma{\v{c}}}, Z. and {Horning}, A.},
        title = "{An Introductory Guide to Koopman Learning}",
      journal = {arXiv e-prints},
         year = 2025,
        month = oct,
          eid = {arXiv:2510.22002},
        pages = {arXiv:2510.22002},
          doi = {10.48550/arXiv.2510.22002},
archivePrefix = {arXiv},
       eprint = {2510.22002},
 primaryClass = {cs.NA},
       adsurl = {https://ui.adsabs.harvard.edu/abs/2025arXiv251022002C}
}

@article{elden_haesun_downdating_urv,
author = {Park, Haesun and Eld\'{e}n, Lars},
title = {Downdating the Rank-Revealing URV Decomposition},
journal = {SIAM Journal on Matrix Analysis and Applications},
volume = {16},
number = {1},
pages = {138-155},
year = {1995},
doi = {10.1137/S0895479892241913},
URL = {https://doi.org/10.1137/S0895479892241913},
eprint = {https://doi.org/10.1137/S0895479892241913},
}

@techreport{wu_downdating_urv,
  author      = {Wu, Yuan-Jye Jason},
  title       = {Downdating a Rank-Revealing {URV} Decomposition},
  institution = {Department of Computer Science, University of Maryland, College Park},
  year        = {1995},
  month       = aug,
  number      = {CS-TR-3518},
  address     = {College Park, MD},
  url         = {https://drum.lib.umd.edu/handle/1903/438}
}

@misc{github_cylinder,
  author       = {Srivastava, Siddhant},
  title        = {{lbmFlowAroundCylinder.py}: {2D} flow around a cylinder ({Simulation-and-modelling-of-natural-processes})},
  howpublished = {\url{https://github.com/sidsriv/Simulation-and-modelling-of-natural-processes/blob/master/lbmFlowAroundCylinder.py}},
  year         = {2016},
  note         = {Original Lattice Boltzmann script header copyright 2015 by Universit{\'e} de Gen{\`e}ve (Jonas Latt)}
}

@article{stewart_updating_rr_ULV,
author = {Stewart, G. W.},
title = {Updating a Rank-Revealing ULV Decomposition},
journal = {SIAM Journal on Matrix Analysis and Applications},
volume = {14},
number = {2},
pages = {494-499},
year = {1993},
doi = {10.1137/0614034},
URL = { https://doi.org/10.1137/0614034},
eprint = { https://doi.org/10.1137/0614034}
}

@INPROCEEDINGS{griffin_boman_stewart-rr_urv-updating,
  author={Griffin, M.F. and Boman, E.C. and Stewart, G.W.},
  booktitle={[Proceedings] ICASSP-92: 1992 IEEE International Conference on Acoustics, Speech, and Signal Processing}, 
  title={Minimum-norm updating with the rank-revealing URV decomposition}, 
  year={1992},
  volume={5},
  number={},
  pages={293-296 vol.5},
  doi={10.1109/ICASSP.1992.226625}}

@ARTICLE{koopman_robots,
  author={Shi, Lu and Haseli, Masih and Mamakoukas, Giorgos and Bruder, Daniel and Abraham, Ian and Murphey, Todd and Cortés, Jorge and Karydis, Konstantinos},
  journal={IEEE Transactions on Robotics}, 
  title={Koopman Operators in Robot Learning}, 
  year={2026},
  volume={42},
  number={},
  pages={1088-1107},
  doi={10.1109/TRO.2026.3654384}}

@article{susuki2016applied-power-systems,
  title={Applied Koopman operator theory for power systems technology},
  author={Susuki, Yoshihiko and Mezic, Igor and Raak, Fredrik and Hikihara, Takashi},
  journal={Nonlinear Theory and Its Applications, IEICE},
  volume={7},
  number={4},
  pages={430--459},
  year={2016},
  publisher={The Institute of Electronics, Information and Communication Engineers}
}

@article{NARASINGAM202025,
title = {Application of {Koopman} operator for model-based control of fracture propagation and proppant transport in hydraulic fracturing operation},
journal = {Journal of Process Control},
volume = {91},
pages = {25-36},
year = {2020},
issn = {0959-1524},
doi = {https://doi.org/10.1016/j.jprocont.2020.05.003},
url = {https://www.sciencedirect.com/science/article/pii/S0959152420302109},
author = {Abhinav Narasingam and Joseph Sang-Il Kwon}
}

@article{Stewart-Krylov-Schur-2002,
author = {Stewart, G. W.},
title = {A {Krylov--Schur} Algorithm for Large Eigenproblems},
journal = {SIAM Journal on Matrix Analysis and Applications},
volume = {23},
number = {3},
pages = {601-614},
year = {2002},
doi = {10.1137/S0895479800371529},
URL = {https://doi.org/10.1137/S0895479800371529},
eprint = { https://doi.org/10.1137/S0895479800371529}
}

@article{Drmac-Mezic-Koopman-Schur-2026,
  author   = {Drma\v{c}, Zlatko and Mezi\'{c}, Igor},
  title    = {A Data Driven {Koopman--Schur} Decomposition for Computational Analysis of Nonlinear Dynamics},
  journal  = {SIAM Journal on Scientific Computing},
  volume   = {48},
  number   = {3},
  pages    = {A1430--A1461},
  year     = {2026},
  doi      = {10.1137/24M1672584}
}

\newpage
\appendix
\newpage
\section{Appendix}

\subsection{Gram-Schmidt reorthogonalization}\label{ss:appendix-gs}

For readers' convenience we include the GS (re)orthogonalization function as it was used in our code. We used $\tol_2 = 0.1$, and changed $\tol_1$ depending on the application. Following the \emph{``the twice is enough''} principle, we perform reorthogonalization (at most) once. 

\begin{algorithm}[H]
    \caption{\label{ALG:GS-Reorthog} $[\q,g, \gamma]$ = \texttt{GS\_reorth}($Q, \x, \tol{}_1, \tol{}_2$ )}
\begin{algorithmic}[1]
\REQUIRE Orthonormal $Q\in\R^{m\times k}$; $\x\in\R^m$; tolerance thresholds $\tol{}_1, \tol{}_2$. 
\ENSURE $\q$, $g$, $\gamma$
\STATE $g=Q^T \x$; $\q = \x - Q g$; $\gamma=\|\q\|_2$;
\IF{$\gamma > \tol{}_1 \|\x\|_2$}
\IF{$\gamma > \tol{}_2 \|\x\|_2$} 
\STATE $\q=\q / \gamma$; 
\ELSE 
\STATE $g^\prime=Q^T \q$; \ $\q = \q - Q g^\prime$; \ $g=g + g^{\prime}$; \ $\gamma=\|\q\|_2$;  \ $\q=\q / \gamma$;  
\ENDIF
\ELSE
\STATE $\gamma=0$;  \COMMENT{$\x$ brings no new direction}
\ENDIF 
\end{algorithmic}
\end{algorithm}

\subsection{RR-UTV downdates for a lower triangular matrix T}\label{ss:appendix-ulv}

Here we will schematically describe the downdates of truncated UTV when $T$ is lower triangular (for simplicity we will denote $L := T$, and use the indices in the same way as with $T$, i.e. $L_2$ is the same step in the algorithm as $T_2$, etc.).

The scheme for updates is as follows. We start with a lower triangular matrix $L$, then, to transform first row of $\widetilde Q$ into $\begin{pmatrix}
    \alpha & 0 & \cdots & 0
\end{pmatrix}^T$, while keeping $L$ in a "close-to-triangular" form, we apply Givens rotations to pairs  $(i, i+1)$ of columns of $\widetilde Q$, with $i=1,2,..., r_x-1$ (in that order). That brings

\begin{equation*}
    L = \left(\begin{smallmatrix}
        * &  & & & \\
        * & * & & & \\
        * & * & * & & \\
        * & * & * & * & \\
        * & * & * & * & * 
    \end{smallmatrix}\right) \xrightarrow{\text{Givens}} \left(\begin{smallmatrix}
        * & + & & & \\
        * & * & + & & \\
        * & * & * &+ & \\
        * & * & * & * &+ \\
        * & * & * & * & * 
    \end{smallmatrix}\right) =: LH_1^T.
\end{equation*}
Then, depending on whether $\alpha$ is one or smaller than one, we remove the first column, or transform $LH_1^T$ back to lower-triangular. Assume $\alpha = 1$, then $L_2 = (LH_1^T)(:, 2:r_x)$
\begin{equation*}
    L_2 = \left(\begin{smallmatrix}
         + & & & \\
         * & + & & \\
         * & * &+ & \\
         * & * & * &\color{red}+ \\
         * & * & * & \color{red}* 
    \end{smallmatrix}\right) \rightarrow 
     \left(\begin{smallmatrix}
         + & & & \\
         * & + & & \\
         * & * &\color{red}+ & \\
         * & * & * &* \\
         * & * & \color{red}* & 0 
    \end{smallmatrix}\right) \rightarrow \cdots \rightarrow \left(\begin{smallmatrix}
         * & & & \\
         * & * & & \\
         * & * &* & \\
         * & * & * &* \\
         0 & 0 & 0 & 0 
    \end{smallmatrix}\right) = \begin{pmatrix}
        L_{rem} \\ \mathbf{0}
    \end{pmatrix}.
\end{equation*}
The orthogonal transformations are applied to $Q_x$. If $\alpha <1$, then, we denote $L_3 = LH_1^TD_\alpha^{-1}$. We apply Givens rotations to return it back to lower triangular -- in the opposite order than how we "lost" the triangularity.
\begin{equation*}
    L_3 = \left(\begin{smallmatrix}
         \color{red}* & \color{red}+ & & & \\
        * & * & + & & \\
        * & * & * &+ & \\
        * & * & * & * &+ \\
        * & * & * & * & * 
    \end{smallmatrix}\right) \rightarrow \left(\begin{smallmatrix}
         * &  & & & \\
        * & \color{red}* & \color{red}+ & & \\
        * & * & * &+ & \\
        * & * & * & * &+ \\
        * & * & * & * & * 
    \end{smallmatrix}\right)  \rightarrow \cdots \rightarrow \left(\begin{smallmatrix}
        * &  & & & \\
        * & * &  & & \\
        * & * & * & & \\
        * & * & * & * & \\
        * & * & * & * & * 
    \end{smallmatrix}\right) = L_{rem}.
\end{equation*}
The same rotation matrices are applied to $\widetilde Q$.

\end{document}